\documentclass[reqno]{amsart}
\usepackage{geometry}
\usepackage[T1]{fontenc}
\usepackage{lmodern}
\usepackage{amsfonts,amssymb,amsmath,amsthm}
\usepackage{indentfirst}
\usepackage[bookmarksopen=true,colorlinks=true,citecolor=blue,
linkcolor=blue,urlcolor=blue]{hyperref}
 \usepackage{orcidlink}

\allowdisplaybreaks
\newtheorem{theorem}{Theorem}[section]
\newtheorem{proposition}[theorem]{Proposition}
\newtheorem{lemma}[theorem]{Lemma}
\newtheorem{corollary}[theorem]{Corollary}
\theoremstyle{definition}
\newtheorem{definition}[theorem]{Definition}
\newtheorem{example}[theorem]{Example}
\theoremstyle{remark}
\newtheorem{remark}[theorem]{Remark}
\numberwithin{equation}{section}

\newcommand{\id}{\mathrm{Id}}
\newcommand{\ldb}{\{\hspace{-3pt}\{}
\newcommand{\rdb}{\}\hspace{-3pt}\}}
\newcommand{\PDer}{{\rm P\mathbb{D}er}}
\newcommand{\jl }{\langle\hspace{-2pt}\langle}
\newcommand{\jr }{\rangle\hspace{-2pt}\rangle}

\title[Double Poisson pseudoalgebras over cocommutative Hopf algebras]{Double Poisson pseudoalgebras over cocommutative Hopf algebras}
\date{}
\begin{document}

	\author{Youjun Tan\orcidlink{0000-0001-8777-1788}}
\address{College of Mathematics, Sichuan University, Chengdu  610064, China}
\email{ytan@scu.edu.cn}
	
		\author{Yong Zheng\orcidlink{0009-0002-2821-8645}}
	\address{College of Mathematics, Sichuan University, Chengdu  610064, China}
	\email{zhengyong1@stu.scu.edu.cn}
	
	 \thanks{Yong Zheng is the corresponding author}

\begin{abstract}
We introduce double Poisson $H$-pseudoalgebras over a
cocommutative Hopf algebra $H$, generalizing double
Poisson algebras of Van den Bergh, double Poisson vertex algebras of  De Sole-Kac-Valeri,
and
double multiplicative Poisson vertex algebras of Casati-Wang and Fairon-Valeri, and prove
that their representation algebras carry Poisson
$H$-pseudoalgebra structures. To relate double Poisson $H$-pseudoalgebra structures
to noncommutative bivectors, we construct a double
Schouten--Nijenhuis $H$-pseudobracket on the tensor
algebra of double $H$-pseudoderivations for finitely
generated $H$-differential algebras and relate this
tensor algebra to multi-fold $H$-pseudobrackets.
The associated noncommutative differential calculus
shows that the double Jacobi identity is equivalent
both to closure of the graph under the Dorfman
$H$-pseudobracket and to compatibility of the double
Koszul and Schouten--Nijenhuis $H$-pseudobrackets.
As an application, we use the Lie algebra of local
functionals induced by a double Poisson $H$-pseudobracket
and its action on the underlying algebra to formulate
Hamiltonian equations  associated to
double Poisson $H$-pseudoalgebras and construct Hamiltonian integrable hierarchies
from operators in smash products.
\end{abstract}


	\maketitle

\section{Introduction}
In \cite{VdB}, Van den Bergh  introduced double Poisson algebras, an important class of noncommutative Poisson algebras, whose brackets induce Poisson algebra structures on representation algebras. Van den Bergh also constructed a double Schouten--Nijenhuis bracket on the tensor algebra of double derivations and established a connection between double Poisson brackets and noncommutative bivectors. Later, cohomology theories for double Poisson algebras were developed in \cite{VdW,PVW,FV2026}. Moreover, double Poisson algebras are closely related to pre-Calabi--Yau structures \cite{IKV,FH} and noncommutative shifted Poisson structures \cite{Yeu,Pri}.

Gel'fand and Dorfman \cite{GD1979,GD1980} studied Hamiltonian operators and the variational Schouten bracket in the context of Hamiltonian evolution equations. Poisson vertex algebras provide an algebraic framework for Hamiltonian evolution equations and their integrability \cite{BDSK,DSKV2013}. Variational calculus and cohomology for Poisson vertex algebras were studied in \cite{DSK2009,DSK2013,BDHK}. 
Later, De Sole, Kac and Valeri introduced double Poisson vertex algebras as a noncommutative analogue of Poisson vertex algebras for studying noncommutative Hamiltonian equations \cite{DSKV2015}. In addition, these structures induce Poisson vertex algebra structures on representation algebras.    Fairon and Valeri developed cohomology theories for double Poisson vertex algebras \cite{FV2026}. Zheng and Tan constructed graded Lie algebras associated to double Poisson vertex algebras  \cite{ZT}. 
Recently, functorial relations between double Poisson algebras and double Poisson vertex algebras were established in \cite{BFM}.

For differential-difference equations and  noncommutative differential-difference equations, the corresponding algebraic frameworks are constructed by multiplicative Poisson vertex algebras \cite{DSKVW2019,DSKVW2020} and  double multiplicative Poisson vertex algebras \cite{CW,FV2023}, respectively. Casati and Wang \cite{CW} constructed a double Schouten--Nijenhuis $\lambda$-bracket on noncommutative difference Laurent polynomials.  Fairon and Valeri \cite{FV2023} proved that double multiplicative Poisson vertex algebras induce multiplicative Poisson vertex algebra structures on representation algebras.

The theory of Lie $H$-pseudoalgebras \cite{BDK}
generalizes Lie conformal algebras \cite{DK} by replacing
the  Hopf algebra $\Bbbk[\partial]$ with a
cocommutative Hopf algebra $H$. Bakalov and Wang
\cite{BW} introduced the corresponding generalization
of Poisson vertex algebras, called Poisson
$H$-pseudoalgebras, and developed their cohomology theories.

In this paper, we introduce double Poisson
$H$-pseudoalgebras as a noncommutative counterpart of
Poisson $H$-pseudoalgebras such
that double Poisson
$\Bbbk$-, $\Bbbk[\partial]$-, and $\Bbbk[\mathcal S,\mathcal S^{-1}]$-pseudoalgebras
are double
Poisson algebras, double Poisson vertex algebras and
double multiplicative Poisson vertex algebras, respectively (see Examples \ref{ExampDPHPDPADPVA} and \ref{ExampDPHPDMPVA}).
We show that double Poisson $H$-pseudobrackets relate closely with 
noncommutative bivectors and noncommutative differential forms.
To this end, we construct a double Schouten--Nijenhuis
$H$-pseudobracket on the tensor algebra of double
$H$-pseudoderivations and construct a differential calculus
relating the double Jacobi identity to the double
Dorfman $H$-pseudobracket  and the double Koszul $H$-pseudobracket.

For an $H$-differential algebra $A$, a double
$H$-pseudobracket is a map
$$
\ldb-*-\rdb:A\otimes A\to
(H\otimes H)\otimes_H(A\otimes A)
$$
satisfying $H^{\otimes2}$-linearity, skewsymmetry and 
Leibniz rule. We call it double Poisson $H$-pseudobracket if it also satisfies
the double Jacobi identity
(Definition \ref{def of double Poisson H pseudoalgebra}).
According to the Kontsevich--Rosenberg principle
\cite{Kon,KR}, noncommutative geometric structures
should induce their commutative counterparts on
representation algebras. We prove that every double
Poisson $H$-pseudoalgebra $A$ induces a Poisson
$H$-pseudoalgebra structure on each representation
algebra $A_\ell$ (Theorem \ref{theo of ppa on cor}).
Moreover, we have the Lie algebra 
$$
\textstyle\int A:=A/([A,A]+H_+A),
$$
acting on $A$ by derivations commuting
with  $H$
(Proposition \ref{prop of lie alg and modu}), where $H_+$ is the augmented ideal of $H$. 
The action of $\int A$  on $A$ defines Hamiltonian vector fields,
and the Lie algebra structure on $\int A$, together
with this action, ensures that local functionals
in involution give commuting flows.
The Lie algebra structure on $\int A$ and its action
on $A$ also admit a graded analogue. For a double
Gerstenhaber $H$-pseudoalgebra $G$, the shifted quotient
$(\int G)[1]$ is a graded Lie algebra acting on $G$,
where $\int G$ is defined using graded commutators
(Lemma \ref{lem of grad lie bracket}).

Suppose that $A$ is finitely generated as an
$H$-differential algebra. Let $\PDer(A)$ be its
$A$-bimodule of double $H$-pseudoderivations.
We construct a double Schouten--Nijenhuis
$H$-pseudobracket such that $\mathcal T_A=T_A\PDer(A)$ is a double Gerstenhaber $H$-pseudoalgebra
(Theorem \ref{theo of sn bracket}).
It induces a graded Lie bracket $\{-,-\}_{\rm SN}$
on $(\int\mathcal T_A)[1]$.

Van den Bergh \cite[Section~3.2]{VdB} constructs the
double Schouten--Nijenhuis bracket from compositions of
double derivations, expressing the bracket of two such
derivations as a sum of tensors of double derivations
and elements of the algebra. Casati and Wang
\cite{CW} define the double Schouten--Nijenhuis
$\lambda$-bracket on the graded algebra obtained by
adjoining degree-one variables to the algebra of
noncommutative difference Laurent polynomials.
Our construction extends Van den Bergh's approach to
double $H$-pseudoderivations.  We define their
compositions as linear maps from $A$ to
$H^{\otimes3}\otimes_H A^{\otimes3}$.
We use some isomorphisms to
express the bracket of two double $H$-pseudoderivations
as an element of
$
(H\otimes H)\otimes_H \bigl((A\otimes\PDer(A))\oplus(\PDer(A)\otimes A)\bigr)
$
(see Lemma \ref{prop of f iso} and Lemma \ref{lem of G}). We verify the graded double Jacobi identity on $T_{\Bbbk}(A\oplus\PDer(A))$ and prove that the $H$-action and the double $H$-pseudobracket descend to $\mathcal T_A$.

To relate this construction to double Poisson structures, we define a  linear map
$
\mathcal H:\textstyle\int\mathcal T_A \to {\rm PB}^{\bullet}(A)$,
where ${\rm PB}^{\bullet}(A)$ is the space of multi-fold $H$-pseudobrackets (Proposition \ref{prop of map h}).
For $P\in\mathcal T_A^2$, the triple $H$-pseudobracket
associated to $\mathcal H(\int P)$ equals
$\frac12\mathcal H(\{\int P,\int P\}_{\rm SN})$
(Theorem \ref{theo of ddppa}). Consequently,
$
\{\textstyle\int P,\textstyle\int P\}_{\rm SN}=0
$
implies that $\mathcal H(\int P)$ is a double Poisson $H$-pseudobracket.
When $A=T_{\Bbbk}(H\otimes V)$ with $V$ finite-dimensional,
$\mathcal H$ is an isomorphism of graded vector spaces
(Proposition \ref{prop of h isomor}).
In this case, double Poisson $H$-pseudobrackets correspond
bijectively to classes $\int P\in(\int\mathcal T_A)^2$
satisfying $
\{\textstyle\int P,\textstyle\int P\}_{\rm SN}=0
$.

In classical Poisson geometry,
a bivector is a Poisson bivector when its graph is a Dirac
structure \cite{CW1988}. Dorfman used Dirac structures in
the study of integrable evolution equations \cite{Dor},
and Roytenberg introduced Courant--Dorfman algebras as an
algebraic framework for these structures \cite{Roy}.
In the noncommutative setting, Van den Bergh constructed
a double Koszul bracket and proved its compatibility
with the double Schouten--Nijenhuis bracket
\cite[Appendix~A.2]{VdB}, while Chemla developed
differential calculus over double Lie algebroids
\cite{Che}. \'Alvarez-C\'onsul, Fern\'andez and Heluani
\cite{AFH} established double Cartan identities and constructed
the  double Courant--Dorfman algebra.  Motivated by these theories we consider the double Dorfman
$H$-pseudobracket and the double Koszul $H$-pseudobracket. 

Let $A$ be a finitely generated
$H$-differential algebra. For $\delta\in\PDer(A)$,
we construct contraction and Lie derivative operations
$$
\iota_\delta,\ \mathcal L_\delta:
\Omega^\bullet(A)\to
(H\otimes H)\otimes_H
(\Omega^\bullet(A)\otimes\Omega^\bullet(A)),
$$
of degrees $-1$ and $0$, respectively. They satisfy
$\mathcal L_\delta=d\iota_\delta+\iota_\delta d$
(Proposition \ref{prop of cartan identity}). Together
with the double Schouten--Nijenhuis $H$-pseudobracket,
these operations define a pairing and a double Dorfman
$H$-pseudobracket $\ldb-*-\rdb_{\rm D}$ on
$\mathcal E_A=\PDer(A)\oplus\Omega^1(A)$.
A double $H$-pseudobracket on $A$ determines an
$A$-bimodule homomorphism $
\Sigma:\Omega^1(A)\to\PDer(A)$,
via $\Sigma(da)(b):=\ldb a*b\rdb$, which commutes with $H$.
 Its graph $G_\Sigma$ equals its orthogonal complement.
We show that the double Jacobi identity is equivalent
to that $G_\Theta$ is closes under the double Dorfman
$H$-pseudobracket, that is,
$$
\ldb G_\Sigma*G_\Sigma\rdb_{\rm D}
\subseteq(H\otimes H)\otimes_H
\bigl((G_\Sigma\otimes A)\oplus(A\otimes G_\Sigma)\bigr).
$$
Conversely, if an  $A$-subbimodule of $\mathcal E_A$ is an $H$-submodule, equals its orthogonal complement, is closed under this $H$-pseudobracket, and naturally projects bijectively onto $\Omega^1(A)$, then it is the graph of a unique double Poisson $H$-pseudobracket (Theorem \ref{them of close graph}).

For  any double $H$-pseudobracket on $A$, we can construct a double Koszul $H$-pseudobracket on $\Omega^\bullet(A)$ (Proposition \ref{prop of koszul}). Now, we extend $\Sigma$ to a graded algebra homomorphism commuting with $H$ from $\Omega^\bullet(A)$ to $\mathcal T_A$. If the double $H$-pseudobracket is a double Poisson $H$-pseudobracket, then $\Omega^\bullet(A)$ is a double Gerstenhaber $H$-pseudoalgebra, and $\Sigma$ is shown to intertwining the double Koszul and Schouten--Nijenhuis $H$-pseudobrackets (Propositions \ref{prop of koszul} and \ref{prop of Sigma homo}). Explicitly, for homogeneous
$\omega_1,\omega_2\in\Omega^\bullet(A)$,
$$
\ldb\Sigma(\omega_1)*\Sigma(\omega_2)\rdb_{\rm SN}
=(\id\otimes_H(\Sigma\otimes\Sigma))
\ldb\omega_1*\omega_2\rdb_\Omega.
$$
Conversely, this identity on one-forms implies the
double Jacobi identity
(Proposition \ref{prop of sigma if only}).

Applying these results to $H=\Bbbk[\partial]$ or
$H=\Bbbk[\mathcal S,\mathcal S^{-1}]$, we obtain
the corresponding results for double Poisson vertex
algebras and double multiplicative Poisson vertex
algebras, respectively. In both settings, the double
Jacobi identity is equivalent both to closure of the
associated graph under the double Dorfman
$\lambda$-bracket and to compatibility of the double
Koszul and Schouten--Nijenhuis $\lambda$-brackets
under $\Sigma$ on one-forms.
To the best of our knowledge, these two
characterizations have not previously been presently
in either setting.
For double Poisson vertex algebras, our construction
of the double Schouten--Nijenhuis $\lambda$-bracket
on the tensor algebra of double $\lambda$-derivations
complements the cohomology theories of \cite{FV2026} and graded Lie
algebra constructions of \cite{ZT}.
For double multiplicative Poisson vertex algebras,
Casati and Wang \cite{CW} constructed a double
Schouten--Nijenhuis $\lambda$-bracket for
noncommutative difference Laurent polynomials.
Our construction applies more generally to algebras
finitely generated as
$\Bbbk[\mathcal S,\mathcal S^{-1}]$-differential
algebras.

Finally, we use the Lie algebra $\int A$ and its action
on $A$ to define Hamiltonian equations associated to
double Poisson $H$-pseudoalgebras. Following
\cite{DSKV2015,BDSK,CW,FV2023}, the elements of $\int A$ are called
local functionals. Their action on $A$ defines
Hamiltonian vector fields, and local functionals in
involution give commuting Hamiltonian equations.
We call a Hamiltonian hierarchy integrable if it is
generated by a family of local functionals in involution
whose Hamiltonian vector fields span an infinite-dimensional
vector space.

As an application, we construct integrable hierarchies
using operators in the smash product $R\#H$, where $R$
is an $H$-differential algebra.
Every $\mathcal M\in R\#H$ determines a double Poisson
$H$-pseudobracket on the free product
$B=R*T_{\Bbbk}(H\otimes(\Bbbk v\oplus\Bbbk u))$,
with zero brackets involving $R$
(Theorem \ref{theo of operator brackets}). An element
$\sum_i b_i h_i\in R\#H$ acts on $B$ by
$a\mapsto\sum_i b_i(h_i a)$.
For $\mathcal N,\mathcal K\in R\#H$, the bracket on
local functionals satisfies
$$
\{\textstyle\int u\mathcal N(v),
\textstyle\int u\mathcal K(v)\}_{\mathcal M}
=\textstyle\int u
(\mathcal N\mathcal M\mathcal K
-\mathcal K\mathcal M\mathcal N)(v).
$$
Hence operators $\mathcal L_n$ satisfying
$\mathcal L_m\mathcal M\mathcal L_n
=\mathcal L_n\mathcal M\mathcal L_m$ give commuting
Hamiltonian equations. If 
$\mathcal M\mathcal L_n$ are linearly independent
in $R\#H$, then the local functionals  $-\int u\mathcal L_n(v)$ $(n\ge1)$
give an integrable hierarchy
(Corollary \ref{cor of inte}).

The paper is organized as follows.
In Section \ref{secpreliDPHP} we recall  
$H$-differential algebras, noncommutative forms and Poisson
$H$-pseudoalgebras. In Section \ref{secDPHP} we introduce double
Poisson $H$-pseudoalgebras.
In Section \ref{secDPHPSN} we construct the double
Schouten--Nijenhuis $H$-pseudobracket and relate it to
multi-fold $H$-pseudobrackets.
In Section \ref{secDPHPcalculus} we  construct  the differential
calculus, the double Dorfman
$H$-pseudobracket and the double Koszul
$H$-pseudobracket. In Section \ref{secDPHPHamiltoniansys}
we study Hamiltonian equations and integrable hierarchies associated to
double Poisson $H$-pseudoalgebras.

	\section{Preliminaries}\label{secpreliDPHP}

In this section  we fix some notations and recall some basics of noncommutative differential forms,  $H$-differential algebras, Lie $H$-pseudoalgebras and Poisson $H$-pseudoalgebras.

\subsection{Notations} Throughout this paper, $\Bbbk$ is a field of characteristic zero. Unless otherwise specified, all tensor products are taken over $\Bbbk$, and all modules are left modules.
All algebras are unital associative $\Bbbk$-algebras,  and $T_{\Bbbk}(W)$ denotes the usual $\Bbbk$-tensor algebra over a vector space $W$.

For any vector space $V$, the symmetric group $\mathbb S_n$  acts on $V^{\otimes n}$ as follows.
 \begin{equation}\label{action of sym}
 	\tau(a_1\otimes\cdots\otimes a_n):=a_{\tau^{-1}(1)}\otimes\cdots\otimes a_{\tau^{-1}(n)}, \quad a_1,\cdots,a_n\in V, \tau\in \mathbb S_n.
 \end{equation}
The cyclic permutation $(i_1,i_2,\cdots,i_k)$ is denoted by $\sigma_{(i_1,i_2,\cdots,i_k)} \in \mathbb{S}_n$, $k \le n$. In particular, $\sigma_m$  denotes the cyclic permutation $(1,\cdots,m)$.

In the sequel  $H$ is always a cocommutative Hopf algebra over $\Bbbk$.  Let $\Delta$, $\epsilon$ and $S$ be the
	coproduct, counit and antipode  of  $H$,
	respectively. 	Since $H$ is cocommutative,
	$S^2=\operatorname{Id}$. Note that $\Delta$ and $\epsilon$ are algebra homomorphisms, whereas $S$ is an algebra antihomomorphism.
	The base field $\Bbbk$, group algebras and the universal enveloping algebra of a Lie algebra are well-known
	examples of cocommutative Hopf algebras.

	\begin{example}
			The base field $\Bbbk$ is a cocommutative Hopf algebra with
		$\Delta(1)=1\otimes 1$, $\epsilon(1)=1$ and $S(1)=1$.
	\end{example}
	 \begin{example}
		Let $\mathfrak{g}$ be a Lie algebra. The  universal enveloping algebra	$H = U(\mathfrak{g})$ is a cocommutative Hopf algebra with
		\begin{equation}\label{def of hopf UEA}
		\Delta(x) = x \otimes 1_H + 1_H \otimes x, \quad \epsilon(x) = 0, \quad S(x) = -x, \quad x\in \mathfrak{g}.
		\end{equation}
		In particular, $\Bbbk[\partial]$
		is the universal enveloping algebra of one-dimensional abelian Lie algebra, and hence is a cocommutative Hopf algebra.
	\end{example}
	\begin{example}
		Let $G$ be a group. The group algebra $H=\Bbbk[G]$ is a
cocommutative Hopf algebra with
	\begin{equation}\label{def of hopf GA}
		\Delta(g)=g\otimes g,\quad
		\epsilon(g)=1,\quad
			S(g)=g^{-1},\quad g\in G.
	 \end{equation}
		In particular, $\Bbbk[\mathcal S,\mathcal S^{-1}]$ 	is the group algebra of the infinite cyclic group
	$G=\langle\mathcal S\rangle\simeq\mathbb Z$, and hence is a cocommutative Hopf algebra.
	\end{example}

	We have Sweedler's notation
	\cite{Swe}:
	\begin{equation*}
		\Delta(h)=h_{(1)}\otimes h_{(2)},
		\quad
		(S\otimes\operatorname{Id})\Delta(h)
		=h_{(-1)}\otimes h_{(2)},\quad h\in H.
	\end{equation*}
	Set $\Delta^{(0)}=\operatorname{Id}$. By coassociativity, for $n\ge2$ we have
	$$
	\Delta^{(n-1)}
	:=(\Delta\otimes\operatorname{Id}^{\otimes(n-2)})
	\Delta^{(n-2)}
	=(\operatorname{Id}^{\otimes(n-2)}\otimes\Delta)
	\Delta^{(n-2)}:\ \ H\rightarrow H^{\otimes n}
	$$
	and denote
	\begin{equation*}
		\Delta^{(n-1)}(h)
		=h_{(1)}\otimes\cdots\otimes h_{(n)},\quad h\in H.
	\end{equation*}
	More generally, for $m,n\ge0$ with $m+n\ge1$ we have
	\begin{equation*}
		(S^{\otimes m}\otimes\operatorname{Id}^{\otimes n})
		\Delta^{(m+n-1)}(h)
		=
		h_{(-1)}\otimes\cdots\otimes h_{(-m)}
		\otimes h_{(m+1)}\otimes\cdots\otimes h_{(m+n)},\quad h\in H.
	\end{equation*}
	The antipode and counit axioms take the form
	\begin{equation}\label{hopf 4}
		h_{(-1)}h_{(2)}
		=h_{(1)}h_{(-2)}
		=\epsilon(h)1_H,\quad h\in H,
	\end{equation}
	and
	\begin{equation}\label{hopf 5}
		\epsilon(h_{(1)})h_{(2)}
		=h_{(1)}\epsilon(h_{(2)})
		=h, \quad h\in H.
	\end{equation}
	For $n>m\ge1$, $h\in H$ and $\sigma\in \mathbb S_{m+n}$, by  \eqref{hopf 4}, \eqref{hopf 5} and cocommutativity we have
	\begin{eqnarray}\label{n m tau}
					&&(h_{(-\sigma(1))}h_{(\sigma(m+1))})
			\otimes\cdots\otimes
			(h_{(-\sigma(m))}h_{(\sigma(2m))})\otimes h_{(\sigma(2m+1))}
			\otimes\cdots\otimes h_{(\sigma(m+n))}\nonumber\\
			&=&
			1_H^{\otimes m}\otimes h_{(1)}
			\otimes\cdots\otimes h_{(n-m)}.
	\end{eqnarray}

 For $H$-modules $M_1,\ldots,M_s$, there is an $H$-module structure on  $M_1\otimes\cdots\otimes M_s$ defined by
	\begin{equation*}
		h(m_1\otimes\cdots\otimes m_s)
		=h_{(1)}m_1\otimes\cdots\otimes h_{(s)}m_s,\quad h\in H,m_i\in M_i.
	\end{equation*}
	Likewise, for right $H$-modules $N_1,\ldots,N_s$,  $N_1\otimes\cdots\otimes N_s$ carries a right $H$-module structure by
	\begin{equation*}
		(n_1\otimes\cdots\otimes n_s)h
		=n_1h_{(1)}\otimes\cdots\otimes n_sh_{(s)},\quad h\in H,n_i\in N_i.
	\end{equation*}

The Fourier transform  $\mathcal{F}:H^{\otimes n}\otimes H\to H^{\otimes n}\otimes H$ ($n\ge1$) is defined  by \cite{BDK}
	\begin{equation}\label{def of fourier}
		\mathcal{F}(f_1\otimes \cdots\otimes f_n\otimes g)=(f_1g_{(-1)})\otimes \cdots\otimes (f_ng_{(-n)})\otimes g_{(n+1)},\quad f_1,\cdots,f_n,g\in H.
	\end{equation}
	Choosing $1\in \mathbb S_{2n+1}$ in \eqref{n m tau} one sees that $\mathcal F$ is a vector space isomorphism with
	\begin{equation}\label{def of fourier inverse}
		\mathcal{F}^{-1}(f_1\otimes \cdots\otimes f_n\otimes g)=(f_1g_{(1)})\otimes \cdots\otimes (f_ng_{(n)})\otimes g_{(n+1)},\quad f_1,\cdots,f_n,g\in H,
	\end{equation}
from which we have the following result generalizing \cite[Lemma 2.3(i)]{BDK}, which will be used frequently in the sequel.
	\begin{lemma}\label{lem of fouri map}
		If $\{e_i\}$ is any fixed basis of $H^{\otimes(n-1)}$, then every element of $H^{\otimes n}$ can be written uniquely as $ \sum_i(e_i\otimes1_H) \Delta^{(n-1)}(h_i)$ for some $h_i \in H$.	In particular, $H^{\otimes n} = (H^{\otimes(n-1)} \otimes 1_H) \Delta^{(n-1)}(H)$.
	\end{lemma}
\begin{proof}
		For $n=1$ the assertion is immediate. For $n\ge2$, by \eqref{def of fourier} and \eqref{def of fourier inverse},   if $h\in H^{\otimes n}$ and $\mathcal{F}(h)=\sum_i e_i\otimes h_i$, then 
		$$h=\mathcal{F}^{-1}(\sum_i e_i\otimes h_i)=\sum_i(e_i\otimes 1_H)\Delta^{(n-1)}(h_i).$$
		Therefore, the conclusion follows.
	\end{proof}

		\subsection{\texorpdfstring{Noncommutative differential forms and $H$}{H}-differential algebras}\label{subsection of dr}

Let $A$ be an algebra. For each $n$ and  $0\le i\le n-1$, $A^{\otimes n}$ is an $A$-bimodule \cite{VdB, DSKV2015} via
\begin{equation} \label{star brak}
	\begin{aligned}
		&a\star_i(b_1\otimes\cdots\otimes b_n)=b_1\otimes \cdots\otimes b_i\otimes (ab_{i+1})\otimes b_{i+2}\otimes\cdots\otimes b_n,\\
		&(b_1\otimes\cdots\otimes b_n)\star_i a=b_1\otimes \cdots\otimes b_{n-i-1}\otimes (b_{n-i}a)\otimes b_{n-i+1}\otimes\cdots\otimes b_n,
	\end{aligned}
\end{equation}
where $a,b_j\in A$.
We recall the construction of noncommutative differential forms over $A$ as follows (see, e.g., \cite{CQ,CEG,DSKV2015}).
	Let ${\rm m}$ denote the multiplication map of $A$.
	The space of noncommutative one-forms is $\Omega^1( A):=\ker{\rm m}$, which is also an $A$-bimodule $\star_0$ given by  \eqref{star brak}.
	We have the derivation $d: A\to\Omega^1( A)$ defined by
	$
	da=1\otimes a-a\otimes1$, $a\in A
	$.
	Note that
	\begin{equation}\label{derivation of d}
		d1_A=0,\quad	d(ab)=adb+(da)b,\quad a,b\in A.
	\end{equation}
Let  $\Omega^n( A):=\Omega^1( A)^{\otimes_ A n}$ be the $A$-bimodule of $n$-differential forms. Then, the tensor algebra $\Omega^\bullet( A):=\bigoplus_{n=0}^\infty\Omega^n( A)$ is the algebra of noncommutative differential forms on $ A$.
	Set $\overline A=A/\Bbbk1$. There is an isomorphism of left $A$-modules
	\begin{equation*}
		A\otimes\overline A^{\otimes n}
		\to\Omega^n(A),\quad
		a_0\otimes\overline a_1\otimes\cdots\otimes\overline a_n
		\mapsto a_0 da_1\cdots da_n.
	\end{equation*}
Therefore, $\Omega^\bullet(A)$ is generated by $a$ and $da$,  $a\in A$ \cite{CQ}.

	Extend $d$ from $A$ to $\Omega^\bullet( A)$ by
	\begin{equation}\label{derivation of d prime}
		d(da)=0,\quad	d(\omega_1\omega_2)
		=(d\omega_1)\omega_2+(-1)^m
		\omega_1 (d\omega_2),\quad a\in A, \omega_1\in\Omega^m( A), \omega_2\in\Omega^n( A).
	\end{equation}
Then $d^2=0$.
Let $[-,-]$ denote the graded commutator. Since
	\begin{eqnarray*}
		d[\omega_1,\omega_2]
		=[d\omega_1,\omega_2]+(-1)^{m}[\omega_1,d\omega_2],\quad \omega_1\in\Omega^m( A), \omega_2\in\Omega^n( A),
	\end{eqnarray*}
	it follows that $d$ preserves $[\Omega^\bullet( A),\Omega^\bullet( A)]$.
	The Karoubi--de Rham complex is defined by \cite{CEG}
	$$
	(	\operatorname{DR}^\bullet( A),d)
	:=(\Omega^\bullet( A)/
	[\Omega^\bullet( A),\Omega^\bullet( A)],d).
	$$

Assume further that $A$ is an $H$-differential algebra, i.e.,
 $A$ is an $H$-module such that \cite{BDK}
	\begin{equation}\label{def of differential}
		h(ab)=(h_{(1)}a)(h_{(2)}b),\quad
		h1_A=\epsilon(h)1_A,\quad a,b\in A,h\in H.
	\end{equation}
$A$ is finitely generated if  $A$ is generated by $\{he_1,\cdots,he_m \mid h\in H\}$ as an algebra for some $e_1,\cdots,e_m\in A$. Furthermore,  $A$ is called free if there exists a finite-dimensional
	$\Bbbk$-vector space $V$ such that
	$
	A\cong T_{\Bbbk}(H\otimes V)
	$
	as $H$-differential algebras.

In the case of $H=\Bbbk[\partial]$ a   $\Bbbk[\partial]$-module structure on $\Omega^\bullet( A)$ and the complex $(\operatorname{DR}_\partial^\bullet(A),d)$ are given in \cite{DSKV2015}, which can be generalized to any $H$ as follows. Set
	\begin{equation}\label{def of mod on ome}
		h(da)=d(ha),\quad	h(\omega_1\omega_2)
		=(h_{(1)}\omega_1)(h_{(2)}\omega_2),\quad a\in A, h\in H,\omega_1\in\Omega^m( A), \omega_2\in\Omega^n( A).
	\end{equation}
Then $\Omega^\bullet(A)$  is an $H$-differential graded algebra. Indeed, by
	$$h(d(ab))=d((h_{(1)}a)(h_{(2)}b))=(h_{(1)}a)d(h_{(2)}b)+(d(h_{(1)}a))(h_{(2)}b)=h(adb+(da) b)$$
it follows that \eqref{def of mod on ome} is well-defined.
	Since, for any $h\in H$, $a_0 da_1\cdots da_n\in \Omega^n(A)$ we have
	$$
	dh(a_0 da_1\cdots da_n)
	=(dh_{(1)}a_0)d(h_{(2)}a_1)\cdots d(h_{(n+1)}a_n)=hd(a_0 da_1\cdots da_n),
	$$
	 it follows that $dh=hd$.  Therefore, we get the complex
	\begin{eqnarray}\label{complexDRH}
	(\operatorname{DR}_H^\bullet(A),d)
	:=(\Omega^\bullet A/
	([\Omega^\bullet A,\Omega^\bullet A]+H_+\Omega^\bullet A),d).
	\end{eqnarray}
	Hereafter,  $H_+$ is  the augmentation ideal $\ker\epsilon$ of $H$.

\begin{example}\label{prop of cyc}
		Suppose
		$A=T_{\Bbbk}(H\otimes V)$ for a finite-dimensional vector space $V$. Then, by standard arguments one can show that both $(\Omega^\bullet(A),d)$
		and $(\operatorname{DR}_H^\bullet(A),d)$  are acyclic, that is
		$$
		H^n(\Omega^\bullet(A),d)
		=
		H^n(\operatorname{DR}_H^\bullet(A),d)
		=
		\begin{cases}
			\Bbbk,&n=0,\\
			0,&n>0.
		\end{cases}
		$$
For $H=\Bbbk$, this is the standard Euler-contraction argument for free associative algebras (see \cite{CEG} and \cite[Section 2]{DSKV2015}). For $H=\Bbbk[\partial]$, the corresponding noncommutative de Rham and variational complexes are treated in \cite[Section 3]{DSKV2015}. For $H=\Bbbk[\mathcal{S},\mathcal{S}^{-1}]$, they are treated in \cite[Section 6]{FV2023}.
	\end{example}

To conclude this subsection, we introduce several $A$-bimodule structures on $H^{\otimes m}\otimes_H A^{\otimes n}$ ($m,n\geq 1$) that generalize the bimodule structure given in \eqref{star brak} for the case $m=1$.
 For any  $1\leq i\leq m$ and $0\leq j\leq n-1$, set
	\begin{equation}\label{def of star brak}
		\begin{aligned}
			b\star_{(i,j)}\chi
			&=(f_1\otimes\cdots\otimes {f_{i}}_{(1)}\otimes\cdots\otimes f_m)
			\otimes_H\bigl(a_1\otimes\cdots\otimes({f_{i}}_{(-2)}b)a_{j+1}
			\otimes\cdots\otimes a_n\bigr),\\
			\chi\star_{(i,j)}b
			&=(f_1\otimes\cdots\otimes  {f_{i}}_{(1)}\otimes\cdots\otimes f_m)
			\otimes_H\bigl(a_1\otimes\cdots\otimes
			a_{n-j}({f_{i}}_{(-2)}b)\otimes \cdots\otimes a_n\bigr),
		\end{aligned}
	\end{equation}
	where $\chi=(f_1\otimes\cdots\otimes f_m)\otimes_H
	(a_1\otimes\cdots\otimes a_n)$, $b\in A$. Then,  $\star_{(i,j)}$  makes $H^{\otimes m}\otimes_H A^{\otimes n}$  an $A$-bimodule. These bimodule structures will be used frequently in the sequel. Note that $\star_{(2,0)}$ has already been used in \cite[(4.17)]{BW}.
	\subsection{\texorpdfstring{Lie $H$-pseudoalgebras and Poisson $H$-pseudoalgebras}{ Lie  H-pseudoalgebras and Poisson H-pseudoalgebras}}
Let $L$ be an  $H$-module and $[-*-]:L \otimes L \to (H \otimes H) \otimes_H L$ a linear map. The compositions $[-*[-*-]]$ and $[[-*-]*-]$
	are defined by \cite{BDK}
	\begin{equation*}
		\begin{aligned}
			&[[a * b] * c] = \sum_{i,k} (f_i f_{ik(1)} \otimes g_i f_{ik(2)} \otimes g_{ik}) \otimes_H d_{ik} \in H^{\otimes 3} \otimes_H L,\\
			&[c * [a * b]] = \sum_{i,k} (f_{ik}^\prime \otimes f_i {g_{ik_{(1)}}^\prime} \otimes g_i {g_{ik_{(2)}}^\prime}) \otimes_H d_{ik}^\prime \in H^{\otimes 3} \otimes_H L,\ \ a, b, c\in L,
		\end{aligned}
	\end{equation*}
	respectively, where
	$$
	[a * b] = \sum_i (f_i \otimes g_i) \otimes_H d_i, \quad
	[d_i * c]  = \sum_k (f_{ik} \otimes g_{ik}) \otimes_H d_{ik}, \quad [c * d_i] = \sum_k (f_{ik}^\prime \otimes g_{ik}^\prime) \otimes_H d_{ik}^\prime.
	$$
	\begin{definition}[{\cite{BDK}}]
		A Lie $H$-pseudoalgebra is a left $H$-module $V$, equipped with a linear map
		$[-*-]: V \otimes V \to (H \otimes H) \otimes_H V$ satisfying, for any  $a,b,c \in V$ and $f,g \in H$:
		\begin{eqnarray}
			&&\text{$H^{\otimes 2}$-linearity:}\quad
			[fa * gb] = ((f \otimes g) \otimes_H 1_H)[a * b],\label{linear of h2}\\
			&&\text{Skew-symmetry:}\quad
			[b * a] = -(\sigma_2 \otimes_H \mathrm{Id})[a * b],\label{skew symmetry}\\
			&&\text{Jacobi identity:}\quad
			[a * [b * c]] - (\sigma_2  \otimes_H \mathrm{Id})[b * [a * c]] = [[a * b] * c].\label{jacobi}
		\end{eqnarray}
	\end{definition}
	\begin{remark}
		One can check that the Jacobi identity \eqref{jacobi} is  equivalent to
		\begin{equation}\label{jacobi prime}
			[a * [b * c]]+(\sigma_3 \otimes_H \mathrm{Id})[b * [c * a]]+(\sigma_3^2  \otimes_H \mathrm{Id})[c * [a * b]]=0.
		\end{equation}
	\end{remark}
Poisson $H$-pseudoalgebras are defined as follows.
	\begin{definition}\label{defPoissonHpseudo} ({\cite{BW}}).
		An $H$-differential commutative algebra $V$ is  a Poisson $H$-pseudoalgebra if it is a Lie $H$-pseudoalgebra, and
		satisfies
		\begin{equation}\label{def of leib of dpp}
			[a*(bc)]=[a*b]\star_{(2,0)}c+b\star_{(2,0)}[a*c],\quad a,b,c\in V,
		\end{equation}
		where $\star_{(2,0)}$ is given in \eqref{def of star brak}.
	\end{definition}

	\section{Double  Poisson \texorpdfstring{$H$}{H}-pseudoalgebras}\label{secDPHP}

We introduce $n$-fold $H$-pseudobrackets on $H$-differential algebras and define double
Poisson $H$-pseudoalgebras. Then we show that double
Poisson $H$-pseudoalgebras induce
Poisson $H$-pseudoalgebra structures on their representation
algebras.
Throughout this section, $A$ is an $H$-differential algebra.

	\subsection{\texorpdfstring{$n$}{n}-fold  \texorpdfstring{$H$}{H}-pseudobrackets}
We begin with the definition of the $n$-fold $H$-pseudobrackets, which turn out to be $n$-brackets of Van den Bergh in the case $H=\Bbbk$  and  $n$-fold $\lambda$-brackets of De Sole, Kac and Valeri  in the case  $H=\Bbbk[\partial]$. For details see Example \ref{rem of bracket} and Example \ref{rem of conf bracket} below.
	\begin{definition}\label{def of dou pse bra}
		An $n$-fold  $H$-pseudobracket on $A$  is a linear map $$\ldb-* \cdots*- \rdb:A^{\otimes n} \to H^{\otimes n}\otimes_H A^{\otimes n}$$
		satisfying  the following conditions.

		{\rm (i)} It  is $H^{\otimes n}$-linear, that is, for any $a_1,\cdots,a_n\in A$ and $h_1,\cdots,h_n\in H$,
		\begin{equation}\label{v1}
			\ldb h_1a_1* \cdots*h_na_n \rdb=((h_1\otimes \cdots\otimes h_n)\otimes_H 1_H)\ldb a_1* \cdots*a_n \rdb.
		\end{equation}

		{\rm (ii)} It is cyclically skewsymmetric, that is, for any $a_1,\cdots,a_n\in A$,
		\begin{equation}\label{v2}
			\ldb a_1* \cdots*a_n \rdb=(-1)^{n+1}(\sigma_n\otimes_H\sigma_n)(\ldb a_{\sigma_n(1)}* \cdots*a_{\sigma_n(n)} \rdb),
		\end{equation}
		where  the action of the cyclic permutation $\sigma_n=(1,2,\cdots,n)$ is given in \eqref{action of sym}.

		{\rm (iii)}  It satisfies  the Leibniz rule for the last argument, that is,  for any $a_1,\cdots,a_{n-1},b,c\in A$,
		\begin{equation}\label{v3}
			\ldb {a_1}*\cdots *{a_{n-1}}* (bc)\rdb =b\star_{(n,0)}\ldb {a_1}*\cdots {a_{n-1}}* c\rdb +\ldb {a_1}*\cdots* {a_{n-1}}*b\rdb \star_{(n,0)}c,
		\end{equation}
		where $\star_{(n,0)}$ is given in \eqref{def of star brak}.
	\end{definition}
	\begin{remark}
		By \eqref{v2} and \eqref{v3}, for any $1\le i\le n$ we have the following Leibniz rule:
		\begin{equation*}
			\ldb {a_1}*\cdots *a_ib*\cdots* a_n\rdb =a_i\star_{(i,i)}\ldb {a_1}*\cdots*b*\cdots *a_{n}\rdb +\ldb {a_1}*\cdots* a_{n}\rdb \star_{(i,n-i)}b,
		\end{equation*}
		where if $\star_{(n,n)}$ appears, it should be understood as $\star_{(n,0)}$.
	\end{remark}
Now, when $H$ is one of the special cocommutative Hopf algebras $\Bbbk$, $\Bbbk[\partial]$, and $\Bbbk[\mathcal S,\mathcal S^{-1}]$, we obtain the following examples.

\begin{example}\label{rem of bracket}
	Assume that $H=\Bbbk$. Let $\ldb-,\cdots,- \rdb:A^{\otimes n} \to A^{\otimes n}$ be the composition of an $n$-fold $\Bbbk$-pseudobracket  $\ldb-* \cdots*- \rdb:A^{\otimes n} \to \Bbbk^{\otimes n}\otimes_\Bbbk A^{\otimes n}$  on $A$ with the canonical isomorphism  $\Bbbk^{\otimes n}\otimes_\Bbbk A^{\otimes n}\cong A^{\otimes n}$ of vector spaces. Then,
\begin{eqnarray*}
		\ldb a_1,\cdots,a_n \rdb=(-1)^{n+1}\sigma_n(\ldb a_{\sigma_n(1)}, \cdots,a_{\sigma_n(n)} \rdb)\ \ \text{and}\\
		\ldb {a_1},\cdots ,{a_{n-1}}, (bc)\rdb
		=b\star_{0}\ldb {a_1},\cdots ,{a_{n-1}}, c\rdb
		+\ldb {a_1},\cdots, {a_{n-1}},b\rdb \star_{0}c
\end{eqnarray*} hold,
		where $\star_{0}$ is given in \eqref{star brak} and $a_1,\cdots,a_n,b,c\in A$.
		So, an $n$-fold $\Bbbk$-pseudobracket on $A$ can be regarded as an $n$-bracket on $A$ given in \cite{VdB}, and vice versa.
\end{example}

\begin{example}\label{rem of conf bracket}
Assume that $H=\Bbbk[\partial]$. Then Lemma \ref{lem of fouri map} yields a linear isomorphism from
	${\Bbbk[\partial]}^{\otimes n}\otimes_{\Bbbk[\partial]} A^{\otimes n}$ to
	$A^{\otimes n}[\lambda_1,\ldots,\lambda_{n-1}]$ given by
	$$
	(\partial^{m_1}\otimes\cdots\otimes\partial^{m_{n-1}}\otimes1_{\Bbbk[\partial]})
	\otimes_{\Bbbk[\partial]} \chi
	\mapsto \chi(-\lambda_1)^{m_1}\cdots (-\lambda_{n-1})^{m_{n-1}},
	$$
	where $m_1,\ldots,m_{n-1}\in \mathbb{Z}_{+}$ and $\chi\in A^{\otimes n}$.
	For any $m_{n}\in \mathbb{Z}_{+}$, by \eqref{def of hopf UEA} we have
	\begin{eqnarray*}
		&&(\partial^{m_1}\otimes\cdots\otimes\partial^{m_{n-1}}\otimes\partial^{m_{n}})
		\otimes_{\Bbbk[\partial]} \chi\\
		&=&(\partial^{m_1}\otimes\cdots\otimes\partial^{m_{n-1}}\otimes\partial^{m_n-1})
		\otimes_{\Bbbk[\partial]} (\partial\chi)\\
		&&-\sum_{i=1}^{n-1}(\partial^{m_1}\otimes\cdots\otimes \partial^{m_i+1}\otimes \cdots\otimes\partial^{m_{n-1}}\otimes \partial^{m_n-1})
		\otimes_{\Bbbk[\partial]} \chi\\
		&=&\cdots=\sum_{k_1+\cdots+k_n=m_n}(-1)^{k_1+\cdots+k_n}(\partial^{m_1+k_1}\otimes\cdots\otimes\partial^{m_{n-1}+k_{n-1}}\otimes 1_{\Bbbk[\partial]})
		\otimes_{\Bbbk[\partial]} (\partial^{k_n}\chi).
	\end{eqnarray*}
	Thus, this isomorphism sends $(\partial^{m_1}\otimes\cdots\otimes\partial^{m_{n-1}}\otimes\partial^{m_{n}})
	\otimes_{\Bbbk[\partial]} \chi$ to $\chi(-\lambda_1)^{m_1}\cdots (-\lambda_{n-1})^{m_{n-1}}(\partial+\lambda_1+\cdots+\lambda_{n-1})^{m_n}$.

	 Let $\ldb-_{\lambda_1}\cdots_{\lambda_{n-1}}-\rdb:A^{\otimes n} \to A^{\otimes n}[\lambda_1,\cdots,\lambda_{n-1}]$ be the composition of an $n$-fold $\Bbbk[\partial]$-pseudobracket  $\ldb-* \cdots*- \rdb:A^{\otimes n} \to {\Bbbk[\partial]}^{\otimes n}\otimes_{\Bbbk[\partial]} A^{\otimes n}$  on $A$ with this isomorphism. Then, \eqref{v1}, \eqref{v2} and \eqref{v3} turn out to be
	$$
	\ldb {a_1}_{\lambda_1}\cdots(\partial a_{i})_{\lambda_i}\cdots {a_{n-1}}_{\lambda_{n-1}} a_n\rdb  
	=-\lambda_i\ldb {a_1}_{\lambda_1}\cdots {a_{n-1}}_{\lambda_{n-1}} a_n\rdb  ,\quad i=1,\cdots,n-1,
	$$
	$$
	\ldb {a_1}_{\lambda_1}\cdots {a_{n-1}}_{\lambda_{n-1}} (\partial a_n)\rdb  
	=(\partial+ \lambda_1+\cdots+\lambda_{n-1})\ldb {a_1}_{\lambda_1}\cdots {a_{n-1}}_{\lambda_{n-1}} a_n\rdb  ,
	$$
	$$
	\ldb {a_1}_{\lambda_1}\cdots {a_{n-1}}_{\lambda_{n-1}} (bc)\rdb  
	=b\star_0\ldb {a_1}_{\lambda_1}\cdots {a_{n-1}}_{\lambda_{n-1}} c\rdb  
	+\ldb {a_1}_{\lambda_1}\cdots {a_{n-1}}_{\lambda_{n-1}} b\rdb  \star_0c,
	$$
	$$
	\ldb{a_1}_{\lambda_1}\cdots_{\lambda_{n-1}}{a_n}\rdb  
	=(-1)^{n-1}\sigma_n\ldb {a_{\sigma_n(1)}}_{\lambda_{\sigma_n(1)}}\cdots_{\lambda_{\sigma_n(n-1)}} {a_{\sigma_n(n)}}\rdb  
	\big|_{\lambda_n=-\partial-\lambda_1-\cdots-\lambda_{n-1}},
	$$
	where $a_1,\cdots,a_n,b,c\in A$.
	Therefore, an $n$-fold $\Bbbk[\partial]$-pseudobracket on $A$ can be regarded as a cyclically skew-symmetric $n$-fold $\lambda$-bracket on $A$ in \cite{DSKV2015}, and vice versa.
\end{example}

\begin{example}\label{rem of mul bracket}
	Assume that $H=\Bbbk[\mathcal S,\mathcal S^{-1}]$.  Lemma \ref{lem of fouri map} yields an isomorphism from
	${\Bbbk[\mathcal S,\mathcal S^{-1}]}^{\otimes n}\otimes_{\Bbbk[\mathcal S,\mathcal S^{-1}]} A^{\otimes n}$ to
	$A^{\otimes n}[\lambda_1^{\pm1},\ldots,\lambda_{n-1}^{\pm1}]$ given by
	$$
	(\mathcal S^{m_1}\otimes\cdots\otimes \mathcal S^{m_{n-1}}\otimes1_{\Bbbk[\mathcal S,\mathcal S^{-1}]})
	\otimes_{\Bbbk[\mathcal S,\mathcal S^{-1}]} \chi
	\mapsto
	\lambda_1^{-m_1}\cdots\lambda_{n-1}^{-m_{n-1}}\chi,
	$$
	where $m_1,\ldots,m_{n-1}\in \mathbb{Z}$ and $\chi\in A^{\otimes n}$.
	Similarly, for any $m_{n}\in \mathbb{Z}$, by \eqref{def of hopf GA} one can show that this isomorphism sends $(\mathcal S^{m_1}\otimes\cdots\otimes\mathcal S^{m_{n-1}}\otimes\mathcal S^{m_{n}})
	\otimes_{\Bbbk[\mathcal S,\mathcal S^{-1}]} \chi$ to $\chi\lambda_1^{-m_1}\cdots\lambda_{n-1}^{-m_{n-1}}(\mathcal S\lambda_1\cdots\lambda_{n-1})^{m_n}$.
	
	 Let $\ldb-_{\lambda_1}\cdots_{\lambda_{n-1}}-\rdb:A^{\otimes n} \to A^{\otimes n}[\lambda_1^{\pm1},\cdots,\lambda_{n-1}^{\pm1}]$ be the composition of an $n$-fold $\Bbbk[\mathcal S,\mathcal S^{-1}]$-pseudobracket  $\ldb-* \cdots*- \rdb:A^{\otimes n} \to {\Bbbk[\mathcal S,\mathcal S^{-1}]}^{\otimes n}\otimes_{\Bbbk[\mathcal S,\mathcal S^{-1}]} A^{\otimes n}$  on $A$ with this isomorphism. Then, \eqref{v1}, \eqref{v2} and \eqref{v3} turn out to be
	$$
	\ldb {a_1}_{\lambda_1}\cdots(\mathcal S a_{i})_{\lambda_i}\cdots {a_{n-1}}_{\lambda_{n-1}} a_n\rdb  
	=\lambda_i^{-1}\ldb {a_1}_{\lambda_1}\cdots {a_{n-1}}_{\lambda_{n-1}} a_n\rdb  ,\quad i=1,\cdots,n-1,
	$$
	$$
	\ldb {a_1}_{\lambda_1}\cdots {a_{n-1}}_{\lambda_{n-1}} (\mathcal S a_n)\rdb  
	=(\mathcal S \lambda_1\cdots\lambda_{n-1})\ldb {a_1}_{\lambda_1}\cdots {a_{n-1}}_{\lambda_{n-1}} a_n\rdb  ,
	$$
	$$
	\ldb {a_1}_{\lambda_1}\cdots {a_{n-1}}_{\lambda_{n-1}} (bc)\rdb  
	=b\star_0\ldb {a_1}_{\lambda_1}\cdots {a_{n-1}}_{\lambda_{n-1}} c\rdb  
	+\ldb {a_1}_{\lambda_1}\cdots {a_{n-1}}_{\lambda_{n-1}} b\rdb  \star_0c,
	$$
	$$
	\ldb{a_1}_{\lambda_1}\cdots_{\lambda_{n-1}}{a_n}\rdb  
	=(-1)^{n-1}\sigma_n\ldb {a_{\sigma_n(1)}}_{\lambda_{\sigma_n(1)}}\cdots_{\lambda_{\sigma_n(n-1)}} {a_{\sigma_n(n)}}\rdb  
	\big|_{\lambda_n=\mathcal S^{-1}\lambda_1^{-1}\cdots\lambda_{n-1}^{-1}},
	$$
	where $a_1,\cdots,a_n,b,c\in A$. Therefore, an $n$-fold $\Bbbk[ \mathcal S,\mathcal S^{-1}]$-pseudobracket on $A$ can be regarded as such  a linear map from $A^{\otimes n}$ to $A^{\otimes n}[\lambda_1^{\pm1},\cdots,\lambda_{n-1}^{\pm1}] $, and vice versa.
\end{example}
By the identification $H\otimes_H A\cong A$ it follows  that a $1$-fold $H$-pseudobracket is a derivation of $A$ commuting with $H$. In the sequel we call a 2-fold (resp. 3-fold) $H$-pseudobracket  a double (resp. triple) $H$-pseudobracket. Note that a linear map $\ldb-*- \rdb$  from $A^{\otimes 2}$ to $H^{\otimes 2}\otimes_H A^{\otimes 2}$ is a  double $H$-pseudobracket on $A$
	 if and only if it satisfies the following three conditions.
	\begin{equation}\label{def of H2 linear}
		\ldb fa* gb \rdb=(f\otimes g)\otimes_H 1_H(\ldb a* b \rdb).
	\end{equation}
	\begin{equation}\label{def of cyc sym}
		\ldb a* b \rdb=-(\sigma_2\otimes_H\sigma_2)(\ldb b* a \rdb),
	\end{equation}
	\begin{equation}\label{def of leibniz}
		\ldb {a}* bc\rdb =b\star_{(2,0)}\ldb {a}* c\rdb +\ldb a*b\rdb \star_{(2,0)}c.
	\end{equation}
	Moreover, by \eqref{def of cyc sym} and \eqref{def of leibniz}  we have
	\begin{equation}\label{def of leibniz left}
		\ldb bc* a\rdb =b\star_{(1,1)}\ldb c* a\rdb +\ldb b*a\rdb \star_{(1,1)}c.
	\end{equation}

Now we consider the construction of triple $H$-pseudobrackets from double $H$-pseudobrackets. Let $\ldb-*-\rdb$ be a double $H$-pseudobracket on $A$. Set
 \begin{equation}\label{def of L bracket}
		\ldb a, \chi\rdb_L:=\sum (f_1{f_2}_{(-1)}\otimes h_1\otimes\cdots\otimes h_n)\otimes_H ({f_2}_{(2)}c_1\otimes {f_2}_{(3)}c_2\otimes b_2\otimes \cdots \otimes b_n),
	\end{equation}
where
 $a\in A$, $\chi=(h_1\otimes\cdots\otimes h_n )\otimes_H (b_1\otimes \cdots \otimes b_n)\in H^{\otimes n}\otimes_H A^{\otimes n}$, and $\ldb a*b_1\rdb= \sum (f_1\otimes f_2)\otimes_H (c_1\otimes c_2)$. For any $g\in H$, by \eqref{def of H2 linear} and \eqref{n m tau} we have
	\begin{eqnarray*}
		&&\ldb a,(h_1\otimes\cdots\otimes h_n )\otimes_H g(b_1\otimes \cdots \otimes b_n)\rdb_L\\
		&=&\sum (f_1{(g_{(1)}f_2)}_{(-1)}\otimes h_1\otimes\cdots\otimes h_n)\otimes_H ({(g_{(1)}f_2)}_{(2)}c_1\otimes {(g_{(1)}f_2)}_{(3)}c_2\otimes g_{(2)}b_2\otimes \cdots \otimes g_{(n)}b_n)\\
		&=&\sum (f_1{f_2}_{(-1)}g_{(-1)}\otimes h_1\otimes\cdots\otimes h_n)\otimes_H g_{(2)}({f_2}_{(2)}c_1\otimes {f_2}_{(3)}c_2\otimes b_2\otimes \cdots \otimes b_n)\\
		&=&\sum (f_1{f_2}_{(-1)}\otimes h_1g_{(1)}\otimes\cdots\otimes h_ng_{(n)})\otimes_H ({f_2}_{(2)}c_1\otimes {f_2}_{(3)}c_2\otimes b_2\otimes \cdots \otimes b_n)\\
		&=&\ldb a,(h_1\otimes\cdots\otimes h_n )g\otimes_H(b_1\otimes \cdots \otimes b_n)\rdb_L,
	\end{eqnarray*}
	 which implies that \eqref{def of L bracket} is well-defined. Hence we get a linear map $\ldb-,-\rdb_L$: $A\otimes (H^{\otimes n}\otimes_H A^{\otimes n})\to H^{\otimes n+1}\otimes_H A^{\otimes n+1}$, which will be used to construct triple $H$-pseudobrackets on $A$ as the following result shows.
	\begin{proposition}\label{prop of triple}
		Let $\ldb-*-\rdb$ be a double $H$-pseudobracket on $A$. Then the trilinear map
		$\ldb-*-*-\rdb: A^{\otimes 3}\to H^{\otimes 3}\otimes_H A^{\otimes 3}$
		given by
		\begin{equation}\label{def of jacobi}
			\ldb a*b*c\rdb:=\ldb a*\ldb b*c\rdb \rdb_L+(\sigma_3\otimes_H\sigma_3)(\ldb b*\ldb c*a\rdb \rdb_L)+(\sigma_3^2\otimes_H\sigma_3^2)(\ldb c*\ldb a*b\rdb \rdb_L).
		\end{equation}  is a triple $H$-pseudobracket on $A$.
	\end{proposition}
	\begin{proof}
		The cyclic skewsymmetry \eqref{v2} of $\ldb-*-*-\rdb$ follows from definition \eqref{def of jacobi}. The $H^{\otimes 3}$-linearity \eqref{v1} of  $\ldb-*-*-\rdb$ follows from \eqref{def of H2 linear} of  $\ldb-*-\rdb$.

		For any $a,b,c,d\in A$, write  $$\ldb a*c\rdb=\sum(f\otimes1)\otimes_H(u\otimes v),\quad
		\ldb b*d\rdb=\sum(g\otimes1)\otimes_H(x\otimes y).$$
		Then by \eqref{def of leibniz} and \eqref{def of L bracket} we have
		\begin{eqnarray*}
			\ldb a*\ldb b*cd\rdb\rdb_L&=&\ldb a*\ldb b*c\rdb\rdb_L\star_{(3,0)}d
			+c\star_{(3,0)}\ldb a*\ldb b*d\rdb\rdb_L\\
			&&+\sum(f\otimes g\otimes1)\otimes_H(u\otimes vx\otimes y),
		\end{eqnarray*}
		\begin{eqnarray*}
			&&(\sigma_3\otimes_H\sigma_3) (\ldb b*\ldb cd*a\rdb\rdb_L)\\
			&=&(\sigma_3\otimes_H\sigma_3) (\ldb b*\ldb c*a\rdb\rdb_L)\star_{(3,0)}d+c\star_{(3,0)}(\sigma_3\otimes_H\sigma_3) (\ldb b*\ldb d*a\rdb\rdb_L)\\
			&&-\sum(f\otimes g\otimes1)\otimes_H(u\otimes vx\otimes y),
		\end{eqnarray*}
		and
		\begin{eqnarray*}
			&&(\sigma_3^2\otimes_H\sigma_3^2)(\ldb cd*\ldb a*b\rdb\rdb_L)\\
			&=&(\sigma_3^2\otimes_H\sigma_3^2)(\ldb c*\ldb a*b\rdb\rdb_L)\star_{(3,0)}d
			+c\star_{(3,0)}(\sigma_3^2\otimes_H\sigma_3^2)(\ldb d*\ldb a*b\rdb\rdb_L).
		\end{eqnarray*}
		Adding the three identities proves the Leibniz rule \eqref{v3}  for $\ldb-*-*-\rdb$.
	\end{proof}
\begin{remark}\label{remtriplebracket} By Example \ref{rem of bracket},
Proposition \ref{prop of triple} is a generalization of \cite[Proposition 2.3.1]{VdB} for the case $H=\Bbbk$. If $H=\Bbbk[\partial]$ then for any $a,b,c\in A$ we can write
			   $$\ldb b*c\rdb=\sum(p_2[\partial]\otimes1_{\Bbbk[\partial]})\otimes_{\Bbbk[\partial]}(x\otimes y), \quad \ldb a*x\rdb=\sum(p_1[\partial]\otimes1_h)\otimes_{\Bbbk[\partial]}(u\otimes v),
			$$
	and hence, by (\ref{def of L bracket}) we have  $$\ldb a*\ldb b*c\rdb\rdb_L=\sum (p_1[\partial]\otimes p_2[\partial]\otimes1)\otimes_{\Bbbk[\partial]} (u\otimes v\otimes y).$$ Therefore,  by Example \ref{rem of conf bracket},  Proposition \ref{prop of triple} is a generalization of  \cite[Lemma 3.4]{DSKV2015} for the case $H=\Bbbk[\partial]$.
\end{remark}

\subsection{Double Poisson \texorpdfstring{$H$}{H}-pseudoalgebras}
By Proposition \ref{prop of triple} we have the following definition.

	\begin{definition}\label{def of double Poisson H pseudoalgebra}
		A double Poisson $H$-pseudoalgebra is an $H$-differential algebra $A$, equipped with a double  $H$-pseudobracket $\ldb-*-\rdb$ such that $\ldb-*-*-\rdb=0$, where $\ldb-*-*-\rdb$ is given by \eqref{def of jacobi}. The identity  $\ldb a*b*c\rdb=0$ is called the double Jacobi identity associated to $\ldb-*-\rdb$.
	\end{definition}
	We have the following examples.
	\begin{example}\label{ExampDPHPDPADPVA}
		By Remark \ref{remtriplebracket} and  Example \ref{rem of bracket}, we obtain
		a  double Poisson $\Bbbk$-pseudoalgebra is a double Poisson algebra in \cite{VdB}, and vice versa.
			By Remark \ref{remtriplebracket} and Example \ref{rem of conf bracket}, we obtain a  double Poisson $\Bbbk[\partial]$-pseudoalgebra is a double Poisson vertex algebra in \cite{DSKV2015}, and vice versa.
			\end{example}

	\begin{example}\label{ExampDPHPDMPVA}
		Similarly to  Example \ref{ExampDPHPDPADPVA}, one can show that a  double Poisson $\Bbbk[\mathcal S,\mathcal S^{-1}]$-pseudoalgebra is  a double multiplicative Poisson vertex algebra in \cite{CW,FV2023}, and vice versa.
	\end{example}

\begin{example}
Let $A:=T_{\Bbbk}(H\otimes\Bbbk w)$, where $H=U(\mathfrak{g})$ for a Lie algebra $\mathfrak{g}$. Let $z\in \mathfrak{g}$.
We have the  double $U(\mathfrak{g})$-pseudobracket $\ldb-*-\rdb$ on $A$ determined uniquely by
$$
\ldb w*w\rdb
=(1_H\otimes1_H)\otimes_H(w\otimes1_A-1_A\otimes w)
+(1_H\otimes z)\otimes_H(1_A\otimes1_A)
$$
via \eqref{def of H2 linear} and \eqref{def of leibniz}. Moreover, by $S(z)=-z$ it follows that  $\ldb-*-\rdb$ satisfies \eqref{def of cyc sym}. For the triple $U(\mathfrak{g})$-pseudobracket $\ldb-*-*-\rdb$ given by Proposition \ref{prop of triple},  by
$\Delta(z)=z\otimes1_{U(\mathfrak{g})}+1_{U(\mathfrak{g})}\otimes z$ it follows that $\ldb w*w*w\rdb=0$, and hence $\ldb-*-\rdb$ satisfies the double Jacobi identity, that is, $A$ is a double Poisson $U(\mathfrak{g})$-pseudoalgebra.  In particular, for $H=\Bbbk[\partial]=U(\Bbbk \partial)$ and
$z=c\partial$, we get the double Poisson vertex algebra given in \cite[(3.62)]{DSKV2015} by replacing $w$ by $-w$.
\end{example}
	\begin{example}\label{example 1}
	For any $f\in H$, $A=T_{\Bbbk}\bigl(H\otimes(\Bbbk v\oplus\Bbbk u)\bigr)$ is a double Poisson $H$-pseudoalgebra with the double $H$-pseudobracket $\ldb-*-\rdb_f$ defined by
		\begin{equation}\label{def of bracket in double quiver}
			\ldb v*u\rdb_f=(f\otimes1_H)\otimes_H(1_{A}\otimes1_{A}),
			\quad \ldb v*v\rdb_f=\ldb u*u\rdb_f=0.
		\end{equation}
		When $H=\Bbbk$ and $f=1_H$, this is the canonical double Poisson algebra \cite[Theorem 6.3.1]{VdB} on
			the path algebra of the double of the quiver with one vertex
			and one loop.
	\end{example}

	We proceed to show that a double Poisson $H$-pseudoalgebra  induces a  Poisson $H$-pseudoalgebra structure on its representation algebras.
	Recall that the representation algebra $A_\ell$ $(\ell\ge1)$ is the
	commutative algebra generated by $a_{ij}$, for $a\in A$ and
	$1\le i,j\le \ell$, subject to \cite{VdB}
	\begin{equation}\label{def of coord ring}
		(ka)_{ij}=ka_{ij},\quad
		(a+b)_{ij}=a_{ij}+b_{ij},\quad
		(1_A)_{ij}=\delta_{ij},\quad
		(ab)_{ij}=\sum_{t=1}^\ell a_{it}b_{tj},
	\end{equation}
	where $k\in\Bbbk$, $a,b\in A$.
	Note that $A_\ell$ is an $H$-differential algebra induced by the action
	\begin{equation}\label{def of h on coor}
		h(a_{ij})=(ha)_{ij},\quad h\in H
	\end{equation}
via \eqref{def of differential}. For any
	$\chi=(f_1\otimes\cdots\otimes f_n)\otimes_H
	(b_1\otimes\cdots\otimes b_n)\in H^{\otimes n}\otimes_H A^{\otimes n}$, set
	$$
	\chi_{i_1j_1,\ldots,i_nj_n}
	=\sum(f_1\otimes\cdots\otimes f_n)\otimes_H
	(b_1)_{i_1j_1}\cdots(b_n)_{i_nj_n}\in H^{\otimes n}\otimes_H A_\ell,
	$$
	which is well defined due to \eqref{def of h on coor} and \eqref{def of differential}.  In particular, if $n=2$ then
	\begin{equation*}\label{k1}
		((f\otimes g)\otimes_H (u\otimes v))_{kj,im}=(f\otimes g)\otimes_H u_{kj}v_{im}.
	\end{equation*}

Recall Poisson $H$-pseudoalgebras given in Definition \ref{defPoissonHpseudo}.  Now we prove the following result of Kontsevich-Rosenberg type.
	\begin{theorem}\label{theo of ppa on cor}
		Let $(A, \ldb-*-\rdb)$ be a double Poisson $H$-pseudoalgebra. Then there is a unique Poisson $H$-pseudoalgebra structure $\{-*-\}_\ell$ on its  representation algebra $A_\ell$  such that
		\begin{equation}\label{def of ppa on coor}
			\{a_{ij}*b_{km}\}_\ell
			=\bigl(\ldb a*b\rdb\bigr)_{kj,im}, \quad a,b\in A.
		\end{equation}
	\end{theorem}

	\begin{proof} Since $a_{ij}\ (a\in A) $ are generators of $A_\ell$ as an algebra,  one defines $\{a*b\}_\ell$ $(a, b\in A_\ell)$ using \eqref{def of ppa on coor}, \eqref{def of leib of dpp} and \eqref{skew symmetry}. Indeed, by \eqref{def of leibniz}, \eqref{def of coord ring} and \eqref{def of leib of dpp}, for any $a,b,c\in A$ we have
		\begin{eqnarray*}
			\{a_{ij}*(bc)_{km}\}_\ell
			&=&\bigl(b\star_{(2,0)}\ldb a*c\rdb
			+\ldb a*b\rdb\star_{(2,0)}c\bigr)_{kj,im}\\
			&=&\sum_{t=1}^\ell
			\bigl(b_{kt}\star_{(2,0)}\{a_{ij}*c_{tm}\}_\ell
			+\{a_{ij}*b_{kt}\}_\ell\star_{(2,0)}c_{tm}\bigr)\\
			&=&\{a_{ij}*\sum_{t=1}^\ell
			b_{kt}c_{tm}\}_\ell.
		\end{eqnarray*}
		So, $\{-*-\}_\ell$ is well-defined.

It remains to check that $\{-*-\}_\ell$  is a Poisson $H$-pseudoalgebra structure on $A_\ell$. By \eqref{def of H2 linear} and \eqref{def of cyc sym} we obtain for any $a,b\in A$, $f,g\in H$ that
		$$
\{f(a_{ij})*g(b_{km})\}_\ell
=((f\otimes g)\otimes_H1_H)\{a_{ij}*b_{km}\}_\ell,
$$
$$
\{a_{ij}*b_{km}\}_\ell
=-(\sigma_2\otimes_H\id)\{b_{km}*a_{ij}\}_\ell.
$$
		Induction on word length proves \eqref{linear of h2} and \eqref{skew symmetry} for $\{-*-\}_\ell$. The Leibniz identity \eqref{def of leib of dpp} for $\{-*-\}_\ell$ holds by construction.

		We proceed to prove that \eqref{jacobi prime} holds. By an analogue of Proposition \ref{prop of triple} for Poisson $H$-pseudoalgebras  it suffices to verify \eqref{jacobi prime} on generators. By \eqref{def of leib of dpp}, \eqref{def of ppa on coor}, \eqref{def of L bracket} and \eqref{def of cyc sym} we have
		$$
		\{a_{ij}*\{b_{km}*c_{rs}\}_\ell\}_\ell
		=\bigl(\ldb a*\ldb b*c\rdb\rdb_L\bigr)_{rj,im,ks}-(\sigma_{(2,3)}\otimes_H\id)
		\bigl(\ldb a*\ldb c*b\rdb\rdb_L\bigr)_{kj,is,rm}.
		$$
		Therefore, we obtain
		\begin{eqnarray*}
			&&\{a_{ij}*\{b_{km}*c_{rs}\}_\ell\}_\ell
			+(\sigma_3\otimes_H\id)
			\{b_{km}*\{c_{rs}*a_{ij}\}_\ell\}_\ell+(\sigma_3^2\otimes_H\id)
			\{c_{rs}*\{a_{ij}*b_{km}\}_\ell\}_\ell\\
			&=&
			\bigl(\ldb a*b*c\rdb\bigr)_{rj,im,ks}
			-(\sigma_{(23)}\otimes_H\id)
			\bigl(\ldb a*c*b\rdb\bigr)_{kj,is,rm}=0
		\end{eqnarray*}
       as required.
	\end{proof}
\begin{remark}\label{rem of representation}
	For $H=\Bbbk$, $H=\Bbbk[\partial]$ and
	$H=\Bbbk[\mathcal{S},\mathcal{S}^{-1}]$, Theorem
	\ref{theo of ppa on cor} is, respectively,
	\cite[Proposition 7.5.1]{VdB}, \cite[Theorem 3.22]{DSKV2015}, and
	\cite[Theorem 5.1]{FV2023}.
\end{remark}

To close this section we give a module structure on a suitable quotient of a double Poisson $H$-pseudoalgebra for later use in Section \ref{secDPHPHamiltoniansys}.
	Let $(A, \ldb-*-\rdb)$ be a double Poisson $H$-pseudoalgebra. Consider the quotient $\textstyle\int A:=A/([A,A]+H_+ A)$. Denote by $\textstyle\int a$ the image of $a\in A$ in $\int A$. Then we have the following result, which is essential for the construction of
	Hamiltonian equations
	associated with double Poisson $H$-pseudoalgebras.

	\begin{proposition}\label{prop of lie alg and modu} Keep notations as above.
		\begin{enumerate}
\item There is  a bilinear operation from  $(\textstyle\int A)\otimes A$ to $A$ given by
	\begin{equation}\label{def of modu stru}
		\textstyle({\textstyle\int} a).b=\sum\epsilon(f)g(uv) \quad \text {if\ \ } \ldb a*b\rdb=\sum(f\otimes g)\otimes_H(u\otimes v),\ \ a, b\in A,
	\end{equation}
	and there is a bilinear operation from  $(\textstyle\int A)\otimes (\textstyle\int A)$ to $\textstyle\int A$ given by
	\begin{equation}\label{def of lie algebra}
		\{\textstyle{\textstyle\int}a,\textstyle{\textstyle\int} b\}=\textstyle{\textstyle\int}(\textstyle({\textstyle\int} a).b), \quad a, b\in A.
	\end{equation}
			\item The following two identities hold.
			$$
			({\textstyle\int} a).(hb)=h(({\textstyle\int} a).b),\quad ({\textstyle\int} a).(bc)=(({\textstyle\int} a).b)c+b(({\textstyle\int} a).c), \quad a,b,c\in A, h\in H.
			$$

			\item $\textstyle\int A$ is a Lie algebra with the bracket  given by \eqref{def of lie algebra}, and $A$ is an  $\textstyle\int A$-module with the action given by \eqref{def of modu stru}.

			\item  There is an $\textstyle\int A$-module structure on $(H\otimes H)\otimes_H (A\otimes A)$ given by
\begin{eqnarray}\label{modintAHHAA}
({\textstyle\int} a).\big((f\otimes g)\otimes_H(b\otimes c)\big)=(f\otimes g)\otimes_H \big((({\textstyle\int} a).b)\otimes c+b\otimes (({\textstyle\int} a).c)\big),
\end{eqnarray}
	where 	$a,b,c\in A$ and $f,g\in H$.	Moreover, it holds that
\begin{eqnarray}\label{modintAHHAA1}
({\textstyle\int} a).(\ldb b*c\rdb)=\ldb (({\textstyle\int} a).b)*c\rdb+\ldb b*(({\textstyle\int} a).c)\rdb,\ \ a, b, c\in A.
\end{eqnarray}
			
		\end{enumerate}

	\end{proposition}
	\begin{proof}
		Throughout the proof,  for $a,b,c\in A$ we  write
		\begin{equation}\label{l1}
			\begin{aligned}
				&\ldb a*b\rdb
				=\sum(f_1\otimes g_1)\otimes_H(u_1\otimes v_1),\quad
				\ldb a*c\rdb
				=\sum(f_2\otimes g_2)\otimes_H(u_2\otimes v_2),\\
				&\ldb b*c\rdb
				=\sum(f_3\otimes g_3)\otimes_H(u_3\otimes v_3),\quad
				\ldb a*u_3\rdb
				=\sum(f_4\otimes g_4)\otimes_H(u_4\otimes v_4),\\
				&\ldb a*v_3\rdb
				=\sum(f_5\otimes g_5)\otimes_H(u_5\otimes v_5).
			\end{aligned}
		\end{equation}

 Set
		$$	X_a(b):=\sum\epsilon(f_1)g_1(u_1v_1).$$
		Then $({\textstyle\int} a).b=X_a(b)$ and $\{\textstyle\int a, \textstyle\int b\}=\textstyle\int X_a(b)$.

		(1) Note that for every $h\in H$, by \eqref{hopf 5} and \eqref{def of differential} we have
		$$
		\sum\epsilon(f_1h_{(1)})(g_1h_{(2)})(u_1v_1)
		=\epsilon(f_1)g_1(h(u_1v_1))=\sum\epsilon(f_1)g_1((h_{(1)}u_1)(h_{(2)}v_1)).
		$$
		So, we have the linear map $X:\ A\rightarrow {\rm End}(A)$: $a\mapsto X_a$.
		Moreover, by \eqref{def of H2 linear} we have
		$$X_{ha}(b)
		=\sum\epsilon(hf_1)g_1(u_1v_1)
		=\epsilon(h)X_a(b),$$
		and, by \eqref{def of leibniz left} and \eqref{hopf 5} we have
		\begin{eqnarray*}
			X_{ab}(c)
			&=&\sum\epsilon({f_3}_{(1)})
			g_3\bigl(u_3(S({f_3}_{(2)})a)v_3\bigr)+\sum\epsilon({f_2}_{(1)})
			g_2\bigl(u_2(S({f_2}_{(2)})b)v_2\bigr)\\
			&=&\sum g_3\bigl(u_3(S(f_3)a)v_3\bigr)
			+\sum g_2\bigl(u_2(S(f_2)b)v_2\bigr)
			=X_{ba}(c).
		\end{eqnarray*}
		Therefore, $({\textstyle\int} a).b=X_a(b)$ is well-defined. Similarly,
		we have
		\begin{eqnarray}\label{pf1prop of lie alg and modu}
		X_a(bc)=X_a(b)c+bX_a(c),\quad	X_a(bc-cb)
		=[X_a(b),c]+[b,X_a(c)],\quad
		X_a(hb)=hX_a(b).
		\end{eqnarray}
		Therefore
		$
		\{\textstyle{\textstyle\int} a,\textstyle{\textstyle\int} b\}=\textstyle{\textstyle\int} X_a(b)
		$
		is well-defined.

(2)  It follows by \eqref{pf1prop of lie alg and modu}.

		(3) Note that
		$
		\textstyle{\textstyle\int}ha=\epsilon(h)\textstyle{\textstyle\int} a$ and  $\textstyle{\textstyle\int} ab=\textstyle{\textstyle\int} ba$, $h\in H$, $a, b\in A$, which implies that
		$$
		\{\textstyle{\textstyle\int} b,\textstyle{\textstyle\int} a \}
		=-\sum\epsilon(g_1)\epsilon(f_1)\textstyle{\textstyle\int} v_1u_1
		=- \{\textstyle{\textstyle\int} a,\textstyle{\textstyle\int} b \}.
		$$
		To prove the Jacobi identity for $\{-,-\}$ given by \eqref{def of lie algebra} and the module condition for the action  given by \eqref{def of modu stru}, we need the linear map $\mathcal{M}:H^{\otimes3}\otimes_H A^{\otimes3}\to A$ given by
		$$\mathcal{M}(	(h_1\otimes h_2\otimes h_3 )\otimes_H(x\otimes y\otimes z))=
		\epsilon(h_1)\epsilon(h_2)h_3(xyz),
		$$
		which  is well defined, since
	\begin{eqnarray*}
&&\sum\epsilon(h_1h_{(1)})\epsilon(h_2h_{(2)})(h_3h_{(3)})(xyz)\\
		&=&\epsilon(h_1)\epsilon(h_2)h_3(h(xyz))\
		=\ \sum\epsilon(h_1)\epsilon(h_2)
		h_3((h_{(1)}x)(h_{(2)}y)(h_{(3)}z)).
\end{eqnarray*}
		By
		\eqref{def of L bracket} we have
		\begin{eqnarray*}
			\mathcal{M} (\ldb a*\ldb b*c\rdb\rdb_L )
			&=&\sum\epsilon(f_4S({g_4}_{(1)}))\epsilon(f_3)
			g_3 (( {g_4}_{(2)}u_4)
			( {g_4}_{(3)}v_4)v_3 )\\
			&=&\sum\epsilon(f_3)\epsilon(f_4)
			g_3 (g_4(u_4v_4)v_3 )
			=\sum\epsilon(f_3)g_3 (X_a(u_3)v_3 ).
		\end{eqnarray*}
		By \eqref{def of L bracket} and \eqref{def of cyc sym} we have
		\begin{eqnarray*}
			\mathcal{M} (
			(\sigma_3\otimes_H\sigma_3)
			\ldb a*\ldb c*b\rdb\rdb_L
			)
			&=&
			-\sum\epsilon(f_3)\epsilon(f_5S({g_5}_{(1)}))
			g_3 (u_3({g_5}_{(2)}u_5)({g_5}_{(3)}v_5) )\\
			&=&
			-\sum\epsilon(f_3)\epsilon(f_5)
			g_3 (u_3g_5(u_5v_5) )
			=
			-\sum\epsilon(f_3)g_3 (u_3X_a(v_3) ).
		\end{eqnarray*}
		Consequently, we have
		\begin{equation}\label{f1}
			\begin{aligned}
				&\mathcal{M} (
				\ldb a*\ldb b*c\rdb\rdb_L
				-(\sigma_3\otimes_H\sigma_3)
				\ldb a*\ldb c*b\rdb\rdb_L
				)\\
				=&
				\sum\epsilon(f_3)
				g_3 (X_a(u_3)v_3+u_3X_a(v_3) )=
				X_a (\sum\epsilon(f_3)g_3(u_3v_3) )
				=X_a(X_b(c)).
			\end{aligned}
		\end{equation}
		Similarly, by \eqref{def of L bracket} \eqref{def of leibniz} and \eqref{def of cyc sym} we have
		\begin{equation}\label{f2}
			\mathcal{M} ((\sigma_3\otimes_H\sigma_3)
			\ldb b*\ldb c*a\rdb\rdb_L-
			\ldb b*\ldb a*c\rdb\rdb_L)=-X_b(X_a(c)),
		\end{equation}
		\begin{equation}\label{f3}
			\mathcal{M} (
			(\sigma_3^2\otimes_H\sigma_3^2)
			(
			\ldb c*\ldb a*b\rdb\rdb_L
			-\ldb c*\ldb b*a\rdb\rdb_L))=-X_{X_a(b)}(c).
		\end{equation}
		Combining \eqref{f1}, \eqref{f2} and \eqref{f3}  we get
		$$
		X_a(X_b(c))-X_b(X_a(c))-X_{X_a(b)}(c)=\mathcal M (\ldb a*b*c\rdb-\ldb b*a*c\rdb )=0,
		$$
		which means
		$
		X_aX_b-X_bX_a=X_{X_a(b)}$.
		Therefore, we obtain
		$$
		(\textstyle{\textstyle\int} a ).
		((\textstyle{\textstyle\int} b). c )
		- (\textstyle{\textstyle\int} b ).
		((\textstyle{\textstyle\int} a). c )=
		\{\textstyle{\textstyle\int} a,\textstyle{\textstyle\int} b \}. c
		$$
and
		$$
		\{\textstyle{\textstyle\int} a, \{\textstyle{\textstyle\int} b,\textstyle{\textstyle\int} c \} \}
		- \{\textstyle{\textstyle\int} b, \{\textstyle{\textstyle\int} a,\textstyle{\textstyle\int} c \} \}=
		\textstyle{\textstyle\int} (X_a(X_b(c))-X_b(X_a(c)) )=
		\textstyle{\textstyle\int} X_{X_a(b)}(c)=
		\{ \{\textstyle{\textstyle\int} a,\textstyle{\textstyle\int} b \},\textstyle{\textstyle\int} c \}.
		$$
		Therefore, $\textstyle\int A$ is a Lie algebra  and $A$ is a $\textstyle\int A$-module.

		{\rm (4)} It follows by (2) and (3) that  $(H\otimes H)\otimes_H (A\otimes A)$ becomes an $\textstyle\int A$-module via the  action given by (\ref{modintAHHAA}). It remains to check this module structure satisfies \eqref{modintAHHAA1}. To this end we need the following two linear maps
		$$
		\mathcal M_{12},\mathcal M_{23}:
		H^{\otimes3}\otimes_H A^{\otimes3}
		\to
		(H\otimes H)\otimes_H A^{\otimes2}
		$$
		 given by
		\begin{align*}
			\mathcal M_{12}
			\bigl((f\otimes g\otimes h)\otimes_H(u\otimes v\otimes w)\bigr)
			&=(\epsilon(f)g\otimes h)\otimes_H(uv\otimes w),\\
			\mathcal M_{23}
			\bigl((f\otimes g\otimes h)\otimes_H(u\otimes v\otimes w)\bigr)
			&=(f\otimes\epsilon(g)h)\otimes_H(u\otimes vw)
		\end{align*}
	respectively, which are well-defined by a similar argument as in the proof of (3). 	By Lemma \ref{lem of fouri map}, we may assume $g_1,g_2,g_3,g_4,g_5$ in \eqref{l1} are all $1_H$ without loss of generality. By \eqref{def of L bracket} we obtain
		\begin{align*}
			\mathcal M_{12}
			\bigl(\ldb a*\ldb b*c\rdb\rdb_L\bigr)
			&=\sum(\epsilon(f_4)f_3\otimes1_H)\otimes_H
			(u_4v_4\otimes v_3)\\
			&=\sum(f_3\otimes1_H)\otimes_H
			(X_a(u_3)\otimes v_3).
		\end{align*}
		By \eqref{def of cyc sym} and \eqref{def of L bracket}, we have
		\begin{align*}
			\mathcal M_{23}(\sigma_3\otimes_H\sigma_3)
			\bigl(\ldb a*\ldb c*b\rdb\rdb_L\bigr)
			=&
			-\sum(f_3\otimes\epsilon(f_5)1_H)\otimes_H
			(u_3\otimes u_5v_5)\\
			=&
			-\sum(f_3\otimes1_H)\otimes_H
			(u_3\otimes X_a(v_3)).
		\end{align*}
	Hence we get
		$$
		\mathcal M_{12}
		\bigl(\ldb a*\ldb b*c\rdb\rdb_L\bigr)
		-\mathcal M_{23}(\sigma_3\otimes_H\sigma_3)
		\bigl(\ldb a*\ldb c*b\rdb\rdb_L\bigr)=X_a\bigl(\ldb b*c\rdb\bigr).
		$$
		Similarly,
		\eqref{def of L bracket}, \eqref{def of leibniz} and \eqref{def of cyc sym} give
		\begin{align*}
			&\mathcal M_{12}(\sigma_3\otimes_H\sigma_3)
			\bigl(\ldb b*\ldb c*a\rdb\rdb_L\bigr)
			-\mathcal M_{23}
			\bigl(\ldb b*\ldb a*c\rdb\rdb_L\bigr)\\
			=&
			-\sum\epsilon(f_2)
			\bigl(
			u_2\star_{(2,0)}\ldb b*v_2\rdb
			+\ldb b*u_2\rdb\star_{(2,0)}v_2
			\bigr)\\
			=&
			-\sum\epsilon(f_2)\ldb b*u_2v_2\rdb
			=-\ldb b*X_a(c)\rdb
		\end{align*}
		and
		\begin{align*}
			&\mathcal M_{12}(\sigma_3^2\otimes_H\sigma_3^2)
			\bigl(\ldb c*\ldb a*b\rdb\rdb_L\bigr)
			-\mathcal M_{23}(\sigma_3^2\otimes_H\sigma_3^2)
			\bigl(\ldb c*\ldb b*a\rdb\rdb_L\bigr)\\
			=&
			-\sum\epsilon(f_1)
			\bigl(
			\ldb u_1*c\rdb\star_{(1,1)}v_1
			+u_1\star_{(1,1)}\ldb v_1*c\rdb
			\bigr)\\
			=&
			-\sum\epsilon(f_1)\ldb u_1v_1*c\rdb=-\ldb X_a(b)*c\rdb.
		\end{align*}
		Summing up  we get
	\begin{eqnarray*}
  &&X_a\bigl(\ldb b*c\rdb\bigr)
		-\ldb X_a(b)*c\rdb-\ldb b*X_a(c)\rdb\\
&=&
		\mathcal M_{12}\bigl(\ldb a*b*c\rdb\bigr)
		-\mathcal M_{23}\bigl(\ldb b*a*c\rdb\bigr)=\ \mathcal M_{12}(0)
		-\mathcal M_{23}(0)\ =\ 0
\end{eqnarray*}
due to the double Jacobi identity.
		Hence, by $\int a.b=X_a(b)$ we get $$({\textstyle\int} a).(\ldb b*c\rdb)=\ldb (({\textstyle\int} a).b)*c\rdb+\ldb b*(({\textstyle\int} a).c)\rdb$$
as desired.
	\end{proof}
\begin{remark}
	For $H=\Bbbk$, $\Bbbk[\partial]$ and $\Bbbk[\mathcal S,\mathcal S^{-1}]$,
	Proposition \ref{prop of lie alg and modu} is  the
	construction given in  \cite[Section 2.4]{VdB},
	\cite[Theorem 3.6(e)--(g)]{DSKV2015} and
	\cite[Theorem 6.2(e)--(g)]{FV2023}, respectively.
\end{remark}

	\subsection{Super version} For later use  we discuss the
super version of double Poisson $H$-pseudoalgebras in this subsection.   We always assume that  $H$ is given degree zero and  its actions on graded modules have degree zero.

	Let $  G$ be an $H$-differential graded algebra. Denote the degree of a homogeneous element $a\in G$ by $|a|$.
Unlike the non-graded setting (see \eqref{action of sym}), as in \cite{VdB} we shall use the action of  $\tau\in \mathbb S_n$  on $ G^{\otimes n}$ given by
	\begin{equation*}
		\tau(a_1\otimes\cdots\otimes a_n)
		=(-1)^t a_{\tau^{-1}(1)}\otimes\cdots\otimes a_{\tau^{-1}(n)},
	\end{equation*}
	where $a_i\in  G$ are homogeneous and
	$$
	t=\sum_{\substack{i<j \\ \tau^{-1}(i)>\tau^{-1}(j)}}|a_{\tau^{-1}(i)}||a_{\tau^{-1}(j)}|.
	$$
	In particular, for any $a,b,c\in G$, $f,g,h\in H$ we have
	$$
	\sigma_2(a\otimes b)=(-1)^{|a||b|}b\otimes a,
	\quad
	\sigma_3(a\otimes b\otimes c)
	=(-1)^{|c|(|a|+|b|)}c\otimes a\otimes b.
	$$
	$$
	(\sigma_3\otimes_H \sigma_3)((f\otimes g\otimes h)\otimes_H(a\otimes b\otimes c))
	=(-1)^{|c|(|a|+|b|)}(h\otimes f\otimes g)\otimes_H(c\otimes a\otimes b).
	$$
Moreover, we generalize \eqref{def of star brak} to the graded setting, that is, we define the  $G$-bimodule structure $\star_{(i,j)}$  on $H^{\otimes m}\otimes_H G^{\otimes n}$  by
	\begin{align*}
		b\star_{(i,j)}\chi
		=&(-1)^{|b|\sum_{k=1}^{j}|a_k|}\sum(f_1\otimes\cdots\otimes {f_{i}}_{(1)}\otimes\cdots\otimes f_m)\\
		&\quad \otimes_H\bigl(a_1\otimes\cdots\otimes({f_{i}}_{(-2)}b)a_{j+1}
		\otimes\cdots\otimes a_n\bigr),
	\end{align*}
	\begin{align*}
		\chi\star_{(i,j)}b
		=&(-1)^{|b|\sum_{k=n-j+1}^{n}|a_k|}\sum(f_1\otimes\cdots\otimes  {f_{i}}_{(1)}\otimes\cdots\otimes f_m)\\
		&\quad \otimes_H\bigl(a_1\otimes\cdots\otimes
		a_{n-j}({f_{i}}_{(-2)}b)\otimes \cdots\otimes a_n\bigr),
	\end{align*}
	where $\chi=(f_1\otimes\cdots\otimes f_m)\otimes_H
	(a_1\otimes\cdots\otimes a_n)$, $b\in G$.
With these notations we give the following definition,  which is a super version  of double Poisson $H$-pseudoalgebras.
\begin{definition}
If $G$ is equipped with  a graded linear map
	$
	\ldb -*-\rdb :G^{\otimes 2}\to H^{\otimes 2}\otimes_H  G^{\otimes 2}
	$
	of degree $-1$ satisfying the following identities.
	\begin{equation}\label{def of grad H2 linear}
		\ldb fa* gb \rdb=((f\otimes g)\otimes_H 1_H)(\ldb a* b \rdb),
	\end{equation}
	\begin{equation}\label{def of grad cyc symm}
		\ldb a*b\rdb=-(-1)^{(|a|-1)(|b|-1)}(\sigma_2\otimes_H \sigma_2)\ldb b*a\rdb,
	\end{equation}
	\begin{equation}\label{def of grad libniz}
		\ldb a*bc\rdb=\ldb a*b\rdb\star_{(2,0)}c+(-1)^{(|a|-1)|b|}b\star_{(2,0)}\ldb a*c\rdb,
	\end{equation}
	\begin{equation}\label{def of grad jacobi}
		\begin{aligned}
			0=&\ldb a*\ldb b*c\rdb\rdb_L+(-1)^{(|a|-1)(|b|+|c|)}(\sigma_3\otimes_H\sigma_3)(\ldb b*\ldb c*a\rdb\rdb_L)\\
			&\quad+(-1)^{(|c|-1)(|a|+|b|)}(\sigma_3^2\otimes_H \sigma_3^2)(\ldb c*\ldb a*b\rdb\rdb_L),
		\end{aligned}
	\end{equation}
where $a,b,c\in G$, $f,g\in H$ are homogeneous, then $G$ is called a double Gerstenhaber
	$H$-pseudoalgebra.
\end{definition}
\begin{remark}
A double Gerstenhaber
	$\Bbbk$-pseudoalgebra  is a double Gerstenhaber algebra given in \cite[\S 2.7]{VdB}.
\end{remark}
Write  $G/([G,G]+H_+ G)$ as $\textstyle\int G$, where $[-,-]$ is the graded commutator. By similar arguments as in the last subsection we get the following two lemmas,  which are graded versions of Proposition \ref{prop of triple} and Proposition \ref{prop of lie alg and modu} respectively.

	\begin{lemma}\label{lem of grad Jacobiator properties}
		Let $G$ be an $H$-differential graded algebra, and let the degrees of $H$ and its action be $0$. Assume that a  linear map
		$
		\ldb -*-\rdb :G^{\otimes 2}\to H^{\otimes 2}\otimes_H  G^{\otimes 2}
		$
		of degree $-1$ satisfies \eqref{def of grad H2 linear}, \eqref{def of grad cyc symm} and
		\eqref{def of grad libniz}. Denote by
		$
		\ldb -*-*-\rdb :G^{\otimes 3}\to H^{\otimes 3}\otimes_H  G^{\otimes 3}
		$  the trilinear map of degree $-2$ defined by the right hand side of
		\eqref{def of grad jacobi}.
		Then, for homogeneous $a,b,c,d\in G$, $f,g,h\in H$ the following
		identities hold.
		\begin{eqnarray*}
			&(1) &\ldb fa* gb *hc\rdb=((f\otimes g\otimes h)\otimes_H 1_H)(\ldb a* b *c\rdb),\\
			&(2) 	&\ldb a*b*c\rdb=(-1)^{(|a|-1)(|b|+|c|)}(\sigma_3\otimes_H \sigma_3)\ldb b*c*a\rdb,\\
			&(3) &
			\ldb a*b*cd\rdb=\ldb a*b*c\rdb\star_{(3,0)}d+(-1)^{(|a|+|b|-2)|c|}c\star_{(3,0)}\ldb a*b*d\rdb.
		\end{eqnarray*}
	\end{lemma}

	\begin{lemma}\label{lem of grad lie bracket}
		Let $G$ be a double Gerstenhaber $H$-pseudoalgebra.
		\begin{enumerate}
			\item $(\textstyle\int G)[1]$ is a graded Lie algebra with the bracket $\{-,-\}$
			defined by
			$$	\{\textstyle{\textstyle\int}a,\textstyle{\textstyle\int} b\}=\textstyle{\textstyle\int}\sum\epsilon(f)\epsilon(g)uv, \quad \text {if\ \ } \ldb a*b\rdb=\sum(f\otimes g)\otimes_H(u\otimes v).$$
			Moreover, $G$ is a $(\textstyle\int G)[1]$-module with the action given by
			$$\textstyle({\textstyle\int} a).b=\sum\epsilon(f)g(uv), \quad \text {if\ \ } \ldb a*b\rdb=\sum(f\otimes g)\otimes_H(u\otimes v).$$
			\item For homogeneous $a,b,c\in G$ and $h\in H$, the following identities hold.
			$$
			(\textstyle\int a).(hb)
			=h\bigl((\textstyle\int a). b\bigr),\quad
			(\textstyle\int a).(bc)
			=\bigl((\textstyle\int a). b\bigr)c
			+(-1)^{(|a|-1)|b|}
			b\bigl((\textstyle\int a). c\bigr),
			$$
			$$
			(\textstyle\int a).\ldb b*c\rdb
			=
			\ldb((\textstyle\int a). b)*c\rdb+
			(-1)^{(|a|-1)(|b|-1)}
			\ldb b*((\textstyle\int a). c)\rdb,
			$$
			where the action of $(\textstyle\int G)[1]$ on	$(H\otimes H)\otimes_H(G\otimes G)$ is defined by
			$$(\textstyle\int a).
			\bigl((f\otimes g)\otimes_H(b\otimes c)\bigr)=
			(f\otimes g)\otimes_H
			\bigl(
			((\textstyle\int a). b)\otimes c
			+(-1)^{(|a|-1)|b|}
			b\otimes((\textstyle\int a). c)
			\bigr).$$
		\end{enumerate}
	\end{lemma}

	\section{Double Schouten--Nijenhuis \texorpdfstring{$H$}{H}-pseudobracket}\label{secDPHPSN}
For a finitely generated $H$-differential algebra $A$ we construct the  double Schouten--Nijenhuis $H$-pseudobracket  on the tensor algebra $T_A\PDer(A)$ of double $H$-pseudoderivations such that $T_A\PDer(A)$ is a double  Gerstenhaber $H$-pseudoalgebra, which is shown to be applicable to the construction of double Poisson $H$-pseudoalgebra structures on $A$ via a map from $T_A\PDer(A)$ to the space of multi-fold $H$-pseudobrackets.
	\subsection{\texorpdfstring{$n$}{n}-fold \texorpdfstring{$H$}{H}-pseudoderivations}
A linear map $\delta:A\to H^{\otimes 2}\otimes_H A^{\otimes n}$
	is called an $n$-fold $H$-pseudoderivation if it satisfies
	\begin{equation}\label{def of n fold deri}
		\delta (h a)
		=((1_H\otimes h)\otimes_H 1_H)\delta (a),
		\quad \delta (ab)=\delta (a)\star_{(2,0)}b+a \star_{(2,0)}\delta (b),\quad a,b\in A.
	\end{equation}
	Denote by ${\rm PDer}_n(A)$ the space of $n$-fold $H$-pseudoderivations of $A$. In particular,
	a $2$-fold $H$-pseudoderivation is called a  double $H$-pseudoderivation, and the space of such derivations is denoted by $\PDer(A)$.

	For $n\geq2$, the $A$-bimodule structure $\star_{(1,n-1)}$, given in \eqref{def of star brak}, on $H^{\otimes 2}\otimes_H A^{\otimes n}$ induces a natural $A$-bimodule structure on ${\rm PDer}_n(A)$ by
	\begin{equation}\label{def of bimodule on pder}
		(a \delta b)(c) =a\star_{(1,n-1)} \delta(c)\star_{(1,n-1)} b, \quad a,b,c \in A,\ \delta \in {\rm PDer}_n(A).
	\end{equation}
	Moreover, ${\rm PDer}_n(A)$ is an $H$-module under the action
	\begin{equation}\label{def of h on pder}
		(h \delta) (a) = ((h \otimes 1_H)\otimes_H 1_H)\delta (a), \quad a\in A,\ h\in H,\ \delta\in{\rm PDer}_n(A).
	\end{equation}
	One can show that ${\rm PDer}_n(A)$ is an $H$-differential $A$-bimodule, that is
	\begin{equation}\label{mod 1}
		h(a \delta b)=(h_{(1)} a)(h_{(2)} \delta)(h_{(3)} b), \quad a,b \in A,\ \delta \in {\rm PDer}_n(A).
	\end{equation}

Consider the linear isomorphism $\Theta:
	\bigl((H\otimes H)\otimes_H A^{\otimes2}\bigr)\otimes A
	\to(H\otimes H)\otimes_H A^{\otimes3}$ defined by
	\begin{equation}\label{def of map theta}
		\Theta\bigl(((f\otimes g)\otimes_H(u\otimes v))\otimes b\bigr)
		=(f_{(1)}\otimes g)\otimes_H\bigl(u\otimes f_{(-2)}b\otimes v\bigr), \quad f,g\in H, u,v,b\in A.
	\end{equation}
	This map is well-defined since, for any $h\in H$,
	$$(f_{(1)}h_{(1)}\otimes gh_{(2)})\otimes_H
	\bigl(u\otimes h_{(-3)}f_{(-2)}b\otimes v\bigr)=(f_{(1)}\otimes g)\otimes_H
	\bigl(h_{(1)}u\otimes f_{(-2)}b\otimes h_{(2)}v\bigr).$$
	Moreover, the inverse $\Theta^{-1}$ is given by
	\begin{equation}\label{def of map theta -1}
		\Theta^{-1}\bigl((f\otimes g)\otimes_H(u\otimes b\otimes v)\bigr)
		=\sum\bigl((f_{(1)}\otimes g)\otimes_H(u\otimes v)\bigr)
		\otimes f_{(2)}b, \quad f,g\in H, u,v,b\in A.
	\end{equation}
In the sequel we shall use some auxiliary lemmas about spaces of $H$-pseudoderivations.

First,  define a linear map $\mathcal F_l:\PDer(A)\otimes A\to {\rm Hom}(A,H^{\otimes2 }\otimes_H A^{\otimes 3})$ by
	\begin{equation}\label{def of map fl}
		\mathcal{F}_l(\delta\otimes b)(a)
		=\Theta (\delta(a)\otimes b), \quad a,b\in A,\delta\in \PDer(A),
	\end{equation}
	and define a linear map $\mathcal F_r:A\otimes \PDer(A)\to{\rm Hom}(A,H^{\otimes2 }\otimes_H A^{\otimes 3})$ by
	\begin{equation}\label{def of map fr}
		\mathcal{F}_r(b\otimes \delta)=\mathcal{F}_l(\delta\otimes b).
	\end{equation}

\begin{lemma}\label{prop of f iso}
Let $A$ be a finitely generated $H$-differential algebra. Then we have two  $H$-module
isomorphisms
$$
\mathcal F_l:\PDer(A)\otimes A\to {\rm PDer}_3(A),
\quad
\mathcal F_r:A\otimes\PDer(A)\to {\rm PDer}_3(A).
$$
\end{lemma}
	\begin{proof}Since $\mathcal F_r=\mathcal F_l\circ\sigma_2$,
		it suffices to verify that $\mathcal{F}_l$ is an $H$-module isomorphism.
		For any $\chi\in(H\otimes H)\otimes_H A^{\otimes2}$, $h\in H$, $b\in A$, by \eqref{def of map theta} it follows that
		$$\Theta\bigl(((1_H\otimes h)\chi)\otimes b\bigr)
		=(1_H\otimes h)\Theta(\chi\otimes b),$$
		$$\Theta\bigl((c\star_{(2,0)}\chi)\otimes b\bigr)
		=c\star_{(2,0)}\Theta(\chi\otimes b),\quad
		\Theta\bigl((\chi\star_{(2,0)}c)\otimes b\bigr)
		=\Theta(\chi\otimes b)\star_{(2,0)}c.$$
		Consequently, \eqref{def of map fl} and \eqref{def of n fold deri} imply
		$\mathcal{F}_l(\delta\otimes b)\in{\rm PDer}_3(A)$.

	 Write $\delta(a)=\sum (f\otimes g)\otimes_H u\otimes v$, for any $\delta\in \PDer(A)$, $a\in A$. By \eqref{def of map fl}, we obtain
		\begin{align*}
			\mathcal{F}_l   \big( h_{(1)}\delta\otimes h_{(2)}b   \big)(a)
			&=\sum(h_{(1)}f_{(1)}\otimes g)\otimes_H
			\bigl(u\otimes f_{(-2)}h_{(-2)}h_{(3)}b\otimes v\bigr)\\
			&=((h\otimes1_H)\otimes_H 1_H)\mathcal{F}_l(\delta\otimes b)(a),
		\end{align*}
		for any $b\in A$, $h\in H $.
		Therefore, $\mathcal{F}_l$ is an $H$-module homomorphism.

		Let $\{c_i\mid i\in I\}$ be a $\Bbbk$-basis of $A$. Suppose $\sum_i \delta_i\otimes c_i\in \ker \mathcal{F}_l$. Then for any $a\in A$, we have
		$$\sum_i \delta_i(a)\otimes c_i=\Theta^{-1}\mathcal{F}_l(\sum_i \delta_i\otimes c_i)(a)=0.$$
		Therefore, it follows that $\delta_i=0$, which implies $\mathcal{F}_l$ is injective.

		Suppose now that $A$ is  generated by $\{he_1,\cdots,he_l\mid h\in H\}$ as an algebra, and let $\{c_i\mid i\in I\}$ be a $\Bbbk$-basis of $A$.
		For any	$\beta\in{\rm PDer}_3(A)$, define linear maps $\delta_i$ by
		$$
		\Theta^{-1}(\beta(a))=\sum_{i\in I}\delta_i(a)\otimes c_i.
		$$
		Then \eqref{def of map theta -1} and \eqref{def of n fold deri} give, for any $a,b\in A$, $h\in H$,
		$$
		\delta_i(ha)=((1_H\otimes h)\otimes_H 1_H)\delta_i(a),\quad
		\delta_i(ab)=\delta_i(a)\star_{(2,0)}b+a\star_{(2,0)}\delta_i(b),
		$$
		which implies $\delta_i\in\PDer(A)$. For a fixed $j\in\{1,2,\cdots,l\}$, there is a finite subset $I_j\subset I$ such that
		$$
		\Theta^{-1}(\beta(e_j))=\sum_{i\in I_j}\delta_i(e_j)\otimes c_i.
		$$
		Note that $\delta_i\in\PDer(A)$, so by \eqref{def of n fold deri} it holds that
		$$\delta_i=0 \text{\ if and only if \ }\delta_i(e_j)=0,\ j=1,2,\cdots,l.$$
		Note that $\beta\in{\rm PDer}_3(A)$, so the value	$\Theta^{-1}(\beta(a))$ for any $a\in A$ is determined by $\Theta^{-1}(\beta(e_j))$, $j=1,2,\cdots,l$.
		Therefore, we obtain
		$$
		\Theta^{-1}(\beta(a))=\sum_{i\in J}\delta_i(a)\otimes c_i, \quad J=I_1\cup\cdots\cup I_l,
		$$
		which means
		$
		\beta=\mathcal F_l   \big(\sum_{i\in J}\delta_i\otimes c_i   \big)$.
		Hence, $\mathcal{F}_l$ is surjective.
	\end{proof}

	\begin{remark}\label{rema of f3}
		Let $A$ be a  finitely generated  $H$-differential algebra. Similarly, one can show that there is a well-defined $H$-module isomorphism $\mathcal{F}_3:\PDer(A)\otimes A\otimes A\to{\rm PDer}_4(A)$ defined by
		\begin{equation*}
			\mathcal{F}_3(\delta \otimes b\otimes c)(a)
			=\sum(f_{(1)}\otimes g)\otimes_H
			\bigl(u\otimes f_{(-2)}b\otimes f_{(-3)}c\otimes v\bigr),\quad \text{if}\ \delta(a)=\sum(f\otimes g)\otimes_H(u\otimes v).
		\end{equation*}
	\end{remark}

	Note that $(H\otimes H)\otimes_H A^{\otimes3}$ has a natural
	$H$-module structure given by
	$$
	h\bigl((f\otimes g)\otimes_H M\bigr)
	=(hf\otimes g)\otimes_H M,
	\quad f,g,h\in H,\quad M\in A^{\otimes3}.
	$$
	Consider the linear isomorphism
	$
	\Phi:H^{\otimes3}\otimes_H A^{\otimes3}
	\to
	(H\otimes H)\otimes_H
	\bigl((H\otimes H)\otimes_H A^{\otimes3}\bigr)
	$
	defined by
	\begin{equation}\label{def of map phi}
		\Phi\bigl((f\otimes g\otimes h)\otimes_H M\bigr)
		=(f\otimes g)\otimes_H
		\bigl((1_H\otimes h)\otimes_H M\bigr),\quad f,g,h\in H,M\in A^{\otimes 3}.
	\end{equation}
	This map is well defined, since for any $k\in H$,
	$$
	(fk_{(1)}\otimes gk_{(2)})\otimes_H
	\bigl((1_H\otimes hk_{(3)})\otimes_H M\bigr)
	=
	(f\otimes g)\otimes_H
	\bigl((1_H\otimes h)\otimes_H kM\bigr).
	$$
	Using Lemma \ref{lem of fouri map}, one can show that $\Phi$ is invertible with its inverse given by, for any $f,g,h_1,h_2\in H$, $M\in A^{\otimes3}$,
	\begin{equation}\label{def of map phi inve}
		\Phi^{-1}
		\bigl((h_1\otimes h_2)\otimes_H
		((f\otimes g)\otimes_H M)\bigr)=
		(h_1f_{(1)}\otimes h_2f_{(2)}\otimes g)\otimes_H M.
	\end{equation}
Using $\Phi^{-1}$ we can define
	$
	\mathcal G:
	(H\otimes H)\otimes_H{\rm PDer}_3(A)
	\to
	\operatorname{Hom}
	\bigl(A,H^{\otimes3}\otimes_H A^{\otimes3}\bigr)
	$ by
	\begin{equation}\label{def of map G}
		\mathcal G\bigl((h_1\otimes h_2)\otimes_H\delta\bigr)(a)
		=\Phi^{-1}\bigl((h_1\otimes h_2)\otimes_H\delta(a)\bigr),\quad h_1,h_2\in H, a\in A,\delta\in {\rm PDer}_3(A).
	\end{equation}

	\begin{lemma}\label{lem of G}
		Let $A$ be a finitely generated $H$-differential algebra.
		The map $\mathcal G$ given in \eqref{def of map G} is a linear isomorphism
		from $(H\otimes H)\otimes_H{\rm PDer}_3(A)$ to the subspace
		of linear maps $F$ satisfying
		\begin{equation}\label{def of subspace}
			F(ha)=((1_H\otimes1_H\otimes h)\otimes_H 1_H)F(a),\quad
			F(ab)=F(a)\star_{(3,0)}b+a\star_{(3,0)}F(b),
		\end{equation}
		where  $a,b\in A$,  $h\in H$.
		Moreover, $\mathcal G$  satisfies, for any $f,g,h_1,h_2\in H$, $\delta\in \PDer_3(A)$,
		\begin{equation}\label{def of h2 linear of g}
			\mathcal G\bigl((fh_1\otimes gh_2)\otimes_H\delta\bigr)(a)
			=((f\otimes g\otimes1_H)\otimes_H 1_H)
			\mathcal G\bigl((h_1\otimes h_2)\otimes_H\delta\bigr)(a).
		\end{equation}
	\end{lemma}

	\begin{proof}
		By \eqref{def of map G} and \eqref{def of map phi inve}, we have
		\begin{align*}
			\mathcal G\bigl((fh_1\otimes gh_2)\otimes_H\delta\bigr)(a)
			&=\Phi^{-1}\bigl((fh_1\otimes gh_2)\otimes_H\delta(a)\bigr)\\
			&=((f\otimes g\otimes1_H)\otimes_H 1_H)
			\Phi^{-1}\bigl((h_1\otimes h_2)\otimes_H\delta(a)\bigr)\\
			&=((f\otimes g\otimes1_H)\otimes_H 1_H)
			\mathcal G\bigl((h_1\otimes h_2)\otimes_H\delta\bigr)(a),
		\end{align*}
		as required.

		For any $\chi\in(H\otimes H)\otimes_H A^{\otimes3}$,
		$h,h_1,h_2\in H$ and $b\in A$,
		\eqref{def of map phi inve} gives
		$$
		\Phi^{-1}\bigl(
		(h_1\otimes h_2)\otimes_H((1_H\otimes h)\chi)
		\bigr)=
		(1_H\otimes1_H\otimes h)
		\Phi^{-1}\bigl((h_1\otimes h_2)\otimes_H \chi\bigr),$$
		$$\Phi^{-1}\bigl(
		(h_1\otimes h_2)\otimes_H(\chi\star_{(2,0)}b)
		\bigr)=
		\Phi^{-1}\bigl((h_1\otimes h_2)\otimes_H \chi\bigr)
		\star_{(3,0)}b,$$
		$$\Phi^{-1}\bigl(
		(h_1\otimes h_2)\otimes_H(b\star_{(2,0)}\chi)
		\bigr)=
		b\star_{(3,0)}
		\Phi^{-1}\bigl((h_1\otimes h_2)\otimes_H \chi\bigr).$$
		Therefore, by \eqref{def of n fold deri} and \eqref{def of map G}, for any $a,b\in A$, $h\in H$ and $X\in (H\otimes H)\otimes_H{\rm PDer}_3(A)$, we obtain
		$$
		\mathcal G(X)(ha)
		=(1_H\otimes1_H\otimes h)\mathcal G(X)(a),\quad
		\mathcal G(X)(ab)
		=\mathcal G(X)(a)\star_{(3,0)}b
		+a\star_{(3,0)}\mathcal G(X)(b),
		$$
		as required.

		Let $\{k_i\mid i\in I\}$ be a $\Bbbk$-basis of $H$.
		By Lemma \ref{lem of fouri map}, $H\otimes H$ is a free right
		$H$-module with basis $\{k_i\otimes1_H\mid i\in I\}$.
		Suppose $X=\sum_{i\in I}(k_i\otimes1_H)\otimes_H\delta_i\in\ker \mathcal{G}$.
		By
		\eqref{def of map G}, we obtain
		$$
		\sum_{i\in I}(k_i\otimes1_H)\otimes_H\delta_i(a)
		=\Phi\bigl(\mathcal G(X)(a)\bigr)=0,
		\quad a\in A,
		$$
		which implies $\delta_i=0$. Therefore, $\mathcal G$ is injective.

		Let $A$ be generated as a unital algebra by
		$
		\{he_1,\ldots,he_l\mid h\in H\}$, and let $\{k_i\mid i\in I\}$ be a $\Bbbk$-basis of $H$.
		For any $F\in\operatorname{Hom}
		\bigl(A,H^{\otimes3}\otimes_H A^{\otimes3}\bigr)$ satisfying \eqref{def of subspace}, define linear maps $\delta_i:A\to(H\otimes H)\otimes_H A^{\otimes3}$ by
		$
		\Phi(F(a))
		=\sum_{i\in I}(k_i\otimes1_H)\otimes_H\delta_i(a)$,
		$a\in A$.
		Then by \eqref{def of subspace} and \eqref{def of map phi}, we obtain, for any $h\in H$, $a,b\in A$,
		\begin{align*}
			\Phi(F(ha))
			&=\sum_{i\in I}(k_i\otimes1_H)\otimes_H
			((1_H\otimes h)\delta_i(a)),\\
			\Phi(F(ab))
			&=\sum_{i\in I}(k_i\otimes1_H)\otimes_H
			\bigl(\delta_i(a)\star_{(2,0)}b
			+a\star_{(2,0)}\delta_i(b)\bigr).
		\end{align*}
		Thus, by \eqref{def of n fold deri}, it follows that
		$\delta_i\in{\rm PDer}_3(A)$.

		For each $j\in\{1,\ldots,l\}$, there is a finite subset
		$I_j\subset I$ such that
		$
		\Phi(F(e_j))
		=\sum_{i\in I_j}(k_i\otimes1_H)\otimes_H\delta_i(e_j)$.
		Since $\delta_i\in{\rm PDer}_3(A)$,  by \eqref{def of n fold deri} it holds that
		$\delta_i=0$ if and only if $\delta_i(e_j)=0$, $j=1,2,\cdots,l$.
		Set $J=I_1\cup\cdots\cup I_l$. Therefore, we obtain
		$
		\Phi(F(a))
		=\sum_{i\in J}(k_i\otimes1_H)\otimes_H\delta_i(a),
		\quad a\in A$.
		Applying $\Phi^{-1}$ and \eqref{def of map G}, we obtain
		$
		F=\mathcal G\bigl(
		\sum_{i\in J}(k_i\otimes1_H)\otimes_H\delta_i
		\bigr)$,
		which proves that $\mathcal G$ is surjective onto this
		subspace.
	\end{proof}
	\begin{remark}\label{rema of g4}
		Similarly, one can check that there is  a well-defined injective linear map
		$
		\mathcal G_4$ from
		$H^{\otimes 3}\otimes_H{\rm PDer}_4(A)$
		to
		$\operatorname{Hom}
		\bigl(A,H^{\otimes 4}\otimes_H A^{\otimes4}\bigr)$
		 by
		\begin{equation*}
			\mathcal G_4\bigl((h_1\otimes h_2\otimes h_3)\otimes_H\delta\bigr)(a)
			= \sum(h_1f_{(1)}\otimes h_2f_{(2)}\otimes h_3f_{(3)}\otimes g)\otimes_H M,
		\end{equation*}
		where $h_1,h_2,h_3\in H$, $a\in A$, and $\delta\in {\rm PDer}_4(A)$, $\delta(a)=\sum (f\otimes g)\otimes_H M$.
	\end{remark}

	\subsection{The double Schouten--Nijenhuis \texorpdfstring{$H$}{H}-pseudobracket}\label{subsection of sn bra}

	For $\delta\in\PDer(A)$, define two linear maps
	$
	\delta^{(1,0)}  ,\ \delta^{(0,1)}  :
	(H\otimes H)\otimes_H A^{\otimes2}
	\to H^{\otimes3}\otimes_H A^{\otimes3}
	$
	by
	\begin{equation}\label{def of extension of $H$-pseudoderivation}
		\begin{aligned}
			\delta^{(1,0)}  (\chi)
			&=\sum(f_1{g_1}_{(-1)}\otimes h_1\otimes h_2)\otimes_H
			({g_1}_{(2)}u_1\otimes{g_1}_{(3)}v_1\otimes a_2),\\
			\delta^{(0,1)}  (\chi)
			&=\sum(f_2{g_2}_{(-1)}\otimes h_1\otimes h_2)\otimes_H
			(a_1\otimes{g_2}_{(2)}u_2\otimes{g_2}_{(3)}v_2),
		\end{aligned}
	\end{equation}
	where $
	\chi=(h_1\otimes h_2)\otimes_H(a_1\otimes a_2)$,
	$\delta(a_j)=\sum(f_j\otimes g_j)\otimes_H(u_j\otimes v_j)$, $j=1,2$.
	One can show that these two maps are well-defined, and
	$$
	\delta^{(0,1)}
	=(\id\otimes_H\sigma_3)
	\delta^{(1,0)}
	(\id\otimes_H\sigma_2).
	$$
Using \eqref{def of extension of $H$-pseudoderivation}  define two bilinear maps
	$
	\ldb-*-\rdb_l^{\sim}$, $\ldb-*-\rdb_r^{\sim}$ from 
	$\PDer(A)\otimes\PDer(A)$
	to
	$\operatorname{Hom}
	(A,H^{\otimes3}\otimes_H A^{\otimes3})
	$
	by
	\begin{equation}\label{def of sim bracket}
		\begin{aligned}
			\ldb\delta*\beta\rdb_l^{\sim}(a)
			&=\delta^{(1,0)}  (\beta(a))
			-(\sigma_2\otimes_H\id)\beta^{(0,1)} (\delta(a)),\\
			\ldb\delta*\beta\rdb_r^{\sim}(a)
			&=\delta^{(0,1)}  (\beta(a))
			-(\sigma_2\otimes_H\id)\beta^{(1,0)} (\delta(a)),
		\end{aligned}
	\end{equation}
where  $\delta,\beta\in\PDer(A)$,  $a\in A$. By \eqref{def of h on pder},
	\eqref{def of extension of $H$-pseudoderivation} and
	\eqref{def of sim bracket},  we have
	\begin{equation}\label{relation of sim}
		\ldb\delta*\beta\rdb_r^{\sim}
		=-(\sigma_2\otimes_H\id)\ldb\beta*\delta\rdb_l^{\sim}.
	\end{equation}
	\begin{equation}\label{def of h2 linear of sim}
		\begin{aligned}
			\ldb f\delta*g\beta\rdb_l^{\sim}(a)
			&=((f\otimes g\otimes 1_H)\otimes_H1_H)
			\ldb\delta*\beta\rdb_l^{\sim}(a),\\
			\ldb f\delta*g\beta\rdb_r^{\sim}(a)
			&=((f\otimes g\otimes 1_H)\otimes_H1_H)
			\ldb\delta*\beta\rdb_r^{\sim}(a),
		\end{aligned}
	\end{equation}
	where 
	$f,g\in H$, $\delta,\beta\in\PDer(A)$ and $a\in A$.

	\begin{lemma}\label{lem of image of sim}
		Let $A$ be a finitely generated $H$-differential algebra.
		The images of  $
		\ldb-*-\rdb_l^{\sim}$ and $\ldb-*-\rdb_r^{\sim}$ given in \eqref{def of sim bracket}
		belong to the subspace of $\operatorname{Hom}
		(A,H^{\otimes3}\otimes_H A^{\otimes3})$ of linear maps satisfying \eqref{def of subspace}.
	\end{lemma}
	\begin{proof}
		For $\delta,\beta\in\PDer(A)$, $h\in H$ and $a\in A$,
		\eqref{def of extension of $H$-pseudoderivation} and
		\eqref{def of n fold deri} give
		$$
		\ldb\delta*\beta\rdb_l^{\sim}(ha)
		=((1_H\otimes1_H\otimes h)\otimes_H1_H)
		\ldb\delta*\beta\rdb_l^{\sim}(a).
		$$
		For $a,b\in A$, by Lemma \ref{lem of fouri map} we may write
		$$
		\delta(a)=\sum(f\otimes1_H)\otimes_H(u\otimes v),\quad
		\beta(b)=\sum(g\otimes1_H)\otimes_H(x\otimes y).
		$$
		By \eqref{def of n fold deri} and
		\eqref{def of extension of $H$-pseudoderivation} we get
		\begin{eqnarray*}
			&&\ldb\delta*\beta\rdb_l^{\sim}(ab)\\
			&=&\delta^{(1,0)}  (\beta(ab))
			-(\sigma_2\otimes_H\id)\beta^{(0,1)}(\delta(ab))\\
			&=&a\star_{(3,0)}\delta^{(1,0)}  (\beta(b))
			+\bigl(\delta^{(1,0)}  (\beta(a))\bigr)\star_{(3,0)}b\\
			&&+\sum(f\otimes g\otimes1_H)\otimes_H(u\otimes vx\otimes y)-a\star_{(3,0)}\bigl((\sigma_2\otimes_H\id)(\beta^{(0,1)})(\delta(b))\bigr)\\
			&&-\bigl((\sigma_2\otimes_H\id)\beta^{(0,1)}(\delta(a))\bigr)
			\star_{(3,0)}b-\sum(f\otimes g\otimes1_H)\otimes_H(u\otimes vx\otimes y)\\
			&=&a\star_{(3,0)}\ldb\delta*\beta\rdb_l^{\sim}(b)
			+\ldb\delta*\beta\rdb_l^{\sim}(a)\star_{(3,0)}b.
		\end{eqnarray*}
		Thus $\ldb\delta*\beta\rdb_l^{\sim}$ satisfies
		\eqref{def of subspace}. Similarly, $\ldb\delta*\beta\rdb_r^{\sim}$ also satisfies
		\eqref{def of subspace}.
	\end{proof}

	Therefore, by Lemma \ref{lem of image of sim}, Lemma \ref{prop of f iso} and Lemma \ref{lem of G} we get  two linear maps $$\ldb-*-\rdb_l:\PDer(A)\otimes \PDer(A)\to (H\otimes H)\otimes_H (\PDer(A)\otimes A),$$  $$\ldb-*-\rdb_r:\PDer(A)\otimes \PDer(A)\to (H\otimes H)\otimes_H (A\otimes \PDer(A))$$
	given by
	\begin{equation}\label{def of lr bracker}
		\begin{aligned}
			\ldb-*-\rdb_l
			&=((\id\otimes_H\mathcal F_l^{-1})\mathcal G^{-1})(\ldb-*-\rdb_l^{\sim}),\\
			\ldb-*-\rdb_r
			&=((\id\otimes_H\mathcal F_r^{-1})\mathcal G^{-1})(\ldb-*-\rdb_r^{\sim}),
		\end{aligned}
	\end{equation}
	respectively. These maps determine a bilinear map
	$$
	\ldb-*-\rdb_{\rm SN}:
	(A\oplus\PDer(A))^{\otimes2}
	\to
	(H\otimes H)\otimes_H(A\oplus\PDer(A))^{\otimes2}
	$$
	defined by,  for $a,b\in A$ and $\delta,\beta\in\PDer(A)$,
	\begin{equation}\label{def of sn bracket}
		\begin{aligned}
			\ldb a*b\rdb_{\rm SN}&=0,&
			\ldb\delta*a\rdb_{\rm SN}&=\delta(a),\\
			\ldb a*\delta\rdb_{\rm SN}
			&=-(\sigma_2\otimes_H\sigma_2)\delta(a),&
			\ldb\delta*\beta\rdb_{\rm SN}
			&=\ldb\delta*\beta\rdb_l+\ldb\delta*\beta\rdb_r.
		\end{aligned}
	\end{equation}
	Introduce another  gradation on the tensor algebra
	$\widetilde{\mathcal T}_A=T_{\Bbbk}(A\oplus\PDer(A))$ given by
	$$
	|a|=0\quad(a\in A),\quad
	|\delta|=1\quad(\delta\in\PDer(A)).
	$$
	Note that the natural $H$-action is given  by
	\begin{equation}\label{def of mod on tenso pder}
		h(x_1\otimes\cdots\otimes x_m)
		=\sum h_{(1)}x_1\otimes\cdots\otimes h_{(m)}x_m,
		\quad h1_{\Bbbk}=\epsilon(h)1_{\Bbbk},
	\end{equation}
	where $x_1,\ldots,x_m\in A\oplus\PDer(A)$, which makes $\widetilde{\mathcal T}_A$ an $H$-differential graded algebra with respect to the above gradation.
	\begin{lemma}\label{lem of free sn bracket}
		Let $A$ be a finitely generated $H$-differential algebra. Then there is a unique double Gerstenhaber $H$-pseudoalgebra structure $\ldb-*-\rdb_{\rm SN}$
		on $\widetilde{\mathcal T}_A$ satisfying \eqref{def of sn bracket}.
	\end{lemma}
	\begin{proof}
		We first check that $\ldb-*-\rdb_{\rm SN}$ satisfies
		\eqref{def of grad H2 linear} and \eqref{def of grad cyc symm} on generators of $A$ as an $H$-differential algebra..
		Note that  \eqref{def of map G} gives
		$$
		\mathcal G\bigl((\sigma_2\otimes_H\id)X\bigr)(a)
		=(\sigma_2\otimes_H\id)\mathcal G(X)(a),\quad
		X\in(H\otimes H)\otimes_H{\rm PDer}_3(A).
		$$
		Therefore, by $\mathcal F_r=\mathcal F_l\circ\sigma_2$, \eqref{relation of sim} and \eqref{def of lr bracker}, we have,
		$$\ldb\delta*\beta\rdb_l
		=-(\sigma_2\otimes_H\sigma_2)\ldb\beta*\delta\rdb_r,\quad \delta,\beta\in \PDer(A).$$
		Together with \eqref{def of sn bracket}, it follows that $\ldb-*-\rdb_{\rm SN}$ satisfies \eqref{def of grad cyc symm} on generators as an $H$-differential algebra.
		By \eqref{def of h2 linear of sim}, \eqref{def of h2 linear of g} and \eqref{def of lr bracker}, we obtain, for any $f,g\in H$,
		\begin{equation*}
			\ldb f\delta*g\beta\rdb_l
			=((f\otimes g)\otimes_H1_H)\ldb\delta*\beta\rdb_l,\quad
			\ldb f\delta*g\beta\rdb_r
			=((f\otimes g)\otimes_H1_H)\ldb\delta*\beta\rdb_r.
		\end{equation*}
		Thus,  \eqref{def of n fold deri}, \eqref{def of h on pder} and
		\eqref{def of sn bracket} imply
		that   $\ldb-*-\rdb_{\rm SN}$ satisfies \eqref{def of grad H2 linear}  for generators as an $H$-differential algebra.

		Extend $\ldb-*-\rdb_{\rm SN}$ to all $\tilde{\mathcal{T}}_A$ in the second argument by
		\eqref{def of grad libniz}, and in the first argument by the rule
		obtained from \eqref{def of grad cyc symm}. Therefore, $\ldb-*-\rdb_{\rm SN}$ satisfies \eqref{def of grad libniz} and \eqref{def of grad cyc symm}. Induction on degrees shows that $\ldb-*-\rdb_{\rm SN}$ has degree $-1$ and satisfies \eqref{def of grad H2 linear}.  Moreover, \eqref{def of grad libniz} and  \eqref{def of grad cyc symm} also prove uniqueness.

		It remains to show that $\ldb-*-\rdb_{\rm SN}$ satisfies \eqref{def of grad jacobi}.
		Let $\ldb-*-*-\rdb_{\rm SN}$ denote the right hand side of \eqref{def of grad jacobi}. By Lemma \ref{lem of grad Jacobiator properties},  it suffices to show $\ldb -*-*-\rdb_{\rm SN}=0$ on generators as an $H$-differential algebra.
		If at least two arguments
		belong to $A$, then by \eqref{def of sn bracket}, the conclusion holds.
		Again by Lemma \ref{lem of grad Jacobiator properties}, we only need to prove, for $\delta,\beta,\gamma\in\PDer(A)$ and $a\in A$ it holds that
		$$\ldb\delta*\beta*a\rdb_{\rm SN}=\ldb\delta*\beta*\gamma\rdb_{\rm SN}=0.$$
		By \eqref{def of sn bracket}, \eqref{def of L bracket}, \eqref{def of extension of $H$-pseudoderivation} and \eqref{def of lr bracker}, we obtain
		$$\ldb\delta*\ldb\beta*a\rdb_{\rm SN}\rdb_{{\rm SN},L}
		=\delta^{(1,0)} (\beta(a)),$$
		$$(\sigma_3\otimes_H\sigma_3)
		\ldb\beta*\ldb a*\delta\rdb_{\rm SN}\rdb_{{\rm SN},L}
		=-(\sigma_2\otimes_H\id)\beta^{(0,1)} (\delta(a)),$$
		$$(\sigma_3^2\otimes_H\sigma_3^2)
		\ldb a*\ldb\delta*\beta\rdb_{\rm SN}\rdb_{{\rm SN},L}
		=-\mathcal G(\id\otimes_H\mathcal F_l)
		\bigl(\ldb\delta*\beta\rdb_l\bigr)(a)=-\ldb\delta*\beta\rdb_l^{\sim}(a).$$
		Therefore, it follows that $\ldb\delta*\beta*a\rdb_{\rm SN}=0$ as required.

		Note that $\ldb\delta*\beta*\gamma\rdb_{\rm SN}$ belongs to
		$$
		H^{\otimes3}\otimes_H
		\bigl(\PDer(A)\otimes A\otimes A
		\oplus A\otimes\PDer(A)\otimes A
		\oplus A\otimes A\otimes\PDer(A)\bigr).
		$$
		By Lemma \ref{lem of grad Jacobiator properties}, it suffices to prove that its component in
		$H^{\otimes3}\otimes_H(\PDer(A)\otimes A\otimes A)$ is zero, that is
		\begin{equation}\label{first component of jacobiator}
			\ldb\delta*\ldb\beta*\gamma\rdb_l\rdb_{l,L}
			+(\sigma_3\otimes_H\sigma_3)
			\ldb\beta*\ldb\gamma*\delta\rdb_r\rdb_{{\rm SN},L}+
			(\sigma_3^2\otimes_H\sigma_3^2)
			\ldb\gamma*\ldb\delta*\beta\rdb_l\rdb_{r,L}=0.
		\end{equation}

		By Remark \ref{rema of f3} and Remark \ref{rema of g4}, there is a linear injective map
		$$
		\mathcal W=\mathcal{G}_4(\id\otimes_H\mathcal F_3):
		H^{\otimes3}\otimes_H(\PDer(A)\otimes A\otimes A)
		\to
		\operatorname{Hom}(A,H^{\otimes4}\otimes_H A^{\otimes4})
		$$
		given by
		\begin{equation}\label{def of map w}
			\begin{aligned}
				&\mathcal W\bigl((h_1\otimes h_2\otimes h_3)\otimes_H
				(\eta\otimes b\otimes c)\bigr)(a)\\
				=&
				\sum(h_1f_{(1)}\otimes h_2f_{(2)}\otimes h_3f_{(3)}\otimes g)
				\otimes_H
				(u\otimes f_{(-4)}b\otimes f_{(-5)}c\otimes v),
			\end{aligned}
		\end{equation}
		where $h_1,h_2,h_3\in H$, $a,b,c\in A$, $\eta\in \PDer(A)$, $\eta(a)=\sum(f\otimes g)\otimes_H(u\otimes v)$.
		For any $\delta\in\PDer(A)$, one can define three well-defined linear maps $\delta^{(1,0,0)} $, $\delta^{(0,1,0)} $ and $\delta^{(0,0,1)} $ from $H^{\otimes 3}\otimes_H A^{\otimes 3}$ to $H^{\otimes 4}\otimes_H A^{\otimes 4}$ by
		\begin{align*}
			&\delta^{(1,0,0)}
			\bigl((h_1\otimes h_2\otimes h_3)\otimes_H(a\otimes b\otimes c)\bigr)\\
			=&
			\sum(fg_{(-1)}\otimes h_1\otimes h_2\otimes h_3)\otimes_H
			(g_{(2)}u\otimes g_{(3)}v\otimes b\otimes c),\\
			&\delta^{(0,1,0)}
			\bigl((h_1\otimes h_2\otimes h_3)\otimes_H(b\otimes a\otimes c)\bigr)\\
			=&
			\sum(fg_{(-1)}\otimes h_1\otimes h_2\otimes h_3)\otimes_H
			(b\otimes g_{(2)}u\otimes g_{(3)}v\otimes c),\\
			&\delta^{(0,0,1)}
			\bigl((h_1\otimes h_2\otimes h_3)\otimes_H(b\otimes c\otimes a)\bigr)\\
			=&
			\sum(fg_{(-1)}\otimes h_1\otimes h_2\otimes h_3)\otimes_H
			(b\otimes c\otimes g_{(2)}u\otimes g_{(3)}v),
		\end{align*}
		where  $a,b,c\in A$, $h_1,h_2,h_3\in H$, and	$
		\delta(a)=\sum(f\otimes g)\otimes_H(u\otimes v)$.

		For the first term of the left hand of \eqref{first component of jacobiator}, by \eqref{def of map w}, \eqref{def of map fl}, \eqref{def of L bracket},
		\eqref{def of lr bracker} and \eqref{def of sim bracket}, we obtain
		\begin{eqnarray*}
			&&\mathcal W\bigl(
			\ldb\delta*\ldb\beta*\gamma\rdb_l\rdb_{l,L}
			\bigr)(a)\\
			&=&
			(\delta^{(1,0,0)} )
			\bigl(\mathcal G(\id\otimes_H\mathcal F_l)
			(\ldb\beta*\gamma\rdb_l)(a)\bigr)-(\sigma_3\otimes_H \id)\beta^{(0,1,0)}
			\gamma^{(0,1)}(\delta(a))\\
			&&+(\sigma_{(1,3)}\otimes_H \id)\gamma^{(0,0,1)}
			\beta^{(0,1)}(\delta(a))\\
			&=&
			(\delta^{(1,0,0)} )
			\bigl(\ldb\beta*\gamma\rdb_l^{\sim}(a)\bigr)-(\sigma_3\otimes_H \id)\beta^{(0,1,0)}
			\gamma^{(0,1)}(\delta(a))\\
			&&+(\sigma_{(1,3)}\otimes_H \id)\gamma^{(0,0,1)}
			\beta^{(0,1)}(\delta(a))\\
			&=&
			(\delta^{(1,0,0)} )
			\beta^{(1,0)}(\gamma(a))-(\sigma_{(2,3)}\otimes_H \id)(\delta^{(1,0,0)} )
			\gamma^{(0,1)}(\beta(a))\\
			&&-(\sigma_3\otimes_H \id)\beta^{(0,1,0)}
			\gamma^{(0,1)}(\delta(a))+(\sigma_{(1,3)}\otimes_H \id)\gamma^{(0,0,1)}
			\beta^{(0,1)}(\delta(a)).
		\end{eqnarray*}

		For the second term, \eqref{def of sn bracket},
		\eqref{def of map fr}, \eqref{def of L bracket} and
		\eqref{def of lr bracker} give
		\begin{eqnarray*}
			&&\mathcal W\bigl(
			(\sigma_3\otimes_H\sigma_3)
			\ldb\beta*\ldb\gamma*\delta\rdb_r\rdb_{{\rm SN},L}
			\bigr)(a)\\
			&=&
			(\sigma_3\otimes_H \id)\beta^{(0,1,0)}
			\bigl(\mathcal G(\id\otimes_H\mathcal F_r)
			(\ldb\gamma*\delta\rdb_r)(a)\bigr)\\
			&=&
			(\sigma_3\otimes_H \id)\beta^{(0,1,0)}
			\bigl(\ldb\gamma*\delta\rdb_r^{\sim}(a)\bigr)\\
			&=&
			(\sigma_3\otimes_H \id)\beta^{(0,1,0)}
			\gamma^{(0,1)}(\delta(a))-(\sigma_2\otimes_H \id)\beta^{(0,1,0)}
			\delta^{(1,0)}(\gamma(a)).
		\end{eqnarray*}

	Similarly, for the third term,  we have
		\begin{eqnarray*}
			&&\mathcal W\bigl(
			(\sigma_3^2\otimes_H\sigma_3^2)
			\ldb\gamma*\ldb\delta*\beta\rdb_l\rdb_{r,L}
			\bigr)(a)\\
			&=&
			(\sigma_{(1,3,2)}\otimes_H \id)\gamma^{(0,0,1)}
			\bigl(\mathcal G(\id\otimes_H\mathcal F_l)
			(\ldb\delta*\beta\rdb_l)(a)\bigr)-(\delta^{(1,0,0)} )
			\beta^{(1,0)}(\gamma(a))\\
			&&+(\sigma_2\otimes_H \id)\beta^{(0,1,0)}
			\delta^{(1,0)}(\gamma(a))\\
			&=&
			(\sigma_{(1,3,2)}\otimes_H \id)\gamma^{(0,0,1)}
			\bigl(\ldb\delta*\beta\rdb_l^{\sim}(a)\bigr)-(\delta^{(1,0,0)} )
			\beta^{(1,0)}(\gamma(a))\\
			&&+(\sigma_2\otimes_H \id)\beta^{(0,1,0)}
			\delta^{(1,0)}(\gamma(a))\\
			&=&
			(\sigma_{(1,3,2)}\otimes_H \id)\gamma^{(0,0,1)}
			\delta^{(1,0)}(\beta(a))-(\sigma_{(1,3)}\otimes_H \id)\gamma^{(0,0,1)}
			\beta^{(0,1)}(\delta(a))\\
			&&-(\delta^{(1,0,0)} )
			\beta^{(1,0)}(\gamma(a))+(\sigma_2\otimes_H \id)\beta^{(0,1,0)}
			\delta^{(1,0)}(\gamma(a)).
		\end{eqnarray*}
		Note that
		$$(\sigma_{(1,3,2)}\otimes_H \id)\gamma^{(0,0,1)}
		\delta^{(1,0)}(\beta(a))=(\sigma_{(2,3)}\otimes_H \id)(\delta^{(1,0,0)} )
		\gamma^{(0,1)}(\beta(a)).$$
		Therefore,	since $\mathcal{W}$ is injective, adding the three expansions gives \eqref{first component of jacobiator}.
	\end{proof}

	Let $J$ be the two-sided ideal of $\widetilde{\mathcal T}_A$
	generated by
	\begin{equation}\label{def of ideal j}
		a\otimes b-ab,\quad a\otimes\delta-a\delta,\quad
		\delta\otimes a-\delta a,\quad 1_A-1_{\Bbbk},
		\quad a,b\in A,\quad\delta\in\PDer(A).
	\end{equation}
	There is a canonical
	identification
	$
	\widetilde{\mathcal T}_A/J=T_A\PDer(A)$, denoted by  $\mathcal T_A$ hereafter.

	\begin{theorem}\label{theo of sn bracket}
		Let $A$ be a finitely generated $H$-differential algebra. Then there
		is a unique double Gerstenhaber $H$-pseudoalgebra structure
		$\ldb-*-\rdb_{\rm SN}$ on $\mathcal T_A$ satisfying \eqref{def of sn bracket}, or equivalently, the
		$H$-action and $\ldb-*-\rdb_{\rm SN}$ on $\widetilde{\mathcal T}_A$ descend
		to $\mathcal T_A$.
	\end{theorem}
	\begin{proof}
		By \eqref{def of differential} and \eqref{mod 1}, for $h\in H$,
		$a,b\in A$ and $\delta\in\PDer(A)$, we have
		\begin{align*}
			h\bigl(a\otimes b-(ab)\bigr)
			&=\sum\bigl(h_{(1)}a\otimes h_{(2)}b
			-((h_{(1)}a)(h_{(2)}b))\bigr)\in J,\\
			h\bigl(a\otimes\delta-(a\delta)\bigr)
			&=\sum\bigl(h_{(1)}a\otimes h_{(2)}\delta
			-((h_{(1)}a)(h_{(2)}\delta))\bigr)\in J,\\
			h\bigl(\delta\otimes a-(\delta a)\bigr)
			&=\sum\bigl(h_{(1)}\delta\otimes h_{(2)}a
			-((h_{(1)}\delta)(h_{(2)}a))\bigr)\in J,\\
			h(1_A-1_{\Bbbk})
			&=\epsilon(h)(1_A-1_{\Bbbk})\in J.
		\end{align*}
		Thus the $H$-action descends to $\mathcal T_A$,
		and the quotient map
		$
		\pi:\widetilde{\mathcal T}_A\to\mathcal T_A
		$
		is an $H$-module homomorphism.

		By Lemma \ref{lem of fouri map}, $H\otimes H$ is a free right
		$H$-module. Consequently,
		$$\ker\big(
		\id\otimes_H(\pi\otimes\pi)
		\big)=
		(H\otimes H)\otimes_H
		\big(J\otimes\widetilde{\mathcal T}_A
		+\widetilde{\mathcal T}_A\otimes J\big).
		$$
		Therefore, by \eqref{def of grad cyc symm} and
		\eqref{def of grad libniz}, it  suffices to show that
		\begin{equation}\label{tyu}
			\bigl(\id\otimes_H(\pi\otimes\pi)\bigr)
			\ldb z*x\rdb_{\rm SN}=0
		\end{equation}
		for $z\in A\oplus\PDer(A)$ and every defining relation $x$
		in \eqref{def of ideal j}. In this proof, $a,b,c\in A$, $\delta,\beta\in \PDer(A)$.

		By
		\eqref{def of grad libniz} and \eqref{def of n fold deri}, we have
		$$
		\bigl(\id\otimes_H(\pi\otimes\pi)\bigr)
		\ldb\delta*\bigl(a\otimes b-(ab)\bigr)\rdb_{\rm SN}=
		\delta(a)\star_{(2,0)}b
		+a\star_{(2,0)}\delta(b)-\delta(ab)=0.
		$$
		By \eqref{def of sn bracket}, it is clear that 	$
		\ldb c*\bigl(a\otimes b-(ab)\bigr)\rdb_{\rm SN}=0$ and $\ldb z*(1_A-1_\Bbbk)\rdb_{\rm SN}=0$ for $z\in A\oplus\PDer(A)$.

		Using \eqref{def of n fold deri},
		\eqref{def of extension of $H$-pseudoderivation} and
		\eqref{def of sim bracket}, we obtain
		\begin{eqnarray*}
			&&\ldb\delta*(\beta b)\rdb_l^{\sim}(c)\\
			&=&
			\delta^{(1,0)}\bigl((\beta b)(c)\bigr)
			-(\sigma_2\otimes_H\id)(\beta b)^{(0,1)}(\delta(c))\\
			&=&
			\bigl(
			\delta^{(1,0)}(\beta(c))
			-(\sigma_2\otimes_H\id)\beta^{(0,1)}(\delta(c))
			\bigr)\star_{(2,1)}b
			+\mathcal G(\id\otimes_H\mathcal F_l)
			\bigl(\beta\star_{(2,0)}\delta(b)\bigr)(c)\\
			&=&
			\ldb\delta*\beta\rdb_l^{\sim}(c)\star_{(2,1)}b
			+\mathcal G(\id\otimes_H\mathcal F_l)
			\bigl(\beta\star_{(2,0)}\delta(b)\bigr)(c)\\
			&=&
			\mathcal G(\id\otimes_H\mathcal F_l)
			\bigl(
			\ldb\delta*\beta\rdb_l\star_{(2,0)}b
			+\beta\star_{(2,0)}\delta(b)
			\bigr)(c),
		\end{eqnarray*}
		and
		\begin{eqnarray*}
			&&\ldb\delta*(\beta b)\rdb_r^{\sim}(c)\\
			&=&
			\delta^{(0,1)}\bigl((\beta b)(c)\bigr)
			-(\sigma_2\otimes_H\id)(\beta b)^{(1,0)}(\delta(c))\\
			&=&
			\bigl(
			\delta^{(0,1)}(\beta(c))
			-(\sigma_2\otimes_H\id)\beta^{(1,0)}(\delta(c))
			\bigr)\star_{(2,2)}b\\
			&=&
			\ldb\delta*\beta\rdb_r^{\sim}(c)\star_{(2,2)}b\\
			&=&
			\mathcal G(\id\otimes_H\mathcal F_r)
			\bigl(\ldb\delta*\beta\rdb_r\star_{(2,0)}b\bigr)(c).
		\end{eqnarray*}
		Therefore, by \eqref{def of sn bracket} and \eqref{def of lr bracker}, it follows
		\begin{equation*}
			\ldb\delta*(\beta b)\rdb_{\rm SN}
			=\ldb\delta*(\beta b)\rdb_l+\ldb\delta*(\beta b)\rdb_r=\ldb\delta*\beta\rdb_{\rm SN}\star_{(2,0)}b
			+\beta\star_{(2,0)}\delta(b).
		\end{equation*}
		Thus, by \eqref{def of grad libniz}, we obtain
		\begin{eqnarray*}
			&&\bigl(\id\otimes_H(\pi\otimes\pi)\bigr)
			\ldb\delta*
			\bigl(\beta\otimes b-(\beta b)\bigr)\rdb_{\rm SN}\\
			&=&
			\ldb\delta*\beta\rdb_{\rm SN}\star_{(2,0)}b
			+\beta\star_{(2,0)}\delta(b)
			-\ldb\delta*(\beta b)\rdb_{\rm SN}=0.
		\end{eqnarray*}
		Similarly, we have
		$$\bigl(\id\otimes_H(\pi\otimes\pi)\bigr)
		\ldb\delta*
		\bigl(b\otimes\beta-(b\beta)\bigr)\rdb_{\rm SN}=0.$$

		By \eqref{def of grad libniz} and \eqref{def of h on pder}, we have
		$$\bigl(\id\otimes_H(\pi\otimes\pi)\bigr)
		\ldb a*
		\bigl(\beta\otimes b-(\beta b)\bigr)\rdb_{\rm SN}\\
		=
		\ldb a*\beta\rdb_{\rm SN}\star_{(2,0)}b
		-\ldb a*(\beta b)\rdb_{\rm SN}=0,
		$$
		$$
		\bigl(\id\otimes_H(\pi\otimes\pi)\bigr)
		\ldb a*
		\bigl(b\otimes\beta-(b\beta)\bigr)\rdb_{\rm SN}\\
		=
		b\star_{(2,0)}\ldb a*\beta\rdb_{\rm SN}
		-\ldb a*(b\beta)\rdb_{\rm SN}=0.
		$$
		Therefore, \eqref{tyu} holds.
	\end{proof}

	We call $\ldb-*-\rdb_{\rm SN}$ the double Schouten--Nijenhuis
	$H$-pseudobracket on $\mathcal T_A$.
\begin{remark}\label{rem of ordinary additive schouten}
	For $H=\Bbbk$,
	Theorem \ref{theo of sn bracket} is
	\cite[Theorem 3.2.2]{VdB}.
\end{remark}
\begin{remark}\label{rem of multiplicative schouten}
	When $H$=$\Bbbk[\mathcal S,\mathcal S^{-1}]$,  and $A$ is an algebra of  noncommutative difference Laurent polynomial in
	finitely many difference generators, the double Schouten--Nijenhuis bracket has been constructed in \cite[Proposition 11]{CW}.
\end{remark}

	\subsection{The relation between $H$-pseudoderivations and \texorpdfstring{$n$}{n}-fold \texorpdfstring{$H$}{H}-pseudobrackets}

	Throughout this subsection, $A$ is a finitely generated
	$H$-differential algebra.
	Let ${\rm PB}^n(A)$ $(n\ge1)$ denote the space of all $n$-fold  $H$-pseudobrackets (see Definition \ref{def of dou pse bra}),  and set
	$$
	{\rm PB}^0(A)=A/([A,A]+H_+A),\quad
	{\rm PB}^\bullet(A)=\bigoplus_{n\ge0}{\rm PB}^n(A).
	$$
	We call ${\rm PB}^\bullet(A)$ the space of multi-fold $H$-pseudobrackets.
	Then we have the following result.
	\begin{proposition}\label{prop of map h}
		There is a well-defined degree-preserving linear map
		$
		\mathcal{H}:\mathcal T_A\to{\rm PB}^\bullet(A)
		$
		with $\mathcal{H}(a)=\textstyle\int a$ for $a\in A$ and, for
		$\vartheta=\delta_1\cdots\delta_n\in\mathcal T_A^n$, $n\ge1$,
		\begin{equation}\label{def of gamma}
			\ldb a_1*\cdots*a_n\rdb_{\mathcal{H}(\vartheta)}=
			\sum_{j=0}^{n-1}(-1)^{(n-1)j}
			(\sigma_n^j\otimes_H\sigma_n^j)
			\ldb a_{\sigma_n^j(1)}*\cdots*a_{\sigma_n^j(n)}
			\rdb_{\mathcal{H}(\vartheta)}^{\sim},
		\end{equation}
		where, if we write
		$\delta_i(a_i)=\sum(f_i\otimes g_i)\otimes_H(u_i\otimes v_i)\in (H\otimes H)\otimes_H A^{\otimes 2}$, $i=1,2,\cdots,n$, then
		\begin{equation}\label{def of gamma unsymmetrized}
			\begin{aligned}
				&\ldb a_1*\cdots*a_n\rdb_{\mathcal{H}(\vartheta)}^{\sim}\\
				=&
				\sum(g_1{f_1}_{(-1)}\otimes\cdots\otimes g_n{f_n}_{(-1)})
				\otimes_H\\
				&\quad\quad
				\bigl(({f_n}_{(2)}u_n)({f_1}_{(3)}v_1)
				\otimes({f_1}_{(2)}u_1)({f_2}_{(3)}v_2)
				\otimes\cdots\otimes
				({f_{n-1}}_{(2)}u_{n-1})({f_n}_{(3)}v_n)\bigr).
			\end{aligned}
		\end{equation}
		Moreover, $\mathcal{H}$ factors through
		$\mathcal T_A/([\mathcal T_A,\mathcal T_A]+H_+\mathcal T_A)$,
		where $[-,-]$ is the graded commutator.
	\end{proposition}

	\begin{proof}
		Note that there is a well-defined linear isomorphism $(H\otimes H)\otimes_H A^{\otimes2}
		\to H\otimes A^{\otimes2}$ given by
		$$
		(f\otimes g)\otimes_H(u\otimes v)
		\mapsto
		\sum gf_{(-1)}\otimes f_{(2)}u\otimes f_{(3)}v
		$$
		with inverse $g\otimes u\otimes v\mapsto
		(1_H\otimes g)\otimes_H(u\otimes v)$.
		Consequently, \eqref{def of gamma unsymmetrized} is independent
		of all representatives, and hence we may write
		$$
		\delta_i(a_i)=\sum(1_H\otimes g_i)\otimes_H(u_i\otimes v_i)
		\quad 1\le i\le n,
		$$
		without loss of generality. Then we have
		\begin{equation}\label{p1}
			\ldb a_1*\cdots*a_n\rdb_{\mathcal{H}(\vartheta)}^{\sim}
			=\sum(g_1\otimes\cdots\otimes g_n)\otimes_H
			(u_nv_1\otimes u_1v_2\otimes\cdots\otimes u_{n-1}v_n).
		\end{equation}
		By \eqref{def of bimodule on pder}, it follows that
		$$
		(\delta_i b)(a_i)=\sum(1_H\otimes g_i)\otimes_H(u_i b\otimes v_i),
		\quad
		(b\delta_i)(a_i)=\sum(1_H\otimes g_i)\otimes_H(u_i\otimes b v_i).
		$$
		Therefore, $\mathcal{H}$ is well-defined.

		Next we  show that $\mathcal{H}(\vartheta)\in{\rm PB}^n(A)$. It follows from \eqref{def of gamma} that
		$$
		\ldb a_1*\cdots*a_n\rdb_{\mathcal{H}(\vartheta)}
		=(-1)^{n-1}(\sigma_n\otimes_H\sigma_n)
		\ldb a_2*\cdots*a_n*a_1\rdb_{\mathcal{H}(\vartheta)}.
		$$
		Note that
		$\delta_i(h_i a_i)=(1_H\otimes h_i)\delta_i(a_i)$ since $\delta_i\in\PDer(A)$. Hence, by \eqref{p1} and \eqref{def of gamma}, we obtain
		\begin{equation*}
			\ldb h_1a_1* \cdots*h_na_n \rdb_{\mathcal{H}(\vartheta)}=((h_1\otimes \cdots\otimes h_n)\otimes_H 1_H)\ldb a_1* \cdots*a_n \rdb_{\mathcal{H}(\vartheta)}.
		\end{equation*}
		$\delta_i\in\PDer(A)$ yields $\delta_i(a_ib)=a_i\star_{(2,0)} \delta_i(b)+\delta_i(a_i)\star_{(2,0)} b$.
		Hence,  \eqref{p1}and \eqref{def of gamma} yield
		$$
		\ldb {a_1}*\cdots *{a_{n-1}}* (bc)\rdb =b\star_{(n,0)}\ldb {a_1}*\cdots {a_{n-1}}* c\rdb_{\mathcal{H}(\vartheta)} +\ldb {a_1}*\cdots* {a_{n-1}}*b\rdb_{\mathcal{H}(\vartheta)} \star_{(n,0)}c.
		$$
		Thus $\mathcal{H}(\vartheta)\in{\rm PB}^n(A)$.

		Note that \eqref{def of gamma} gives
		$$
		\mathcal{H}(\delta_n\delta_1\cdots\delta_{n-1})
		=(-1)^{n-1}\mathcal{H}(\delta_1\cdots\delta_n).
		$$
		Moreover, \eqref{p1} gives
$$
\mathcal H(a\vartheta)=\mathcal H(\vartheta a),\quad a\in A.
$$
Together with the preceding cyclic identity, this proves
$\mathcal H([\mathcal T_A,\mathcal T_A])=0$. By \eqref{def of h on pder}, \eqref{hopf 4} and \eqref{hopf 5}, we  obtain
		$$
		(h\delta_i)(a_i)=\sum (h\otimes g_i)\otimes_H (u_i\otimes v_i)
		=\sum(1_H\otimes g_i h_{(-1)})\otimes_H
		(h_{(2)}u_i\otimes h_{(3)}v_i).
		$$
		Therefore, by \eqref{p1} and \eqref{n m tau}, we obtain
		\begin{align*}
			\ldb a_1*\cdots*a_n\rdb_{\mathcal{H}(h\vartheta)}^{\sim}
			&=
			\sum(g_1h_{(-1)}\otimes\cdots\otimes g_nh_{(-n)})\otimes_H
			h_{(n+1)}(u_nv_1\otimes\cdots\otimes u_{n-1}v_n)\\
			&=
			\epsilon(h)\ldb a_1*\cdots*a_n\rdb_{\mathcal{H}(\vartheta)}^{\sim}.
		\end{align*}
		Thus, \eqref{def of gamma} yields
		$\mathcal{H}(h\vartheta)=\epsilon(h)\mathcal{H}(\vartheta)$, which implies $\mathcal{H}(H_+\mathcal T_A)=0$.
	\end{proof}

	\begin{remark}\label{rem of not iso}
	For $H=\Bbbk$, this agrees with the map $\mu$ in \cite[Proposition 4.1.1]{VdB}. Moreover, Van den Bergh has shown that $\mu$ need not be an isomorphism in \cite[Example 4.4.2]{VdB}.
	\end{remark}

	From now on, we write $\mathcal T_A/([\mathcal T_A,\mathcal T_A]+H_+\mathcal T_A)$ as $\textstyle\int \mathcal T_A$,  denote by $\textstyle\int \vartheta$ the image of $\vartheta\in\mathcal T_A$, and write $\ldb-*\cdots*-\rdb_{\mathcal{H}(\vartheta)}$ and $\ldb-*\cdots*-\rdb_{\mathcal{H}(\textstyle\int \vartheta)}$ as
	$\ldb-*\cdots*-\rdb_{\vartheta}$.
	By Lemma \ref{lem of grad lie bracket} and Theorem \ref{theo of sn bracket}, $(\textstyle\int\mathcal T_A)[1]$
	is a graded Lie algebra with the bracket $\{-,-\}_{\rm SN}$
	defined by
	$$	\{\textstyle{\textstyle\int}\vartheta_1,\textstyle{\textstyle\int} \vartheta_2\}_{\rm SN}=\textstyle{\textstyle\int}\sum\epsilon(f)\epsilon(g)uv,\ \ \text {if\ \ }\  \ldb \vartheta_1*\vartheta_2\rdb_{\rm SN}=\sum(f\otimes g)\otimes_H(u\otimes v).$$
	Moreover, $\mathcal T_A$ is a $
	(\textstyle\int\mathcal T_A)[1]$-module with the action given by
	$\textstyle{\textstyle\int} (\vartheta_1).\vartheta_2 =\sum\epsilon(f)g(uv)$.

	\begin{lemma}\label{lem of sn and X}
		For $\vartheta\in\mathcal T_A^n$, $n\ge1$, and
		$a_1,\ldots,a_n\in A$, we have
		$$
		\ldb a_1*\cdots*a_n\rdb_\vartheta
		=
		(-1)^{n(n-1)/2}
		\ldb a_1*\cdots*
		\ldb a_{n-1}*((\textstyle\int\vartheta). a_n)
		\rdb_{\rm SN}\cdots\rdb_{{\rm SN},L}.
		$$
	\end{lemma}

	\begin{proof}
		It suffices to show this for
		$
		\vartheta=\delta_1\cdots\delta_n$ with
		$\delta_1,\ldots,\delta_n\in\PDer(A)$.
		We write
		$$
		\delta_i(a_j)=\ldb \delta_i*a_j\rdb_{\rm SN}
		=\sum(1_H\otimes g_{ij})\otimes_H(u_{ij}\otimes v_{ij}),
		\quad 1\le i,j\le n.
		$$
		By \eqref{def of grad cyc symm} and \eqref{def of grad libniz}, we obtain
		$$	\ldb\vartheta*a_n\rdb_{\rm SN}=
		\sum_{i=1}^n(-1)^{(n-1)i}
		\sum(1_H\otimes g_{in})\otimes_H
		\bigl(
		u_{in}\delta_{i+1}\cdots\delta_n
		\otimes
		\delta_1\cdots\delta_{i-1}v_{in}
		\bigr).
		$$
		Therefore, we have
		\begin{equation*}
			(\textstyle\int\vartheta). a_n
			=
			\sum_{i=1}^n(-1)^{(n-1)i}
			\sum g_{in}\bigl(
			u_{in}\delta_{i+1}\cdots\delta_n
			\delta_1\cdots\delta_{i-1}v_{in}
			\bigr).
		\end{equation*}
		Hence, by
		\eqref{def of grad H2 linear},
		\eqref{def of grad libniz}, \eqref{def of L bracket} and \eqref{p1}, we obtain
		\begin{eqnarray*}
			&&\ldb a_1*\cdots*
			\ldb a_{n-1}*((\textstyle\int\vartheta). a_n)
			\rdb_{\rm SN}\cdots\rdb_{{\rm SN},L}\\
			&=&\sum_{i=1}^n(-1)^{(n-1)i}\ldb a_1*\cdots*
			\ldb a_{n-1}*\sum g_{in}\bigl(
			u_{in}\delta_{i+1}\cdots\delta_n
			\delta_1\cdots\delta_{i-1}v_{in}
			\bigr)
			\rdb_{\rm SN}\cdots\rdb_{{\rm SN},L}\\
			&=&\sum_{i=1}^n(-1)^{(n-1)i}(-1)^{n(n-1)/2}
			\sum\bigl(\bigotimes_{j=1}^{n}g_{i+j,j}\bigr)
			\otimes_H
			\bigl(
			u_{in}v_{i+1,1}
			\otimes
			\bigotimes_{j=2}^{n}
			(u_{i+j-1,j-1}v_{i+j,j})
			\bigr)\\
			&=&
			(-1)^{n(n-1)/2}
			\sum_{j=0}^{n-1}(-1)^{(n-1)j}
			(\sigma_n^j\otimes_H\sigma_n^j)
			\ldb a_{\sigma_n^j(1)}*\cdots*a_{\sigma_n^j(n)}
			\rdb_{\mathcal H(\vartheta)}^{\sim}\\
			&=&
			(-1)^{n(n-1)/2}\ldb a_1*\cdots*a_n\rdb_\vartheta,
		\end{eqnarray*}
		as required.
	\end{proof}

Using this lemma, we have the following result.
	\begin{theorem}\label{theo of ddppa}
		For $P\in\mathcal T_A^2$ and $a,b,c\in A$, we have
		\begin{equation*}
			\begin{aligned}
				&\ldb a*\ldb b*c\rdb_P\rdb_{P,L}
				+(\sigma_3\otimes_H\sigma_3)
				\ldb b*\ldb c*a\rdb_P\rdb_{P,L}\\
				&\quad+
				(\sigma_3^2\otimes_H\sigma_3^2)
				\ldb c*\ldb a*b\rdb_P\rdb_{P,L}
				=
				\frac12\ldb a*b*c\rdb_{\{{\textstyle\int} P,{\textstyle\int} P \}_{\rm SN} }.
			\end{aligned}
		\end{equation*}
	\end{theorem}

	\begin{proof}

		For $a\in A$ and homogeneous $\vartheta\in\mathcal T_A$, by Lemma \ref{lem of grad lie bracket}, we have
		\begin{equation}\label{p2}
			(\textstyle\int P).\ldb a*\vartheta\rdb_{\rm SN}
			=
			\ldb((\textstyle\int P). a)*\vartheta\rdb_{\rm SN}
			-
			\ldb a*((\textstyle\int P). \vartheta)\rdb_{\rm SN}.
		\end{equation}
		Taking $\vartheta=b\in A$ and using
		Lemma \ref{lem of sn and X}, we obtain
		\begin{equation*}
			\ldb((\textstyle\int P). a)*b\rdb_{\rm SN}
			=
			\ldb a*((\textstyle\int P). b)\rdb_{\rm SN}
			=
			-\ldb a*b\rdb_P.
		\end{equation*}
		Hence it follows that, for any $a,b,c\in A$, $f,g\in H$,
		\begin{equation*}
			\ldb((\textstyle\int P). a)*(f\otimes g)\otimes_H (b\otimes c)\rdb_{{\rm SN},L}=-\ldb a*(f\otimes g)\otimes_H (b\otimes c)\rdb_{P,L}.
		\end{equation*}
		Consequently, by \eqref{def of grad jacobi}, we have
		\begin{eqnarray*}
			&&\ldb a*
			\ldb((\textstyle\int P). b)*
			((\textstyle\int P). c)\rdb_{\rm SN}
			\rdb_{{\rm SN},L}\\
			&=&
			-(\sigma_3\otimes_H\sigma_3)
			\ldb((\textstyle\int P). b)*
			\ldb((\textstyle\int P). c)*a\rdb_{\rm SN}
			\rdb_{{\rm SN},L}\\
			&&-
			(\sigma_3^2\otimes_H\sigma_3^2)
			\ldb((\textstyle\int P). c)*
			\ldb a*((\textstyle\int P). b)\rdb_{\rm SN}
			\rdb_{{\rm SN},L}\\
			&=&-(\sigma_3\otimes_H\sigma_3)
			\ldb b*\ldb c*a\rdb_P\rdb_{P,L}
			-(\sigma_3^2\otimes_H\sigma_3^2)
			\ldb c*\ldb a*b\rdb_P\rdb_{P,L},
		\end{eqnarray*}
		and
		$$\ldb a*
		\bigl(
		(\textstyle\int P).
		\ldb b*((\textstyle\int P). c)\rdb_{\rm SN}
		\bigr)\rdb_{{\rm SN},L}\\
		=
		-\ldb a*
		\ldb b*((\textstyle\int P). c)\rdb_{\rm SN}
		\rdb_{P,L}\\
		=
		\ldb a*\ldb b*c\rdb_P\rdb_{P,L}.
		$$
	By the difference of  the two identities and \eqref{p2}  (with $a=b$,
		$\vartheta=(\textstyle\int P). c$) yield
		$$\ldb a* b*c\rdb_P=-\ldb a*
		\ldb b*
		\bigl((\textstyle\int P).
		((\textstyle\int P). c)\bigr)
		\rdb_{\rm SN}\rdb_{{\rm SN},L}.$$
		Since $\mathcal T_A$ is a $
		(\textstyle\int\mathcal T_A)[1]$-module,	it follows that $\frac12	(\{\textstyle\int P,\textstyle\int P\}_{\rm SN}). c=(\textstyle\int P).
		((\textstyle\int P). c)$.
		Therefore, by Lemma \ref{lem of sn and X}, the conclusion follows.
	\end{proof}
\begin{remark}
When $H=\Bbbk$, Theorem \ref{theo of ddppa} is \cite[Theorem 4.2.3]{VdB}.
\end{remark}
By Theorem \ref{theo of ddppa} we get the following corollary.
	\begin{corollary}\label{cor of mr ele of sn}
		If $\{\textstyle\int P,\textstyle\int P\}_{\rm SN}=0$, then
		$A$ is a double Poisson $H$-pseudoalgebra with the double  $H$-pseudobracket $\ldb-*-\rdb_P$.
	\end{corollary}

By Remark \ref{rem of not iso}, $\mathcal{H}$ is not always an isomorphism. However, we shall now show that it is an isomorphism when $A$ is a free finitely generated $H$-differential algebra.
	\begin{proposition}\label{prop of h isomor}
		If $A=T_{\Bbbk}(H\otimes V)$ for a finite-dimensional vector space $V$,
		then
		$\mathcal{H}$  is a $\Bbbk$-linear isomorphism  from $\textstyle\int \mathcal T_A$ to ${\rm PB}^\bullet(A)$.
	\end{proposition}

	\begin{proof}
		Let $\{u_1,u_2,\cdots,u_\ell\}$  be a $\Bbbk$-basis of $V$.
		For $1\le i\le\ell$, let $\delta_i\in\PDer(A)$ be determined by
		$$
		\delta_i(u_j)=\delta_{ij}(1_H\otimes1_H)\otimes_H(1_A\otimes1_A),
		$$
		where $\delta_{ij}$ is the Kronecker notation. By \eqref{def of n fold deri},
		a double $H$-pseudoderivation is
		uniquely determined by its values at $u_1,\ldots,u_\ell$.
		By Lemma \ref{lem of fouri map},  $\PDer(A)$ is linearly spanned by the elements $a(S(f)\delta_i)b$, where
		\begin{equation}\label{p3}
			\bigl(a(S(f)\delta_i)b\bigr)(u_j)
			=\delta_{ij}(1_H\otimes f)\otimes_H(b\otimes a).
		\end{equation}
		Note that $\mathcal{H}|_{\int A}=\id$. Let $n\ge1$, $F\in{\rm PB}^n(A)$.
		Define
		\begin{equation}\label{p4}
			\mathcal{H}^{-1}(F)=\frac1n\sum_{i_1,\ldots,i_n=1}^{\ell}\sum
			\textstyle{\textstyle\int} (S(f_1)\delta_{i_1})b_2
			(S(f_2)\delta_{i_2})b_3\cdots
			(S(f_n)\delta_{i_n})b_1,
		\end{equation}
		where  
		$
		F(u_{i_1},\ldots,u_{i_n})
		=\sum(f_1\otimes\cdots\otimes f_n)\otimes_H
		(b_1\otimes\cdots\otimes b_n)$.
		Since for any $h\in H$,
		\begin{eqnarray*}
			&&\textstyle{\textstyle\int} (S(f_1h_{(1)})\delta_{i_1})b_2
			\cdots
			(S(f_nh_{(n)})\delta_{i_n})b_1\\
			&=&\textstyle{\textstyle\int} h_{(-n-1)} ((S(f_1)\delta_{i_1})h_{(2)}b_2
			\cdots
			(S(f_n)\delta_{i_n})h_{(1)}b_1)\\
			&=&\textstyle{\textstyle\int}\epsilon(h_{(-n-1)}) ((S(f_1)\delta_{i_1})h_{(2)}b_2
			\cdots
			(S(f_n)\delta_{i_n})h_{(1)}b_1)\\
			&=&\textstyle{\textstyle\int}(S(f_1)\delta_{i_1})h_{(2)}b_2
			\cdots
			(S(f_n)\delta_{i_n})h_{(1)}b_1,
		\end{eqnarray*}
		$\mathcal{H}^{-1}$ is well-defined.
		By \eqref{p3}, it holds that
		$$
		\bigl((S(f_j)\delta_{i_j})b_{j+1}\bigr)(u_k)
		=\delta_{i_jk}(1_H\otimes f_j)\otimes_H(b_{j+1}\otimes1_A).
		$$
		It follows from \eqref{p1} and \eqref{p4} that
		\begin{align*}
			(\mathcal{H}\mathcal{H}^{-1}(F))(u_{k_1},\ldots,u_{k_n})
			&=\frac1n\sum_{r=0}^{n-1}(-1)^{(n-1)r}
			(\sigma_n^r\otimes_H\sigma_n^r)
			F(u_{k_{\sigma_n^r(1)}},\ldots,u_{k_{\sigma_n^r(n)}})\\
			&=F(u_{k_1},\ldots,u_{k_n}).
		\end{align*}

Conversely, by \eqref{p1} and \eqref{p4}, we obtain
\begin{eqnarray*}
	&&(\mathcal{H}^{-1}\mathcal{H})(\textstyle{\int} (b_1S(f_1)\delta_{i_1})b_2
	(S(f_2)\delta_{i_2})b_3\cdots
	(S(f_n)\delta_{i_n}))\\
	&=& \frac1n\sum_{r=0}^{n-1}(-1)^{(n-1)r}
	\textstyle{\int} b_{n-r+1}(S(f_{n-r+1})\delta_{i_{n-r+1}})\cdots b_n
	(S(f_n)\delta_{i_n})\cdots b_{n-r}
	(S(f_{n-r})\delta_{i_{n-r}})\\
	&=&\textstyle{\int} (b_1S(f_1)\delta_{{i_1}})b_2
	(S(f_2)\delta_{i_2})b_3\cdots
	(S(f_n)\delta_{i_n}).
\end{eqnarray*}
Therefore, $\mathcal{H}$ is a $\Bbbk$-linear isomorphism.
	\end{proof}
	\begin{remark}
Van den Bergh has shown that $\mu$ (see Remark \ref{rem of not iso}) is an isomorphism for smooth algebras. Hence, if $H=\Bbbk$ then  Proposition \ref{prop of h isomor} is a special case of \cite[Proposition 4.1.2]{VdB}.
	\end{remark}
	
Combining Theorem \ref{theo of ddppa} and Proposition \ref{prop of h isomor} we get the following corollary.
	\begin{corollary}
		If $A=T_{\Bbbk}(H\otimes V)$ for a finite-dimensional vector space $V$,  and $P\in\mathcal T_A^2$, then
		$A$ is a double Poisson $H$-pseudoalgebra with the double $H$-pseudobracket $\ldb-*-\rdb_P$ if and only if $\{\textstyle\int P,\textstyle\int P\}_{\rm SN}=0$.
	\end{corollary}

	\section{Noncommutative differential calculus}\label{secDPHPcalculus}
In the setting of double Poisson algebras, differential calculus for double Lie algebroids was developed in \cite{Che}, Cartan identities and the double Dorfman bracket were established in \cite{AFH}, and the double Koszul bracket was constructed in \cite{VdB}. In this section, we extend some of these ideas to the setting of double Poisson $H$-pseudoalgebras.

	Throughout this section, $A$ is a finitely generated $H$-differential algebra.
	Recall from Subsection \ref{subsection of dr} that $\Omega^\bullet(A)$ is the
	algebra of noncommutative differential forms and $d$ is the derivation   given by \eqref{derivation of d prime} satisfying
	$$
	d^2=0,\quad dh=hd,\quad h\in H.
	$$
	We use the same symbol $d$ for the induced differential on  tensor
	product $H^{\otimes 2}\otimes_H (\Omega^\bullet(A))^{\otimes2}$. For homogeneous $\omega_1,\omega_2\in\Omega^\bullet(A)$,
	\begin{equation}\label{def of d on tensor}
		d\bigl((f\otimes g)\otimes_H(\omega_1\otimes\omega_2)\bigr)
		=(f\otimes g)\otimes_H
		\bigl(d\omega_1\otimes\omega_2+(-1)^{|\omega_1|}\omega_1\otimes d\omega_2\bigr).
	\end{equation}
	This is well-defined since $dh=hd$. It also holds that  $d^2=0$ on $H^{\otimes 2}\otimes_H (\Omega^\bullet(A))^{\otimes2}$.

	\subsection{The Dorfman \texorpdfstring{$H$}{H}-pseudobracket}
	For $\delta\in\PDer(A)$, define two linear maps $\iota_\delta$ of degree $-1$ and $\mathcal L_\delta$ of degree $0$ from
	$\Omega^\bullet(A)$ to $(H\otimes H)\otimes_H
	(\Omega^\bullet(A)\otimes\Omega^\bullet(A))$
	by
	\begin{equation}\label{def of map idelta}
		\iota_\delta(a)=0,\ \  \iota_\delta(da)=\delta(a),\ \ \iota_\delta(\omega_1\omega_2)
		=\iota_\delta(\omega_1)\star_{(2,0)}\omega_2+(-1)^{|\omega_1|}\omega_1\star_{(2,0)}\iota_\delta(\omega_2),
	\end{equation}
	and
	\begin{equation}\label{def of map Ldelta}
		\mathcal L_\delta(a)=\delta(a),\ \  \mathcal L_\delta(da)=d(\delta(a)),\ \
		\mathcal L_\delta(\omega_1\omega_2)
		=\mathcal L_\delta(\omega_1)\star_{(2,0)}\omega_2
		+\omega_1\star_{(2,0)}\mathcal L_\delta(\omega_2),
	\end{equation}
	respectively, where $a\in A$, homogeneous $\omega_1,\omega_2\in\Omega^\bullet(A)$. Note that both $\iota_\delta$ and $\mathcal L_\delta$ are well-defined. Indeed,   by
		\eqref{def of n fold deri} and \eqref{def of d on tensor} we have
		$$\iota_\delta(1_A)=\iota_\delta(d1_A)=\mathcal L_\delta(1_A)=\mathcal L_\delta(d1_A)=0,$$
		$$\iota_\delta(d(ab)-(da)b-adb)
		=\delta(ab)-\delta(a)\star_{(2,0)}b-a\star_{(2,0)}\delta(b)=0,$$
		\begin{eqnarray*}
			&&\mathcal L_\delta(d(ab)-(da)b-adb)\\&=&d\delta(ab)-d\delta(a)\star_{(2,0)}b-da\star_{(2,0)}\delta(b)-\delta(a)\star_{(2,0)}db-a\star_{(2,0)}d\delta(b)\\
			&=&d(\delta(ab)-\delta(a)\star_{(2,0)}b-a\star_{(2,0)}\delta(b))=0.
		\end{eqnarray*}

	\begin{proposition}\label{prop of cartan identity}
		Let $\delta\in\PDer(A)$, $h\in H$, $\omega\in \Omega^\bullet(A)$. Then the following statements hold.
		\begin{enumerate}
			\item 	$\mathcal L_\delta=d\iota_\delta+\iota_\delta d$, where the action of $d$ on $H^{\otimes 2}\otimes_H (\Omega^\bullet(A))^{\otimes2}$ is given  in \eqref{def of d on tensor}.
			\item $\iota_{h\delta}(\omega)
			=((h\otimes1_H)\otimes_H1_H)\iota_\delta(\omega)$ and $
			\iota_\delta(h\omega)
			=((1_H\otimes h)\otimes_H1_H)\iota_\delta(\omega)$.
			\item 	$\mathcal L_{h\delta}(\omega)
			=((h\otimes1_H)\otimes_H1_H)\mathcal L_\delta(\omega)$, and
			$\mathcal L_\delta(h\omega)
			=((1_H\otimes h)\otimes_H1_H)\mathcal L_\delta(\omega)$.
		\end{enumerate}
	\end{proposition}

	\begin{proof}
		(1)	For homogeneous $\omega_1,\omega_2\in\Omega^\bullet(A)$, by \eqref{def of d on tensor} and \eqref{def of map idelta}, we obtain
		\begin{align*}
			&(d\iota_\delta+\iota_\delta d)(\omega_1\omega_2)\\
			=&(d\iota_\delta+\iota_\delta d)(\omega_1)\star_{(2,0)}\omega_2
			+\omega_1\star_{(2,0)}(d\iota_\delta+\iota_\delta d)(\omega_2)\\
			&+\bigl((-1)^{|\omega_1|-1}+(-1)^{|\omega_1|}\bigr)
			\iota_\delta(\omega_1)\star_{(2,0)}d\omega_2\\
			&+\bigl((-1)^{|\omega_1|}+(-1)^{|\omega_1|+1}\bigr)
			d\omega_1\star_{(2,0)}\iota_\delta(\omega_2)\\
			=&\mathcal L_\delta(\omega_1)\star_{(2,0)}\omega_2
			+\omega_1\star_{(2,0)}\mathcal L_\delta(\omega_2).
		\end{align*}
		Both sides are derivations of degree zero, so it remains to check it for  $a$ and $da$ ($a\in A$), which is clear since
		$$\iota_\delta(da)+d\iota_\delta(a)=\delta(a)=\mathcal L_\delta(a),\quad
		\iota_\delta(dda)+d\iota_\delta(da)=d(\delta(a))=\mathcal L_\delta(da).$$

		(2) For  any $a\in A$, $h\in H$, \eqref{def of n fold deri} gives
		$$
		\iota_{\delta}(h a)
		=0,\quad\iota_\delta(h da)
		=((1_H\otimes h)\otimes_H 1_H)\delta( a)
		=((1_H\otimes h)\otimes_H 1_H)\iota_\delta(da).
		$$
		Suppose that homogeneous $\omega_1,\omega_2\in\Omega^\bullet(A)$ satisfy
		$$\iota_\delta(h\omega_1)=((1\otimes h)\otimes_H 1_H)\iota_\delta(\omega_1),\quad \iota_\delta(h\omega_2)=((1\otimes h)\otimes_H 1_H)\iota_\delta(\omega_2).$$
		Then by \eqref{def of mod on ome}, \eqref{def of map idelta} \eqref{hopf 4} and \eqref{hopf 5}, we have
		\begin{eqnarray*}
			&&\iota_\delta(h (\omega_1\omega_2))\\&=&\big(((1\otimes h_{(1)})\otimes_H 1_H)\iota_\delta(\omega_1)\big)\star_{(2,0)} h_{(2)}\omega_2+(-1)^{|\omega_1|}(h_{(1)}\omega_1)\star_{(2,0)}\big(((1\otimes h_{(2)})\otimes_H 1_H)\iota_\delta(\omega_2)\big)\\
			&=&((1\otimes h)\otimes_H 1_H)\iota_\delta(\omega_1\omega_2).
		\end{eqnarray*}
		Therefore, $
		\iota_\delta(h\omega)
		=((1_H\otimes h)\otimes_H1_H)\iota_\delta(\omega)$ for any $\omega\in \Omega^\bullet(A)$.

		For  any $a\in A$, $h\in H$, \eqref{def of h on pder} gives
		$$
		\iota_{h\delta}( a)
		=0,\quad\iota_{h\delta}( da)
		=((h\otimes 1_H)\otimes_H 1_H)\delta( a)
		=((h\otimes 1_H)\otimes_H 1_H)\iota_\delta( da).
		$$
		Similarly, we obtain
		$\iota_{h\delta}(\omega)
		=((h\otimes 1_H)\otimes_H1_H)\iota_\delta(\omega)$.

		(3) It follows from \eqref{def of d on tensor}, (1) and (2).
	\end{proof}

 Set $\mathcal E_A=\PDer(A)\oplus\Omega^1(A)$.
	Define the pairing $\jl-*-\jr:\mathcal E_A\otimes \mathcal E_A\to(H\otimes H)\otimes_H (A\otimes A)$ and the  linear map $\ldb-*-\rdb_{\rm D}:\mathcal E_A\otimes \mathcal E_A\to(H\otimes H)\otimes_H (\mathcal E_A\otimes A\oplus A\otimes \mathcal E_A) $  as follows.
	For $e_1=\delta+\omega_1$ and
	$e_2=\beta+\omega_2$, set
	\begin{equation}\label{def of pair}
		\jl  e_1*e_2 \jr
		:=\iota_\delta\omega_2+(\sigma_2\otimes_H\sigma_2)\iota_\beta\omega_1,
	\end{equation}
	\begin{equation}\label{def of dorfman bra}
		\ldb e_1*e_2\rdb_{\rm D}
		:=\ldb\delta*\beta\rdb_{\rm SN}
		+\mathcal L_\delta\omega_2-(\sigma_2\otimes_H\sigma_2)\iota_\beta(d\omega_1).
	\end{equation}
	We call $\ldb-*-\rdb_{\rm D}$ the double Dorfman $H$-pseudobracket.
	\begin{remark}
		For $H=\Bbbk$, \eqref{def of pair} and
		\eqref{def of dorfman bra} are the pairing and
		Dorfman bracket of
		\cite[Theorem 7.1, (7.1)--(7.4)]{AFH}.
	\end{remark}
Note that the pairing $\jl-*-\jr$ is symmetric, i.e., $\jl e_1* e_2\jr=(\sigma_2\otimes_H \sigma_2)\jl e_2* e_1\jr$, and  $\mathcal E_A$ is an $A$-bimodule.
	The pairing and the double Dorfman $H$-pseudobracket satisfy the following identities.
	\begin{lemma}\label{lem of pair and d bra}
		For any $a,b,u,v\in A$, $h,k\in H$, and $e_1=\delta+\omega_1,e_2=\beta+\omega_2\in\mathcal E_A$, we have
		\begin{equation}\label{o1}
			\ldb da*e_1\rdb_{\rm D}=0,\quad
			\ldb e_1*da\rdb_{\rm D}=d\delta(a),\quad
			\jl  da*db\jr =0,
		\end{equation}
		\begin{equation}\label{o2}
			\jl  he_1*ke_2\jr
			=((h\otimes k)\otimes_H1_H)
			\jl  e_1*e_2\jr ,\quad	\ldb he_1*ke_2\rdb_{\rm D}
			=((h\otimes k)\otimes_H1_H)\ldb e_1*e_2\rdb_{\rm D},
		\end{equation}
		\begin{equation}\label{o3}
			\jl  ae_1b*ue_2v\jr
			=u\star_{(2,0)}
			\bigl(a\star_{(1,1)}\jl  e_1*e_2\jr
			\star_{(1,1)}b\bigr)\star_{(2,0)}v,
		\end{equation}
		\begin{equation}\label{o4}
			\begin{aligned}
				\ldb e_1*ae_2\rdb_{\rm D}
				&=\delta(a)\star_{(2,0)}e_2
				+a\star_{(2,0)}\ldb e_1*e_2\rdb_{\rm D},\\
				\ldb e_1*e_2a\rdb_{\rm D}
				&=\ldb e_1*e_2\rdb_{\rm D}\star_{(2,0)}a
				+e_2\star_{(2,0)}\delta(a),
			\end{aligned}
		\end{equation}
		\begin{equation}\label{o5}
			\ldb e_1*e_2\rdb_{\rm D}
			+(\sigma_2\otimes_H\sigma_2)\ldb e_2*e_1\rdb_{\rm D}
			=d\jl  e_1*e_2\jr.
		\end{equation}
	\end{lemma}

	\begin{proof}
		\eqref{def of map idelta}, \eqref{def of map Ldelta} and $d^2=0$ give \eqref{o1}. Proposition \ref{prop of cartan identity} and \eqref{def of grad H2 linear} give \eqref{o2}.  \eqref{def of bimodule on pder} and \eqref{def of map idelta} give
		$$
		\iota_{a\delta b}(u\omega_2 v)
		=u\star_{(2,0)}
		\bigl(a\star_{(1,1)}\iota_\delta\omega_2
		\star_{(1,1)}b\bigr)\star_{(2,0)}v,$$
		$$(\sigma_2\otimes_H\sigma_2)\iota_{u\beta v}(a\omega_1 b)
		=u\star_{(2,0)}
		\bigl(a\star_{(1,1)}(\sigma_2\otimes_H\sigma_2)\iota_\beta\omega_1
		\star_{(1,1)}b\bigr)\star_{(2,0)}v.
		$$
		Together, these identities prove \eqref{o3}. Therefore, by \eqref{def of sn bracket}, \eqref{def of grad libniz} and \eqref{def of map Ldelta}, we obtain
		\begin{align*}
			\ldb e_1*ae_2\rdb_{\rm D}
			&=\ldb\delta*a\beta\rdb_{\rm SN}+\mathcal L_\delta(a\omega_2)
			-(\sigma_2\otimes_H\sigma_2)\iota_{a\beta}d\omega_1\\
			&=\delta(a)\star_{(2,0)}(\beta+\omega_2)
			+a\star_{(2,0)}\ldb e_1*e_2\rdb_{\rm D},\\
			\ldb e_1*e_2a\rdb_{\rm D}
			&=\ldb\delta*\beta a\rdb_{\rm SN}+\mathcal L_\delta(\omega_2 a)
			-(\sigma_2\otimes_H\sigma_2)\iota_{\beta a}d\omega_1\\
			&=\ldb e_1*e_2\rdb_{\rm D}\star_{(2,0)}a
			+(\beta+\omega_2)\star_{(2,0)}\delta(a).
		\end{align*}
		Finally, it follows from \eqref{def of dorfman bra} and \eqref{def of pair} that
		\begin{align*}
			\ldb e_1*e_2\rdb_{\rm D}
			+(\sigma_2\otimes_H\sigma_2)\ldb e_2*e_1\rdb_{\rm D}
			&=(\mathcal L_\delta-\iota_\delta d)\omega_2
			+(\sigma_2\otimes_H\sigma_2)(\mathcal L_\beta-\iota_\beta d)\omega_1\\
			&=d\bigl(\iota_\delta\omega_2
			+(\sigma_2\otimes_H\sigma_2)\iota_\beta\omega_1\bigr),
		\end{align*}
		as required.
	\end{proof}

	Let $\ldb-*-\rdb$ be a double $H$-pseudobracket on $A$, i.e., it satisfies \eqref{def of H2 linear}, \eqref{def of cyc sym} and \eqref{def of leibniz}.
	It then defines a unique $H$-linear $A$-bimodule homomorphism $\Sigma:\Omega^1(A)\to\PDer(A)$ by
	\begin{equation}\label{def of map Sigma}
		(\Sigma(da))(b)=\ldb a*b\rdb,\quad a,b \in A.
	\end{equation}
	Indeed, \eqref{def of H2 linear} and \eqref{def of leibniz} give
	$\Sigma(da)\in\PDer(A)$. Moreover, \eqref{def of leibniz} gives
	\begin{align*}
		(\Sigma(d(ab)))(c)
		&=a\star_{(1,1)}\ldb b*c\rdb
		+\ldb a*c\rdb\star_{(1,1)}b\\
		&=(a\Sigma(db)+\Sigma(da)b)(c),
	\end{align*}
	and  $\Sigma(d1_A)=0$.
	Thus $\Sigma$ is well defined. Note that $\Sigma$ is an $H$-module homomorphism due to $dh=hd$ for any $h\in H$.
	Call the graph
	$$
	G_\Sigma
	=\{\Sigma(\omega)+\omega\mid\omega\in\Omega^1(A)\}
	\subseteq\mathcal E_A$$
	of $\Sigma$ the  graph of $\ldb-*-\rdb$. For an $A$-subbimodule $G\subseteq\mathcal E_A$, set
	\begin{equation*}
		G^\perp=\{e_1\in\mathcal E_A\mid
		\jl  e_1*e_2\jr =0
		\text{ for all }e_2\in G\}.
	\end{equation*}

	\begin{theorem}\label{them of close graph}
		Let $\ldb-*-\rdb$ be a double $H$-pseudobracket on $A$, and let $\Sigma$ be the $A$-bimodule homomorphism given in \eqref{def of map Sigma}. Then  $ G_\Sigma^\perp= G_\Sigma$.
		Moreover, $\ldb-*-\rdb$ is a double Poisson $H$-pseudobracket if and only if
		$$
		\ldb G_\Sigma* G_\Sigma\rdb_{\rm D}
		\subseteq(H\otimes H)\otimes_H
		(( G_\Sigma\otimes A)\oplus(A\otimes G_\Sigma)).
		$$
		Conversely, suppose that $G\subseteq\mathcal E_A$ is an
		$A$-subbimodule satisfying
		$$HG\subseteq G,\quad G=G^\perp, \quad \ldb G* G\rdb_{\rm D}
		\subseteq(H\otimes H)\otimes_H
		(( G\otimes A)\oplus(A\otimes G))$$
		If the restriction of the natural projection $\mathcal E_A\to\Omega^1(A)$ to $G$ is bijective, then $G$ is the graph of a unique
		double Poisson $H$-pseudobracket on $A$.
	\end{theorem}

	\begin{proof}
		For any $a\in A$, set $e_a=\Sigma(da)+da\in \mathcal E_A$. Then \eqref{def of pair} and \eqref{def of cyc sym} give
		$$
		\jl  e_a*e_b\jr
		=\ldb a*b\rdb+(\sigma_2\otimes_H\sigma_2)\ldb b*a\rdb=0.
		$$
		Therefore, by \eqref{o3}, we obtain
		$ G_\Sigma\subseteq G_\Sigma^\perp$.
		If  $\delta+\omega\in G_\Sigma^\perp$, then for any $a\in A$, by \eqref{def of map idelta}, we have
		$$
		(\delta-\Sigma(\omega))(a)
		=\jl \delta+\omega*e_a\jr
		-\jl \Sigma(\omega)+\omega*e_a\jr =0,
		$$
		which implies $\delta=\Sigma(\omega)$.  Hence $ G_\Sigma^\perp= G_\Sigma$.

		For any $a,b\in A$, by \eqref{def of dorfman bra}, \eqref{def of sn bracket}, \eqref{def of map Ldelta} and \eqref{def of map Sigma}, we obtain
		\begin{eqnarray}\label{m1}
			\ldb e_a*e_b\rdb_{\rm D}
			&=&\ldb\Sigma(da)*\Sigma(db)\rdb_l
			+\ldb\Sigma(da)*\Sigma(db)\rdb_r+d\ldb a*b\rdb\notag \\
			&=&\ldb\Sigma(da)*\Sigma(db)\rdb_l
			+
			(\id\otimes_H(d\otimes\id))\ldb a*b\rdb\notag \\
			&&+\ldb\Sigma(da)*\Sigma(db)\rdb_r
			+
			(\id\otimes_H(\id\otimes d))\ldb a*b\rdb.
		\end{eqnarray}
		Note that

\begin{equation}\label{m2}
\begin{aligned}
\ldb\Sigma(da)*\Sigma(db)\rdb_l
 &\in(H\otimes H)\otimes_H(\PDer(A)\otimes A),\\
(\id\otimes_H(d\otimes\id))\ldb a*b\rdb
 &\in(H\otimes H)\otimes_H(\Omega^1(A)\otimes A),\\
\ldb\Sigma(da)*\Sigma(db)\rdb_r
 &\in(H\otimes H)\otimes_H(A\otimes\PDer(A)),\\
(\id\otimes_H(\id\otimes d))\ldb a*b\rdb
 &\in(H\otimes H)\otimes_H(A\otimes\Omega^1(A)).
\end{aligned}
\end{equation}
		For any $c\in A$, by \eqref{def of lr bracker}, \eqref{def of sim bracket}, \eqref{def of map G} and \eqref{def of map fl}, we obtain
		\begin{eqnarray}\label{m3}
			&& \mathcal G(\id\otimes_H\mathcal F_l)
			\bigl(\ldb\Sigma(da)*\Sigma(db)\rdb_l
			-(\id\otimes_H(\Sigma\otimes\id))
			(\id\otimes_H(d\otimes\id))\ldb a*b\rdb\bigr)(c)\notag\\
			&=&\ldb\Sigma(da)*\Sigma(db)\rdb_l^\sim(c)+(\sigma_3^2\otimes_H\sigma_3^2)
			\ldb c*\ldb a*b\rdb\rdb_L\notag\\
			&=&\ldb a*\ldb b*c\rdb\rdb_L+(\sigma_3\otimes_H\sigma_3)
			\ldb b*\ldb c*a\rdb\rdb_L+(\sigma_3^2\otimes_H\sigma_3^2)
			\ldb c*\ldb a*b\rdb\rdb_L\notag\\
			&=&\ldb a*b*c\rdb.
		\end{eqnarray}
		Moreover,
		\begin{eqnarray}\label{m4}
			&&\ldb\Sigma(da)*\Sigma(db)\rdb_r
			-(\id\otimes_H(\id\otimes\Sigma))
			(\id\otimes_H(\id\otimes d))\ldb a*b\rdb\notag\\
			&=&-(\sigma_2\otimes_H\sigma_2)
			\bigl(\ldb\Sigma(db)*\Sigma(da)\rdb_l
			-(\id\otimes_H(\Sigma\otimes\id))
			(\id\otimes_H(d\otimes\id))\ldb b*a\rdb\bigr).
		\end{eqnarray}
		Lemma \ref{prop of f iso} and
		Lemma \ref{lem of G} give injectivity of
		$ \mathcal G(\id\otimes_H\mathcal F_l)$.
		Therefore, it follows from \eqref{m1}--\eqref{m4} that
		$$
		\ldb e_a* e_b\rdb_{\rm D}
		\in(H\otimes H)\otimes_H
		(( G_\Sigma\otimes A)\oplus(A\otimes G_\Sigma))
		\text{ if and only if }
		\ldb a*b*c\rdb=0 \text{ for any } c\in A.$$
So, it suffices to check that $$\ldb e_a* e_b\rdb_{\rm D}
		\in(H\otimes H)\otimes_H
		(( G_\Sigma\otimes A)\oplus(A\otimes G_\Sigma)), \ \ \text{any}\ \ a, b\in A$$ implies that $$\ldb G_\Sigma* G_\Sigma\rdb_{\rm D}
		\subseteq(H\otimes H)\otimes_H
		(( G_\Sigma\otimes A)\oplus(A\otimes G_\Sigma)).$$
	Since	 the elements $e_a$ generate $G_\Sigma$ as an $A$-bimodule,
by \eqref{o4} it follows that $\ldb e_a\ast e\rdb_{\rm D}\in (H\otimes H)\otimes_H
		(( G_\Sigma\otimes A)\oplus(A\otimes G_\Sigma))$ for any $e\in G_\Sigma$.
Moreover, since $G_\Sigma$ is isotropic, \eqref{o5} implies that $\ldb-*-\rdb_{\rm D}$ is
skewsymmetric on $G_\Sigma$, and hence by  \eqref{o4}  it follows for any $e', e\in G_\Sigma$ that $\ldb e'\ast e\rdb_{\rm D}\in (H\otimes H)\otimes_H(( G_\Sigma\otimes A)\oplus(A\otimes G_\Sigma))$ as required.

		Conversely, by assumption there is a unique $A$-bimodule homomorphism $\Sigma'$: $\Omega^1(A)\rightarrow \PDer(A)$ commuting with $H$ such that the inverse of the given bijection has the form
		$\omega\mapsto\Sigma'(\omega)+\omega$. In particular, $G=G_{\Sigma'}$.  Define $\ldb a*b\rdb=(\Sigma'(da))(b)$ for any $a,b \in A$. Then, for $a,b,c\in A$ and $h,k\in H$, we have
		$$
		\ldb ha*kb\rdb
		=((h\otimes k)\otimes_H1_H)\ldb a*b\rdb,$$
		$$\ldb a*bc\rdb
		=\ldb a*b\rdb\star_{(2,0)}c
		+b\star_{(2,0)}\ldb a*c\rdb,$$
		By \eqref{def of pair}, $G=G^\perp$ gives
		$$\ldb a*b\rdb+(\sigma_2\otimes_H\sigma_2)\ldb b*a\rdb
		=\jl \Sigma'(da)+da*\Sigma'(db)+db\jr =0.$$
		Therefore, $\ldb-*-\rdb$ is a double $H$-pseudobracket.
		Since $\ldb G* G\rdb_{\rm D}
		\subseteq(H\otimes H)\otimes_H
		(( G\otimes A)\oplus(A\otimes G))$, by the former part it follows that $\ldb-*-\rdb$ is a double Poisson $H$-pseudobracket on $A$.
		Uniqueness follows from $\ldb a*b\rdb=(\Sigma'(da))(b)$.
	\end{proof}

	\subsection{The double Koszul \texorpdfstring{$H$}{H}-pseudobracket}

	Throughout this subsection,  $\ldb-*-\rdb$ is a double $H$-pseudobracket on $A$, and $\Sigma$ is the $A$-bimodule homomorphism commuting with $H$ given in \eqref{def of map Sigma}. We begin with the following proposition.

	\begin{proposition}\label{prop of koszul}
	Keep notations as above. Then there is a unique graded double  $H$-pseudobracket
		$\ldb-*-\rdb_\Omega$ on $\Omega^\bullet(A)$ satisfying
		\begin{equation}\label{def of koszul bra}
			\ldb a*b\rdb_\Omega=0,\quad
			\ldb da*b\rdb_\Omega=\ldb a*db\rdb_\Omega=\ldb a*b\rdb,\quad
			\ldb da*db\rdb_\Omega=d\ldb a*b\rdb,
		\end{equation}
		where $a,b\in A$.  	Moreover, for homogeneous $\omega_1,\omega_2\in \Omega^\bullet(A)$,
		\begin{equation}\label{def of d koszul}
			d\ldb\omega_1*\omega_2\rdb_\Omega
			=\ldb d\omega_1*\omega_2\rdb_\Omega
			+(-1)^{|\omega_1|-1}\ldb\omega_1*d\omega_2\rdb_\Omega.
		\end{equation}
		Assume further that $\ldb-*-\rdb$ is a double Poisson $H$-pseudobracket. Then $\ldb-*-\rdb_\Omega$ is a double Gerstenhaber $H$-pseudobracket.
	\end{proposition}

	\begin{proof}Extend     $\ldb-*-\rdb_\Omega$ via
  \eqref{def of grad libniz} and
        \eqref{def of grad cyc symm} to $\Omega^\bullet(A)$. We check it  is well-defined  as follows. Fix any  $a,b,c\in A$.
        By \eqref{def of cyc sym} we obtain
        $$
        \ldb da*b\rdb_\Omega
        =\ldb a*b\rdb=-(\sigma_2\otimes_H\sigma_2)\ldb b*a\rdb=-(\sigma_2\otimes_H\sigma_2)\ldb b*da\rdb_\Omega,
        $$
        $$
        \ldb da*db\rdb_\Omega
        =d\ldb a*b\rdb
        =-(\sigma_2\otimes_H\sigma_2)d\ldb b*a\rdb
        =-(\sigma_2\otimes_H\sigma_2)\ldb db*da\rdb_\Omega.
        $$
        Thus $\ldb-*-\rdb_\Omega$ satisfies \eqref{def of grad cyc symm} on generators.
        Therefore, it suffices to check
            $$
            \ldb c*d(ab)\rdb_\Omega
            =\ldb c*(da)b+a db\rdb_\Omega,
        $$
        $$    \ldb dc*d(ab)\rdb_\Omega
            =\ldb dc*(da)b+a db\rdb_\Omega,
    $$
    and     $$
    \ldb c*d1_A\rdb_\Omega
=0,
    \quad
    \ldb dc*d1_A\rdb_\Omega
=0.
    $$
   Indeed,  by
        \eqref{def of koszul bra}, \eqref{def of leibniz} and
        \eqref{derivation of d}, we have
        \begin{eqnarray*}
            \ldb c*d(ab)\rdb_\Omega
            &=&\ldb c*ab\rdb
            =a\star_{(2,0)}\ldb c*b\rdb
            +\ldb c*a\rdb\star_{(2,0)}b\\
            &=&a\star_{(2,0)}\ldb c*db\rdb_\Omega
            +\ldb c*da\rdb_\Omega\star_{(2,0)}b\\
            &=&\ldb c*(da)b+a db\rdb_\Omega,
        \end{eqnarray*}
        \begin{eqnarray*}
            \ldb dc*d(ab)\rdb_\Omega
            &=&d\ldb c*ab\rdb=d\bigl(
            a\star_{(2,0)}\ldb c*b\rdb
            +\ldb c*a\rdb\star_{(2,0)}b
            \bigr)\\
            &=&da\star_{(2,0)}\ldb c*b\rdb
            +a\star_{(2,0)}d\ldb c*b\rdb
            +d\ldb c*a\rdb\star_{(2,0)}b
            +\ldb c*a\rdb\star_{(2,0)}db\\
            &=&da\star_{(2,0)}\ldb dc*b\rdb_\Omega
            +a\star_{(2,0)}\ldb dc*db\rdb_\Omega\\&&
            +\ldb dc*da\rdb_\Omega\star_{(2,0)}b
            +\ldb dc*a\rdb_\Omega\star_{(2,0)}db\\
            &=&\ldb dc*(da)b+a db\rdb_\Omega
        \end{eqnarray*}
        and
        $$
        \ldb c*d1_A\rdb_\Omega
        =\ldb c*1_A\rdb=0,
        \quad
        \ldb dc*d1_A\rdb_\Omega
        =d\ldb c*1_A\rdb=0.
        $$
        Hence $\ldb-*-\rdb_\Omega$ is well defined.

As in Subsection \ref{subsection of sn bra}, it remains  to show $\ldb-*-\rdb_\Omega$ satisfies \eqref{def of grad H2 linear} and \eqref{def of grad jacobi} for generators.
For $h,k\in H$, since $dh=hd$, \eqref{def of H2 linear}
		gives
		$$\ldb d(ha)*kb\rdb_\Omega
		=\ldb ha*kb\rdb=((h\otimes k)\otimes_H1_H)\ldb da*b\rdb_\Omega,$$
		\begin{eqnarray*}
			\ldb d(ha)*d(kb)\rdb_\Omega
			&=&d\ldb ha*kb\rdb=((h\otimes k)\otimes_H1_H)d\ldb a*b\rdb\\
			&=&((h\otimes k)\otimes_H1_H)\ldb da*db\rdb_\Omega.
		\end{eqnarray*}
		Hence  $\ldb-*-\rdb_\Omega$ satisfies \eqref{def of grad H2 linear} for generators.
		By \eqref{def of koszul bra}, it is clear that
		$
		\ldb a*b*c\rdb_\Omega=0$ and $
		\ldb da*b*c\rdb_\Omega=0$.
		\eqref{def of koszul bra} and
		\eqref{def of L bracket} give
		$$
		\ldb da*\ldb db*c\rdb_\Omega\rdb_{\Omega,L}
		=\ldb a*\ldb b*c\rdb\rdb_L,$$
		$$(\sigma_3\otimes_H\sigma_3)
		\ldb db*\ldb c*da\rdb_\Omega\rdb_{\Omega,L}
		=(\sigma_3\otimes_H\sigma_3)
		\ldb b*\ldb c*a\rdb\rdb_L,$$
		$$(\sigma_3^2\otimes_H\sigma_3^2)
		\ldb c*\ldb da*db\rdb_\Omega\rdb_{\Omega,L}
		=(\sigma_3^2\otimes_H\sigma_3^2)
		\ldb c*\ldb a*b\rdb\rdb_L.$$
		Therefore, it follows that
		$$
		\ldb da*db*c\rdb_\Omega
		=\ldb a*b*c\rdb=0.
		$$
		By \eqref{def of koszul bra},
		\eqref{def of d on tensor} and \eqref{def of L bracket}, we obtain
		$$
		\ldb da*\ldb db*dc\rdb_\Omega\rdb_{\Omega,L}
		=\ldb da*d\ldb b*c\rdb\rdb_{\Omega,L}
		=d\ldb a*\ldb b*c\rdb\rdb_L.
		$$
		Hence, we have
		$$
		\ldb da*db*dc\rdb_\Omega
		=d\ldb a*b*c\rdb=0.
		$$
		Thus $\ldb-*-\rdb_\Omega$ satisfies
		\eqref{def of grad jacobi} for generators, and hence $\ldb-*-\rdb_\Omega$ is a double
		Gerstenhaber $H$-pseudobracket on $\Omega^\bullet(A)$.
		Uniqueness follows from \eqref{def of koszul bra},
		\eqref{def of grad libniz} and \eqref{def of grad cyc symm}.

		Finally, we prove \eqref{def of d koszul}. By \eqref{def of koszul bra}, for $a,b\in A$, we have
		$$
		d\ldb a*b\rdb_\Omega=0=\ldb da*b\rdb_\Omega-\ldb a*db\rdb_\Omega,
		$$
		$$
		d\ldb da*b\rdb_\Omega=d\ldb a*b\rdb=\ldb d(da)*b\rdb_\Omega
		+\ldb da*db\rdb_\Omega,
		$$
		$$
		d\ldb a*db\rdb_\Omega=d\ldb a*b\rdb=\ldb da*db\rdb_\Omega
		-\ldb a*d(db)\rdb_\Omega,
		$$
		$$
		d\ldb da*db\rdb_\Omega=0=\ldb d(da)*db\rdb_\Omega
		+\ldb da*d(db)\rdb_\Omega.$$
		Suppose that the identity holds for the pairs $(\omega_1,\omega_2)$ and $(\omega_1,\omega_3)$ of homogeneous elements:
		$$
		d\ldb\omega_1*\omega_2\rdb_\Omega
		=\ldb d\omega_1*\omega_2\rdb_\Omega
		+(-1)^{|\omega_1|-1}\ldb\omega_1*d\omega_2\rdb_\Omega,
		$$
		$$
		d\ldb\omega_1*\omega_3\rdb_\Omega
		=\ldb d\omega_1*\omega_3\rdb_\Omega
		+(-1)^{|\omega_1|-1}\ldb\omega_1*d\omega_3\rdb_\Omega,
		$$
		Then by
		\eqref{def of grad libniz} and
		\eqref{derivation of d prime}, we have
		\begin{eqnarray*}
			d\ldb\omega_1*\omega_2\omega_3\rdb_\Omega
			&=&
			d\bigl(
			\ldb\omega_1*\omega_2\rdb_\Omega\star_{(2,0)}\omega_3
			+(-1)^{(|\omega_1|-1)|\omega_2|}
			\omega_2\star_{(2,0)}
			\ldb\omega_1*\omega_3\rdb_\Omega
			\bigr)\\
			&=&
			\bigl(
			\ldb d\omega_1*\omega_2\rdb_\Omega
			+(-1)^{|\omega_1|-1}
			\ldb\omega_1*d\omega_2\rdb_\Omega
			\bigr)\star_{(2,0)}\omega_3\\
			&&+
			(-1)^{|\omega_1|+|\omega_2|-1}
			\ldb\omega_1*\omega_2\rdb_\Omega
			\star_{(2,0)}d\omega_3\\
			&&+
			(-1)^{(|\omega_1|-1)|\omega_2|}
			d\omega_2\star_{(2,0)}
			\ldb\omega_1*\omega_3\rdb_\Omega\\
			&&+
			(-1)^{(|\omega_1|-1)|\omega_2|+|\omega_2|}
			\omega_2\star_{(2,0)}
			\bigl(
			\ldb d\omega_1*\omega_3\rdb_\Omega
			+(-1)^{|\omega_1|-1}
			\ldb\omega_1*d\omega_3\rdb_\Omega
			\bigr)\\
			&=&
			\ldb d\omega_1*\omega_2\omega_3\rdb_\Omega+
			(-1)^{|\omega_1|-1}
			\bigl(
			\ldb\omega_1*d\omega_2\rdb_\Omega
			\star_{(2,0)}\omega_3\\
			&&
			+(-1)^{(|\omega_1|-1)(|\omega_2|+1)}
			d\omega_2\star_{(2,0)}
			\ldb\omega_1*\omega_3\rdb_\Omega
			\bigr)\\
			&&+
			(-1)^{|\omega_1|+|\omega_2|-1}
			\bigl(
			\ldb\omega_1*\omega_2\rdb_\Omega
			\star_{(2,0)}d\omega_3\\
			&&
			+(-1)^{(|\omega_1|-1)|\omega_2|}
			\omega_2\star_{(2,0)}
			\ldb\omega_1*d\omega_3\rdb_\Omega
			\bigr)\\
			&=&
			\ldb d\omega_1*\omega_2\omega_3\rdb_\Omega
			+(-1)^{|\omega_1|-1}
			\ldb\omega_1*d(\omega_2\omega_3)\rdb_\Omega.
		\end{eqnarray*}
		Therefore, by \eqref{def of grad cyc symm}, \eqref{def of d koszul} holds
		for all homogeneous $\omega_1,\omega_2\in\Omega^\bullet(A)$.
	\end{proof}
\begin{remark}
	For $H=\Bbbk$, Proposition \ref{prop of koszul}  is
	\cite[Propositions A.2.1]{VdB}.
	\end{remark}
We call $\ldb-*-\rdb_\Omega$ the double Koszul $H$-pseudobracket. On one-forms, the double Koszul $H$-pseudobracket admits the following expression.

	\begin{proposition}\label{prop of of koszul on 1 form}
			Keep notations as above.  For $\omega_1,\omega_2\in\Omega^1(A)$, we have
		\begin{equation}\label{def of koszul on 1 foem}
			\ldb\omega_1*\omega_2\rdb_\Omega
			=\mathcal L_{\Sigma(\omega_1)}\omega_2
			-(\sigma_2\otimes_H\sigma_2)\iota_{\Sigma(\omega_2)}d\omega_1.
		\end{equation}
	\end{proposition}

	\begin{proof}
		For $a,b\in A$, by \eqref{def of koszul bra},
		\eqref{def of map idelta}, \eqref{def of map Ldelta} and
		\eqref{def of map Sigma}, we have
		$$
		\ldb da*b\rdb_\Omega
		=\ldb a*b\rdb
		=\mathcal L_{\Sigma(da)}b,\quad
		\ldb da*db\rdb_\Omega
		=d\ldb a*b\rdb
		=\mathcal L_{\Sigma(da)}db,$$
		$$\ldb a*b\rdb_\Omega
		=0=\iota_{\Sigma(da)}b,\quad
		\ldb a*db\rdb_\Omega
		=\ldb a*b\rdb
		=\iota_{\Sigma(da)}db.
		$$
		Hence, by \eqref{def of grad libniz}, for
		$\omega\in\Omega^1(A)$, we have
		\begin{equation}\label{koszul one form 1}
			\ldb da*\omega\rdb_\Omega
			=\mathcal L_{\Sigma(da)}\omega,\quad
			\ldb a*\omega\rdb_\Omega
			=\iota_{\Sigma(da)}\omega.
		\end{equation}
		For $\omega_1\in\Omega^1(A)$, $a\in A$, it follows from Theorem \ref{them of close graph}
		that
		$$(\Sigma(\omega_1))(a)+(\sigma_2\otimes_H\sigma_2)\iota_{\Sigma(da)}\omega_1=\jl\Sigma(\omega_1)+\omega_1*\Sigma(da)+da\jr=0.$$
		Therefore, \eqref{def of grad cyc symm} and
		\eqref{koszul one form 1} give
		\begin{equation}\label{koszul one form 2}
			\ldb\omega_1*a\rdb_\Omega
			=-(\sigma_2\otimes_H\sigma_2)
			\ldb a*\omega_1\rdb_\Omega
			=-(\sigma_2\otimes_H\sigma_2)
			\iota_{\Sigma(da)}\omega_1
			=(\Sigma(\omega_1))(a).
		\end{equation}
		Using Proposition \ref{prop of cartan identity},
		\eqref{koszul one form 1} and
		\eqref{koszul one form 2}, we obtain
		\begin{eqnarray*}
			\ldb\omega_1*db\rdb_\Omega
			&=&-(\sigma_2\otimes_H\sigma_2)
			\ldb db*\omega_1\rdb_\Omega=-(\sigma_2\otimes_H\sigma_2)
			\mathcal L_{\Sigma(db)}\omega_1\\
			&=&-(\sigma_2\otimes_H\sigma_2)
			d \iota_{\Sigma(db)}\omega_1
			-(\sigma_2\otimes_H\sigma_2)
			\iota_{\Sigma(db)}d\omega_1\\
			&=&d(\Sigma(\omega_1))(b)
			-(\sigma_2\otimes_H\sigma_2)
			\iota_{\Sigma(db)}d\omega_1\\
			&=&\mathcal L_{\Sigma(\omega_1)}db
			-(\sigma_2\otimes_H\sigma_2)
			\iota_{\Sigma(db)}d\omega_1.
		\end{eqnarray*}
For $a,b\in A$, since $\Sigma$ is an $A$-bimodule
		homomorphism, \eqref{def of map Ldelta},
		\eqref{def of map idelta} and \eqref{o3} give
		\begin{eqnarray*}
			&&\mathcal L_{\Sigma(\omega_1)}(a db)
			-(\sigma_2\otimes_H\sigma_2)
			\iota_{\Sigma(a db)}d\omega_1\\
			&=&
			(\Sigma(\omega_1))(a)\star_{(2,0)}db
			+a\star_{(2,0)}\mathcal L_{\Sigma(\omega_1)}db
			-a\star_{(2,0)}
			(\sigma_2\otimes_H\sigma_2)
			\iota_{\Sigma(db)}d\omega_1\\
			&=&
			\ldb\omega_1*a\rdb_\Omega\star_{(2,0)}db
			+a\star_{(2,0)}
			\ldb\omega_1*db\rdb_\Omega=
			\ldb\omega_1*a db\rdb_\Omega.
		\end{eqnarray*}
		Note that every element of $\Omega^1(A)$ is a finite sum of elements of the form
		$a db$. Hence
		$$
		\ldb\omega_1*\omega_2\rdb_\Omega
		=\mathcal L_{\Sigma(\omega_1)}\omega_2
		-(\sigma_2\otimes_H\sigma_2)
		\iota_{\Sigma(\omega_2)}d\omega_1
		$$ as required.
	\end{proof}

	Extend $\Sigma$ multiplicatively, with $\Sigma|_A=\id$, from $\Omega^1(A)$ to $\Omega^\bullet(A)$, explicitly
	$$
	\Sigma:\Omega^\bullet(A)\to\mathcal T_A,\quad
	a_0 da_1\cdots da_n\mapsto
	a_0\Sigma(da_1)\cdots\Sigma(da_n),
	$$
which is well-defined, since, for any $a,b,c\in A$, \eqref{def of leibniz} and \eqref{def of h on pder} give
		\begin{eqnarray*}
			\Sigma(d(ab))(c)&=&\ldb (ab)*c\rdb=a\star_{(1,1)}\ldb b*c\rdb+\ldb a*c\rdb\star_{(1,1)} b\\
			&=& (a\Sigma(db))(c)+(\Sigma(da)b)(c).
		\end{eqnarray*}
	
	\begin{proposition}\label{prop of Sigma homo}
		Keep notations as above.  Then $\Sigma$ is a graded algebra homomorphism commuting with $H$.
		Moreover, if $\ldb-*-\rdb$ is a double Poisson $H$-pseudobracket, then
		 $\Sigma$ is a homomorphism of double Gerstenhaber
		$H$-pseudoalgebras, i.e., 	
		\begin{equation}\label{m0}
			\ldb\Sigma(\omega_1)*\Sigma(\omega_2)\rdb_{\rm SN}
			=(\id\otimes_H(\Sigma\otimes\Sigma))
			\ldb\omega_1*\omega_2\rdb_\Omega, \text{ for homogeneous } \omega_1,\omega_2\in \Omega^\bullet(A).
		\end{equation}
	\end{proposition}

	\begin{proof}

		Since $\Sigma|_A=\id$, and $\Sigma:\Omega^1(A)\to\PDer(A)$
		is an $H$-linear $A$-bimodule homomorphism, by \eqref{def of mod on ome} and \eqref{def of mod on tenso pder}, we obtain
		$$
		\Sigma(h\omega)=h\Sigma(\omega),
		\quad h\in H,\quad\omega\in\Omega^\bullet(A).
		$$

		Suppose $\ldb-*-\rdb$ is a double Poisson $H$-pseudobracket.
		By \eqref{def of grad libniz}, we only need to check \eqref{m0} on generators. By \eqref{def of sn bracket}, \eqref{def of map Sigma} and
		\eqref{def of koszul bra}, for $a,b\in A$,
		$$
		\ldb\Sigma(a)*\Sigma(b)\rdb_{\rm SN}
		=0
		=(\id\otimes_H(\Sigma\otimes\Sigma))
		\ldb a*b\rdb_\Omega,
		$$
		$$
		\ldb\Sigma(da)*\Sigma(b)\rdb_{\rm SN}
		=(\Sigma(da))(b)
		=\ldb a*b\rdb
		=(\id\otimes_H(\Sigma\otimes\Sigma))
		\ldb da*b\rdb_\Omega.
		$$
		Since $\ldb-*-\rdb$ is a double Poisson $H$-pseudobracket,
		$\ldb a*b*c\rdb=0$. Hence \eqref{m3} gives, for every
		$c\in A$,
		$$
		\mathcal G(\id\otimes_H\mathcal F_l)
		\bigl(
		\ldb\Sigma(da)*\Sigma(db)\rdb_l
		-(\id\otimes_H(\Sigma\otimes\id))
		(\id\otimes_H(d\otimes\id))
		\ldb a*b\rdb
		\bigr)(c)=0.
		$$
		By Lemma \ref{prop of f iso} and
		Lemma \ref{lem of G}, we obtain
		\begin{equation}\label{koszul Sigma left}
			\ldb\Sigma(da)*\Sigma(db)\rdb_l
			=
			(\id\otimes_H(\Sigma\otimes\id))
			(\id\otimes_H(d\otimes\id))
			\ldb a*b\rdb.
		\end{equation}
		By \eqref{m4}, \eqref{def of cyc sym} and
		\eqref{koszul Sigma left}, we have
		\begin{equation}\label{koszul Sigma right}
			\ldb\Sigma(da)*\Sigma(db)\rdb_r
			=
			(\id\otimes_H(\id\otimes\Sigma))
			(\id\otimes_H(\id\otimes d))
			\ldb a*b\rdb.
		\end{equation}
		Adding \eqref{koszul Sigma left} and
		\eqref{koszul Sigma right}, we obtain
		\begin{eqnarray*}
			&&\ldb\Sigma(da)*\Sigma(db)\rdb_{\rm SN}\\
			&=&
			(\id\otimes_H(\Sigma\otimes\id))
			(\id\otimes_H(d\otimes\id))
			\ldb a*b\rdb+
			(\id\otimes_H(\id\otimes\Sigma))
			(\id\otimes_H(\id\otimes d))
			\ldb a*b\rdb\\
			&=&
			(\id\otimes_H(\Sigma\otimes\Sigma))
			d\ldb a*b\rdb
			=(\id\otimes_H(\Sigma\otimes\Sigma))
			\ldb da*db\rdb_\Omega.
		\end{eqnarray*}
		Therefore, \eqref{m0} holds.
	\end{proof}
	\begin{remark}\label{rem of koszul specializations}
		For $H=\Bbbk$, Proposition
		\ref{prop of Sigma homo} is
		\cite[Propositions A.2.2]{VdB}.
	\end{remark}

In fact, the double Jacobi identity is equivalent to the
compatibility of $\Sigma$ with the double $H$-pseudobrackets $\ldb-*-\rdb_{\rm SN}$ and $\ldb-*-\rdb_{\Omega}$ on one-forms.
	\begin{proposition}\label{prop of sigma if only}
	Keep notations as above. 	Then,  $\ldb-*-\rdb$   is a double Poisson $H$-pseudobracket
		if and only if
		\begin{equation}\label{n1}
			\ldb\Sigma(\omega_1)*\Sigma(\omega_2)\rdb_{\rm SN}
			=(\id\otimes_H(\Sigma\otimes\Sigma))
			\ldb\omega_1*\omega_2\rdb_{\Omega},\quad \omega_1,\omega_2\in\Omega^1(A),
		\end{equation}
		where $\Sigma|_A=\id$.
	\end{proposition}

	\begin{proof}
		Suppose first that $\ldb-*-\rdb$ is a double Poisson
		$H$-pseudobracket. By Proposition \ref{prop of of koszul on 1 form},
		and Proposition \ref{prop of Sigma homo}, we obtain \eqref{n1}.

		Conversely, suppose \eqref{n1} holds.
		By \eqref{def of dorfman bra} and the definition of
		$\ldb-*-\rdb_{\Omega}$, we obtain
		\begin{eqnarray*}
			&&\ldb
			\Sigma(\omega_1)+\omega_1*
			\Sigma(\omega_2)+\omega_2
			\rdb_{\rm D}\\
			&=&
			\ldb\Sigma(\omega_1)*\Sigma(\omega_2)\rdb_{\rm SN}
			+\mathcal L_{\Sigma(\omega_1)}\omega_2
			-(\sigma_2\otimes_H\sigma_2)
			\iota_{\Sigma(\omega_2)}d\omega_1\\
			&=&
			(\id\otimes_H(\Sigma\otimes\Sigma))
			\ldb\omega_1*\omega_2\rdb_{\Omega}
			+\ldb\omega_1*\omega_2\rdb_{\Omega}\\
			&&\in
			(H\otimes H)\otimes_H
			\bigl(
			(G_\Sigma\otimes A)\oplus(A\otimes G_\Sigma)
			\bigr).
		\end{eqnarray*}
		Hence, we have
		$$
		\ldb G_\Sigma*G_\Sigma\rdb_{\rm D}
		\subseteq
		(H\otimes H)\otimes_H
		\bigl(
		(G_\Sigma\otimes A)\oplus(A\otimes G_\Sigma)
		\bigr).
		$$
		Therefore, by Theorem \ref{them of close graph},
		$\ldb-*-\rdb$ is a double Poisson $H$-pseudobracket.
	\end{proof}

\section{Hamiltonian systems}
\label{secDPHPHamiltoniansys}

In this section we apply the Lie algebra of local functionals and its action on
the original double Poisson $H$-pseudoalgebra to Hamiltonian equations,
and give sufficient conditions for
hierarchies arising from operators in a smash product to be integrable. Some examples are given.

\subsection{Local functionals}
Let $A$ be a double Poisson $H$-pseudoalgebra. Recall that
$\int A=A/([A,A]+H_+A)$ is a Lie algebra  and
$$
\textstyle
\int ab=\int ba,\quad
\int ha=\epsilon(h)\int a,\quad
\int(ha)b=\int a(S(h)b),
\quad a,b\in A,\quad h\in H.
$$
(See Proposition \ref{prop of lie alg and modu}.) We extend the terminology of \cite{DSKV2015,BDSK,CW,FV2023} from
$\Bbbk[\partial]$ and $\Bbbk[\mathcal S,\mathcal S^{-1}]$ to $H$. An element $\int a\in\int A$ is a
local functional, and $a$ is its density. The Hamiltonian equation
associated with $\int a$ is
\begin{equation*}
    \frac{db}{dt}=X_a(b),\quad
    X_a=(\textstyle\int a).-,\quad b\in A,
\end{equation*}
where $X_a$ is its Hamiltonian vector field. By
Proposition \ref{prop of lie alg and modu}, we have
\begin{equation}\label{prop of Hamiltonian equations}
    \begin{aligned}
    X_a(hb)&=hX_a(b),&
    X_a(bc)&=X_a(b)c+bX_a(c),&
    [X_a,X_b]&=X_{X_a(b)},
    \end{aligned}
\end{equation}
where $a,b,c\in A$ and $h\in H$. In particular, each $X_a$ is a
derivation commuting with the $H$-action.

A local functional $\int b$ is an integral of motion if $\textstyle\int X_a(b)=\{\textstyle\int a,\textstyle\int b\}$
vanishes. Local functionals $\int a_n$, $n\ge1$, are in
involution if their pairwise brackets vanish. They then give
commuting Hamiltonian equations
$$
\frac{db}{dt_n}=X_{a_n}(b),\quad b\in A,\quad n\ge1,
$$
which is  called a Hamiltonian hierarchy. It is integrable if the
Hamiltonian vector fields span an infinite-dimensional vector
space over $\Bbbk$. This condition also implies that local functionals $\int a_n$, $n\ge1$ span an infinite-dimensional abelian subalgebra of
$\int A$.

\begin{example}\label{exa of int}
    Let $H=U(\mathfrak g)$. By Example \ref{example 1},
    $
    A=T_{\Bbbk}\bigl(H\otimes(\Bbbk v\oplus\Bbbk u)\bigr)
    $
    is a double Poisson $H$-pseudoalgebra with
    \begin{equation}\label{hu1}
    \ldb v*u\rdb
    	=(1_H\otimes1_H)\otimes_H(1_A\otimes1_A),
    	\quad \ldb v*v\rdb=\ldb u*u\rdb=0.
    \end{equation}

    Choose nonzero $x,y\in\mathfrak g$, and set
    $$
    z=[x,y],\quad w=xv+yu,\quad
    a_n=\frac{w^{n+1}}{n+1},\quad n\ge1.
    $$
    By \eqref{def of H2 linear}, we have
    $$
    \ldb w*v\rdb
    =-(y\otimes1_H)\otimes_H(1_A\otimes1_A),
    \quad
    \ldb w*u\rdb
    =(x\otimes1_H)\otimes_H(1_A\otimes1_A).
    $$
    Since $x$ and $y$ are primitive, \eqref{def of leibniz left}
    and \eqref{def of modu stru} give
    \begin{align*}
    X_{a_n}(v)
    &=\frac1{n+1}\sum_{i=0}^n
    \bigl(y(w^{n-i})w^i+w^{n-i}y(w^i)\bigr)
    =y(w^n),\\
    X_{a_n}(u)
    &=-\frac1{n+1}\sum_{i=0}^n
    \bigl(x(w^{n-i})w^i+w^{n-i}x(w^i)\bigr)
    =-x(w^n).
    \end{align*}
    Consequently, we obtain
    $$
    X_{a_n}(w)=xX_{a_n}(v)+yX_{a_n}(u)=z(w^n).
    $$
    For $m,n\ge1$, we have
    \begin{align*}
    \{\textstyle\int a_m,\textstyle\int a_n\}
    &=\textstyle\int X_{a_m}(a_n)
    =\frac1{n+1}\sum_{i=0}^n
       \textstyle\int w^i z(w^m)w^{n-i}\\
    &=\textstyle\int w^n z(w^m)
    =m\textstyle\int w^{m+n-1}z(w)\\
    &=\frac{m}{m+n}\textstyle\int z(w^{m+n})=0.
    \end{align*}

    Consider the tensor grading of $A$. Then
    $
    X_{a_n}(v)=\sum_{i=0}^{n-1}w^i(yw)w^{n-1-i}\ne0
    $
    is homogeneous of tensor degree $n$. Thus 
    the vector fields $X_{a_n}$, $n\ge1$ are linearly independent.
    A linear relation among
    the local functionals $\int a_n$ induces the same linear relation among
    their Hamiltonian vector fields. Thus the local functionals are also linearly independent. Therefore,
    $$
    \frac{dv}{dt_n}=y(w^n),\quad
    \frac{du}{dt_n}=-x(w^n),\quad n\ge1,
    $$
    form an integrable Hamiltonian hierarchy on $A$.
\end{example}

\begin{remark}
	When $H=\Bbbk$ or $H=\Bbbk[\partial]$, De Sole, Kac and
	Valeri constructed integrable Hamiltonian hierarchies in
	\cite[Section 2.6]{DSKV2015} and
	\cite[Example 3.23]{DSKV2015}, respectively, using the
	local functionals
$
	\int \frac{1}{n}(u+v)^n.
	$
	However, the double Poisson bracket and the double Poisson
	vertex algebra bracket
	are different from the $H$-pseudobracket given in
	\eqref{hu1}.
	
	For $H=\Bbbk[\mathcal S,\mathcal S^{-1}]$, Fairon and Valeri
	constructed an integrable Hamiltonian differential-difference
	hierarchy in \cite[Section 6.4.2]{FV2023}, using the local
	functionals
	$
	\int \frac{1}{n}u^n.
	$
	Moreover, the double multiplicative Poisson vertex algebra
	pseudobracket is
	the $H$-pseudobracket given in \eqref{hu1}.
	Therefore, Example \ref{exa of int} can be viewed as an
	analogue of the construction in
	\cite[Section 6.4.2]{FV2023}.
\end{remark}

\subsection{Hamiltonian hierarchies from operators}

Let $R$ be an $H$-differential algebra. The smash product
$R\#H=R\otimes H$ has multiplication \cite{Swe}
\begin{equation}\label{def of mul of samash}
    (b\#h)(c\#k)
    = b(h_{(1)}c)\#h_{(2)}k,
    \quad b,c\in R,\quad h,k\in H.
\end{equation}
Write $bh=b\#h$. For $\mathcal M=\sum_i b_i h_i\in R\#H$, define
\begin{equation}\label{def of map m and dagger}
    \mathcal M(a)=\sum_i b_i(h_i a),\quad
    \mathcal M^\dagger(a)=\sum_i S(h_i)(ab_i),
    \quad a\in R.
\end{equation}
These formulas extend the operator and formal-adjoint operations
used in \cite{DSKV2015,BDSK} from
$\Bbbk[\partial]$ to $H$.

\begin{proposition}
    For $\mathcal M,\mathcal N\in R\#H$ and $a,b\in R$, we have
    \begin{equation}\label{per of m and dagger}
    (\mathcal M\mathcal N)(a)=\mathcal M(\mathcal N(a)),\quad
    (\mathcal M\mathcal N)^\dagger(a)
        =\mathcal N^\dagger(\mathcal M^\dagger(a)),\quad
    \textstyle\int a\mathcal M(b)
        =\textstyle\int\mathcal M^\dagger(a)b.
    \end{equation}
\end{proposition}
\begin{proof}
   Without loss of generality, assume that	$\mathcal M=bh$ and $\mathcal N=ck$. Then by \eqref{def of mul of samash} and \eqref{def of map m and dagger}, we obtain
    $$
    (\mathcal M\mathcal N)(a)
    =\sum b(h_{(1)}c)(h_{(2)}ka)
      =b\,h(c(ka))=\mathcal M(\mathcal N(a)),$$
    $$(\mathcal M\mathcal N)^\dagger(a)
    =\sum S(k)S(h_{(2)})\bigl(ab(h_{(1)}c)\bigr)
    =S(k)\bigl(S(h)(ab)c\bigr)
      =\mathcal N^\dagger(\mathcal M^\dagger(a)),$$
    $$
    \textstyle\int a\mathcal M(d)
    =\textstyle\int ab(hd)
    =\textstyle\int S(h)(ab)d
    =\textstyle\int\mathcal M^\dagger(a)d,
    $$
    as required.
\end{proof}

\begin{remark}
   If $R\subseteq R'$ is an inclusion of $H$-differential algebras, then $\mathcal M$ and $\mathcal M^\dagger$ can both be defined on $R'$, and the identities in \eqref{per of m and dagger} still hold, with the last identity taken in $R'/([R',R']+H_+R')$.
\end{remark}

 Recall
that the free product (see e.g., \cite{Ber}) of two  algebras $A_1,A_2$ is
$$
A_1*A_2=T_{\Bbbk}(A_1\oplus A_2)/J,
$$
where $J$ is generated by
$$
a\otimes b-ab\quad(a,b\in A_i,\ i=1,2),\quad
1_{A_1}-1,\quad 1_{A_2}-1.
$$
If they are
$H$-differential algebras, the coproduct defines the unique
$H$-action extending their actions. We now generalize the double $H$-pseudobracket defined in \eqref{def of bracket in double quiver} as follows.

\begin{theorem}\label{theo of operator brackets}
    Let $R$ be an $H$-differential algebra, and set
    $
    B=R*T_{\Bbbk}\bigl(H\otimes(\Bbbk v\oplus\Bbbk u)\bigr).
    $
    For $\mathcal M=\sum_i b_i h_i\in R\#H$, the following statements hold.
    \begin{enumerate}
    \item There is a unique double Poisson $H$-pseudobracket on
    $B$ satisfying
    \begin{equation}\label{def of brask on b}
    \begin{aligned}
    \ldb v*u\rdb_{\mathcal M}
        &=\sum_i(1_H\otimes S(h_i))\otimes_H(1_B\otimes b_i),\\
    \ldb v*v\rdb_{\mathcal M}&=\ldb u*u\rdb_{\mathcal M}=0,
    \quad \ldb R*B\rdb_{\mathcal M}=0.
    \end{aligned}
    \end{equation}
    \item For $\mathcal N,\mathcal K\in R\#H$, we have
    \begin{equation}\label{mod of m bracket on b}
    X_{-u\mathcal N(v)}^{\mathcal M}(v)
        =\mathcal M\mathcal N(v),\quad
    X_{-u\mathcal N(v)}^{\mathcal M}(u)
        =-(\mathcal N\mathcal M)^\dagger(u),\quad
    X_{-u\mathcal N(v)}^{\mathcal M}(R)=0,
    \end{equation}
    and
    \begin{equation}\label{lie brack of m bracket on b}
    \{\textstyle\int u\mathcal N(v),\textstyle\int u\mathcal K(v)\}_{\mathcal M}
    =\textstyle\int u(\mathcal N\mathcal M\mathcal K
                         -\mathcal K\mathcal M\mathcal N)(v).
    \end{equation}
    Here $X_a^{\mathcal M}$ is the Hamiltonian vector field of
    $\int a\in\int B$ for the bracket $\ldb-*-\rdb_{\mathcal M}$.
    \end{enumerate}
\end{theorem}
\begin{proof}
    (1) Extend $\ldb-*-\rdb_\mathcal M$ to $B$ by
    \eqref{def of H2 linear}, \eqref{def of cyc sym} and
    \eqref{def of leibniz}. Since $R\cup\{v,u\}$ generates $B$ as an $H$-differential
    algebra, this extension is unique. Moreover,
    $\ldb1_B*B\rdb_{\mathcal M}=0$, and
    \eqref{def of brask on b} gives
    $$
    \ldb a*\ldb b*c\rdb_{\mathcal M}\rdb_{\mathcal M,L}=0,
    \quad a,b,c\in R\cup\{v,u\}.
    $$
    Proposition \ref{prop of triple} therefore proves the double
    Jacobi identity.

    (2) Write $\mathcal N=\sum_jd_jk_j$. By
    \eqref{def of leibniz left}, we have
   $$\ldb-u\mathcal N(v)*v\rdb_{\mathcal M}
    =\sum_i(S(h_{i(1)})\otimes1_H)\otimes_H
       \bigl(b_i h_{i(2)}(\mathcal N(v))\otimes1_B\bigr),$$
    $$\ldb-u\mathcal N(v)*u\rdb_{\mathcal M}
    =-\sum_{i,j}(k_{j(1)}\otimes S(h_i))\otimes_H
       \bigl(1_B\otimes S(k_{j(2)})(ud_j)b_i\bigr).
    $$
    Thus \eqref{def of modu stru} yields
    $$
    X_{-u\mathcal N(v)}^{\mathcal M}(v)
    =\sum_i b_i h_i(\mathcal N(v))=\mathcal M\mathcal N(v),\quad X_{-u\mathcal N(v)}^{\mathcal M}(R)=0,$$
    $$X_{-u\mathcal N(v)}^{\mathcal M}(u)
    =-\sum_{i,j}S(h_i)\bigl(S(k_j)(ud_j)b_i\bigr)
      =-(\mathcal N\mathcal M)^\dagger(u).$$
   Hence \eqref{per of m and dagger} and \eqref{prop of Hamiltonian equations} give
    \begin{align*}
    \{\textstyle\int u\mathcal N(v),\textstyle\int u\mathcal K(v)\}_{\mathcal M}
    &=-\textstyle\int X_{-u\mathcal N(v)}^{\mathcal M}(u\mathcal K(v))\\
    &=\textstyle\int(\mathcal N\mathcal M)^\dagger(u)\mathcal K(v)
       -\textstyle\int u\mathcal K(\mathcal M\mathcal N(v))\\
    &=\textstyle\int u(\mathcal N\mathcal M\mathcal K
                         -\mathcal K\mathcal M\mathcal N)(v),
    \end{align*}
    	as required.
\end{proof}

	\begin{remark}\label{rem of injective}
	When $\mathcal M=1$, \eqref{mod of m bracket on b} and \eqref{lie brack of m bracket on b} imply that the map $\mathcal N\mapsto\int u\mathcal N(v)$ is an injective
	Lie algebra homomorphism from the commutator Lie algebra
	of $R\#H$ to $\int B$.
\end{remark}
\begin{remark}
	If $R=\Bbbk$ and $\mathcal M=f\in H$, then $B=T_{\Bbbk}\bigl(H\otimes(\Bbbk v\oplus\Bbbk u)\bigr)$ and $\ldb-*-\rdb_f$  is the double Poisson $H$-pseudobracket given in
	\eqref{def of bracket in double quiver}.
\end{remark}

The operator formula gives the following sufficient conditions
for an integrable hierarchy.
\begin{corollary}\label{cor of inte}
   Keep notations as above. Let $\mathcal M,\mathcal L_n\in R\#H$, $n\ge1$, satisfy
    $$
    \mathcal L_m\mathcal M\mathcal L_n
    =\mathcal L_n\mathcal M\mathcal L_m,
    \quad m,n\ge1.
    $$
    Suppose that $\mathcal M\mathcal L_n$, $n\ge1$, are
    $\Bbbk$-linearly independent. Equip
    $
    B=R*T_{\Bbbk}\bigl(H\otimes(\Bbbk v\oplus\Bbbk u)\bigr)
    $
    with $\ldb-*-\rdb_\mathcal M$ given in \eqref{def of brask on b}, and set
    $a_n=-u\mathcal L_n(v)$. Then the local functionals
    $\int a_n$, $n\ge1$, are linearly independent and in
    involution. The equations
    $$
    \frac{dv}{dt_n}=\mathcal M\mathcal L_n(v),\quad
    \frac{du}{dt_n}=-(\mathcal L_n\mathcal M)^\dagger(u),\quad
    \frac{db}{dt_n}=0\quad(b\in R),\quad n\ge1,
    $$
    form an integrable Hamiltonian hierarchy.
\end{corollary}
	\begin{proof}
	By \eqref{mod of m bracket on b}, we have
	$$
	X_{a_n}^{\mathcal M}(v)=\mathcal M\mathcal L_n(v),
	\quad
	X_{a_n}^{\mathcal M}(u)=-(\mathcal L_n\mathcal M)^\dagger(u),
	\quad
	X_{a_n}^{\mathcal M}(R)=0.
	$$
	For $m,n\ge1$, \eqref{lie brack of m bracket on b} gives
	$$
	\{\textstyle\int a_m,\textstyle\int a_n\}_{\mathcal M}
	=\int u\bigl(
	\mathcal L_m\mathcal M\mathcal L_n
	-\mathcal L_n\mathcal M\mathcal L_m
	\bigr)(v)
	=0.
	$$

	Suppose that
	$
	\sum_{n=1}^N\lambda_nX_{a_n}^{\mathcal M}=0,$
	where $ \lambda_n\in\Bbbk$.
	Then we have
	$$
	0=\sum_{n=1}^N\lambda_nX_{a_n}^{\mathcal M}(v)
	=(\sum_{n=1}^N
	\lambda_n\mathcal M\mathcal L_n)(v).
	$$
 By Remark \ref{rem of injective} and the assumed linear
 independence, we obtain  $\lambda_1=\cdots=\lambda_N=0$.
Finally, a relation among the $\int a_n$ induces the same
relation among their Hamiltonian vector fields. Thus both
families are linearly independent, as required.
\end{proof}

\begin{example}
   	Let
   $
   H=\Bbbk[\partial_1,\ldots,\partial_d]$ be the  universal enveloping algebra of a $d$  dimensional abelian Lie algebra.
   Let $R=\Bbbk[x_1,\ldots,x_d]$ be the $H$-differential algebra with the $H$-module given by $\partial_i(x_j)=\delta_{ij}$.
   Consider $$
   \mathcal L=-\sum_{j=1}^d\partial_j^2\in R\#H,\quad
   a_n=-u\mathcal L^n(v),\quad n\ge1.
   $$
    Note that $S(\partial_i)=-\partial_i$ and
   $(\mathcal L^{n+1})^\dagger=\mathcal L^{n+1}$.
   So Corollary \ref{cor of inte} gives the integrable hierarchy
   $$
   \frac{dv}{dt_n}=\mathcal L^{n+1}(v),\quad
   \frac{du}{dt_n}=-\mathcal L^{n+1}(u),\quad
   \frac{db}{dt_n}=0\quad(b\in R),\quad n\ge1,
   $$
   on $B=R*T_{\Bbbk}\bigl(H\otimes(\Bbbk v\oplus\Bbbk u)\bigr)$
   with the bracket $\ldb-*-\rdb_{\mathcal L}$.
\end{example}
\begin{remark}
	For $d=1$, the double $H$-pseudobracket is the double
	$\lambda$-bracket given in
\cite[(12.1)]{FV2026} (with $M=2$, $i=j=1$).
\end{remark}

\section*{Data availability}

No data was used for the research described in the article.

\section*{Disclosure of interest}

There are no competing interests to declare.

\section*{Declaration of generative AI use}

The authors declare that they have not used Artificial Intelligence (AI) tools in the creation of this article.

\end{document}